\documentclass[12pt]{amsart}
\usepackage{latexsym,amsmath, amscd, amssymb, amsthm,  euscript, mathrsfs, hyperref}
\usepackage[dvipsnames]{xcolor}
\usepackage[all]{xy}
\usepackage{tikz}
\usetikzlibrary{arrows}
\usetikzlibrary{cd}
\usepackage{makecell}
\usepackage{enumitem}
\usepackage{stmaryrd}
\usepackage[T1]{fontenc}
\newtheorem{thm}[subsection]{Theorem}
\newtheorem{thm/def}[subsection]{Theorem/Definition}
\newtheorem{cor}[subsection]{Corollary}

\newtheorem{lem}[subsection]{Lemma}
\newtheorem*{lem*}{Lemma}

\newtheorem{prop}[subsection]{Proposition}
\newtheorem*{prop*}{Proposition}

\theoremstyle{definition}

\newtheorem{defn}[subsection]{Definition}

\theoremstyle{definition}

\theoremstyle{definition}

\newtheorem{rem}[subsection]{Remark}
\newtheorem*{rem*}{Remark}

\newtheorem{example}[subsection]{Example}
\numberwithin{equation}{subsection}

\usepackage[backend=biber, datamodel=mrnumber, maxbibnames=99, sortcites]{biblatex}
\newcommand{\M}{\mathbb{M}}
\newcommand{\Q}{\mathbb{Q}}

\newcommand{\R}{\mathsf R}

\newcommand{\mc}{\mathcal }

\newcommand{\Spec}{\text{\rm Spec}}

\newcommand{\Hom}{\underline {\text{\rm Hom}}}

\newcommand{\mls}{\mathscr}

\newcommand{\LL}{\mathbb{L}}

\newcommand{\cM}{\mathcal{M}}

\newcommand{\NN}{\mathbb{N}}
\newcommand{\Gm}{\mathbb{G}_m}
\renewcommand{\AA}{\mathbb{A}}
\renewcommand{\L}{\mathsf{L}}

\newcommand{\bone}{\mathbf{1}}
\newcommand{\Dqc}{\mathsf{D}_{\mathrm{qc}}}
\newcommand{\vir}{\mathrm{vir}}

\newcommand{\br}{\mathbf{r}}
\newcommand{\bx}{\mathbf{x}}
\newcommand{\ZZ}{\mathbb{Z}}

\newcommand{\sC}{\mathscr{C}}

\newcommand{\sN}{\mathscr{N}}

\newcommand{\fM}{\mathfrak{M}}

\newcommand{\cX}{\mc X}
\newcommand{\mf}{\mathfrak}
\newcommand{\cK}{\mc K}
\newcommand{\ba}{\mathbf{a}}
\newcommand{\fN}{\mathfrak{N}}

\newcommand{\bC}{\mathbf{C}}
\newcommand{\bD}{\mathbf{D}}
\newcommand{\bb}{\mathbf{b}}

\newcommand{\In}{\mathcal{I}}
\newcommand{\ev}{\mathrm{ev}}
\newcommand{\Map}{\mathrm{Map}}

\newcommand{\bepsilon}{\pmb{\epsilon}}
\newcommand{\bE}{\mathbf{E}}
\newcommand{\init}{\mathrm{init}}
\newcommand{\bc}{\mathbf{c}}
\newcommand{\QQ}{\mathbb{Q}}
\newcommand{\fm}{\mathfrak{m}}
\newcommand{\age}{\mathrm{age}}
\newcommand{\bq}{\mathbf{q}}

\newcommand{\PP}{\mathbb{P}}
\newcommand{\CC}{\mathbb{C}}
\newcommand{\Aut}{\mathrm{Aut}}

\newcommand{\stab}{\mathrm{stab}}

\usepackage{xcolor}

\newcommand\RACHELon{\newcommand{\Commentr}[1]{\noindent\color{NavyBlue}{\texttt R: }##1\color{black}}}

\newcommand\MARTINon{\newcommand{\Commentp}[1]{\noindent\color{Green}{\texttt M: }##1\color{black}}}

\begin{document}

\title{Gromov-Witten invariants with weighted twisted stable maps}

\author{Rachel Webb}

\begin{abstract} For a smooth proper tame Deligne-Mumford stack $\mc X$ with projective coarse moduli space, we define twisted Gromov-Witten invariants of $\mc X$ with respect to weight data $ (a_1, \ldots, a_n) \in (0, 1]^n$, using the theory of generalized log twisted curves and stable maps developed by Olsson and the author. 
Unlike the projective case, weighted twisted invariants depend on the value of $(a_1, \ldots, a_n)$ in general. We prove a weak wall-crossing formula by identifying that part of the virtual cycle that is preserved by pushforward along weight reduction morphisms.
\end{abstract}

\maketitle



\MARTINon

\RACHELon


\setcounter{tocdepth}{1}
\tableofcontents

\section{Introduction}\label{sec:intro}
Let $\mc X$ be a smooth proper tame Deligne-Mumford stack over a Noetherian separated quasi-compact base scheme $B$, and assume the coarse moduli space $X$ of $\mc X$ is a projective $B$-scheme. Fix a $B$-relatively ample line bundle $\mls O_X(1)$ on $X$.

\subsection{Weighted twisted Gromov-Witten invariants of $\mc X$}
For nonnegative integers $g, d$, and a tuple $\ba \in (0, 1]^n$, the stacks $\mc K_{g, \ba}(\mc X, d)$ were defined in \cite{OW2}: the fiber over a $B$-scheme $S$ is the groupoid of pairs $(\bC, f:\mls C \to \mc X)$, where
\begin{itemize}
\item $\bC$ is a generalized log twisted curve (glt curve) over $S$ (see \cite{OW1} or Section \ref{sec:glt} below). 
\item $f: \mls C \to \mc X$ is a representable morphism from the stack $\mls C$ associated to $\bC$. The morphism $f$ is required to be \emph{stable} (see \cite[Def 3.11]{OW2}).
\end{itemize}
We assume that all the residue characteristics of $B$ are large enough that $\mc K_{g, \ba}(\mc X, d)$ is a tame Deligne-Mumford stack (Lemma \ref{lem:DM}).

Briefly, a generalized log twisted curve over $S$ is a tuple of data 
\[\bC = (C, \{s_i\}_{i=1}^n, M_S \to M_S', \mls N)\] 
where $(C, \{s_i\}_{i=1}^n)$ is a prestable nodal curve over $S$ with possibly coincident markings, $M_S \to M_S'$ is a morphism of log structures on the base $S$ that encodes stacky information at the nodes of $C$, and $\mls N$ is a sheaf of monoids on $C$ that encodes stacky information at marked points of $C$. The sheaf of monoids $\mls N$ determines a positive integer $r_i$ associated to each marking, called the \emph{monodromy} at the marking: morally, this is what the isotropy order at $s_i$ would be if all sections were distinct.

Let $\pi: \mls C \to \mc K_{g, \ba}(\mc X, d)$ denote the stack associated to the universal glt curve and let $f: \mls C \to \mc X$ denote the universal map. The usual construction of the canonical obstruction theory on the space of stable maps gives rise to a morphism
\begin{equation}\label{eq:otintro}
\phi: \R \pi_*(f^*\Omega_{\mc X/B} \otimes \omega^{\bullet}_\pi) \to \LL_{\mc K_{g, \ba}(\mc X, d)/\fM^{glt}}
\end{equation}
where $\fM^{glt}$ is the (smooth) moduli stack of glt curves and $\omega^{\bullet}_\pi$ is the dualizing complex for $\pi$. Unlike the case when the stacky markings of $\mls C$ are distinct, this dualizing complex is \emph{not} invertible in general, reflecting the fact that $\mls C$ can have non-Gorenstein singularities when stacky markings collide. Consequently it is not obvious that $\R \pi_*(f^*\Omega_{\mc X/B} \otimes \omega^{\bullet}_\pi)$ is perfect of tor-amplitude [-1, 0]. Nevertheless this turns out to be the case and we prove the following.

\begin{thm}[Corollary \ref{cor:ots-agree}]\label{thm:ot-intro}
The morphism \eqref{eq:otintro} is a perfect obstruction theory with a global resolution.
\end{thm}

\noindent
Essentially, the reason Theorem \ref{thm:ot-intro} works is that the universal curve $\mls C$ is the relative coarse moduli space of another stacky curve that \textit{is} Gorenstein (but still not smooth, even away from the nodes).

To define Gromov-Witten invariants using the moduli spaces $\mc K_{g, \ba}(\mc X, d)$, the other ingredient needed is evaluation morphisms to the cyclotomic inertia stack of $\mc X$. In the classical case one considers a modification of the original moduli problem where twisted curves have sections of the gerbe markings; 
by restricting the universal morphism $\mls C \to \mc X$ to these trivialized gerbes one obtains morphisms from the moduli space to the cyclotomic inertia stack of $\mc X$. We mimic this in our setting by proving the following result.

\begin{prop}[Proposition \ref{prop:summary}]\label{prop:summary-intro}
Let $\bC$ be a glt curve over an algebraic stack $S$, and  let $(r_1, \ldots, r_n)$ be its monodromies. For $i=1, \ldots, n$ there is
\begin{itemize}
\item a closed substack $\Sigma_i \subseteq \mls C$ whose induced map of coarse moduli is $s_i: S \to C$, and
\item an injective homomorphism $(\mu_{r_i})_{\Sigma_i} \to \In(\Sigma_i/S)$ of group schemes over $\Sigma_i$, where $\In(\Sigma_i/S)$ is the relative inertia stack of $\Sigma_i$ over $S$.
\end{itemize}
Formation of $\Sigma_i$ and $(\mu_{r_i})_{\Sigma_i} \to \In(\Sigma_i/S)$ commute with basechange on $S$.
\end{prop}
As explained in Section \ref{sec:eval}, the injective homomorphism $(\mu_{r_i})_{\Sigma_i} \to \In(\Sigma_i/S)$ allows us to define the $i$th evaluation map from the stacky modification
\[
\widetilde{\mc K}_{g, \ba}(\mc X, d) := \Sigma_1 \times_{\mc K_{g,  \ba}(\mc X, d)} \Sigma_2 \times_{\mc K_{g, \ba}(\mc X, d)} \ldots \times_{\mc K_{g, \ba}(\mc X, d)} \Sigma_n
\]
of $\mc K_{g, \ba}(\mc X, d)$ to the $r_i$th cyclotomic inertia stack of $\mc X$. It is worth mentioning that in proving Proposition \ref{prop:summary-intro}, the log data of a glt curve $\bC$ is key: as discussed in \cite[Sec 7.18]{OW1}, a glt curve $\bC$ contains strictly more information than its associated stack $\mls C$ (it defines a canonical log structure on that stack), and this extra information is essential for constructing the injective homomorphisms in Proposition \ref{prop:summary-intro}.

Our definition of weighted twisted Gromov-Witten invariants has two implications, which we now discuss.

\subsection{An alternative definition of weighted twisted invariants}
The moduli stack $\mc K_{g, \ba}(\mc X, d)$ and its perfect obstruction theory and evaluation maps defined in the previous section turn out not to depend on all the data present in the universal glt curve $\bC = (C, \{s_i\}_{i=1}^n, M_S \to M_S', \mls N)$: in fact, they only depend on the monodromies defined by $\mls N$, and not on $\mls N$ itself. Motivated by this, we define an alternative moduli stack $\mc J_{g, \ba}(\mc X, d)$ parametrizing pairs $(\bC^{1/\br}, f:\mls C^{1/\br} \to \mc X)$, where
\begin{itemize}
\item $\bC^{1/\br}$ is a tuple of data $(C, \{s_i\}_{i=1}^n, M_S \to M'_S, \{r_i\}_{i=1}^n)$; the associated stack $\mls C^{1/\br}$ has stack structure at marked points of $C$ given simply by taking the $r_i$th root along each $s_i$, and
\item $f: \mls C^{1/\br} \to \mc X$ is a morphism representable away from the markings such that the homomorphisms from $(\mu_{r_i})_{\Sigma_i}$ to the inertia stack of $\mc X$ are injective; moreover the relative coarse moduli morphism of $f$ defines an element of $\mc K_{g, \ba}(\mc X, d).$
\end{itemize}

In Theorem \ref{thm:J=K} we show that the stacks $\mc J_{g, \ba}(\mc X, d)$ and $\mc K_{g, \ba}(\mc X, d)$ are isomorphic and that the invariants defined using the two stacks are equal. This theorem says that, a posteriori, the theory of glt curves developed in \cite{OW1} is more elaborate than what is needed to do enumerative geometry. It also shows that the theory developed here is directly analogous to the equivariant theory constructed in \cite{bayercadman} for the non-proper target $\mc X = [\AA^n_\CC/\mu_r]$, as the theory in that paper is aligned with the theory using $\mc J_{g, \ba}(\mc X, d)$.

\subsection{Contractible twisted invariants}
Fix integers $g$ and $d$, not both zero, and assume the base $B$ is a field. For $\bb, \ba \in (0, 1]^n$ we define a relation $\bb \leq \ba$ in Definition \ref{def:leq}; it holds for example if $b_i \leq a_i$ for all $i$.  It follows from \cite[Cor 6.19]{OW2} that for every tuple of weights $\ba$, there is a closed substack $\mc K^{\stab}_{g, \ba}(\mc X, d)$ representing $\ba$-stable maps that have $\bb$-stabilizations for every $\bb$ satisfying $2g-2+\sum_{i=1}^n b_i > 0.$\footnote{
See Section \ref{sec:contractible} for a slight generalization of our setup here.
}
For $\bb \leq \ba$  there is a proper morphism 
\[
\mls Q: \mc K^{\stab}_{g, \ba}(\mc X, d) \to \mc K^{\stab}_{g, \bb}(\mc X, d).
\]
(Note that a morphism to $\mc K_{g, \bb}(\mc X, d)$ does not exist over the whole stack $\mc K_{g, \ba}(\mc X, d)$.) We construct a virtual class on $\mc K^{\stab}_{g, \ba}(\mc X, d)$ satisfying the following properties.

\begin{thm}[Theorem \ref{thm:contractible}] \label{thm:contractible-intro} There is a natural virtual class on $\mc K^{\stab}_{g, \ba}(\mc X, d)$ with the following properties:
\begin{itemize}
\item[(i)]
The class is preserved by pushforward along $\mls Q$; that is,
\[
\mls Q_*[\mc K^{\stab}_{g, \ba}(\mc X, d)]^{\vir} = [\mc K^{\stab}_{g, \bb}(\mc X, d)]^{\vir}.
\]
\item[(ii)] If $\mc X = X$ is a projective variety, then $\mc K^{\stab}_{g, \ba}(X, d) = \mc K_{g, \ba}(X, d)$ and 
\[[\mc K^{\stab}_{g, \ba}(X, d)]^{\vir} = [\mc K_{g, \ba}(X, d)]^{\vir},\] where the right hand side is defined in work of Alexeev-Guy \cite[Def 6.1]{alexeevguy} and Bayer-Manin \cite[Sec 6.3.3]{bayermanin}.
\item[(iii)]  The virtual dimensions of $\mc K^{\stab}_{g, \ba}(\mc X, d)$ and $\mc K_{g, \ba}(\mc X, d)$ are equal.
\end{itemize}
\end{thm}
The most substantial part of this theorem is item (i). In fact, when $\mc X$ is a smooth projective variety, then $\mc K^{\stab}_{g, \ba}(X, d) = \mc K_{g, \ba}(X, d)$, and the virtual class on $\mc K_{g, \ba}(X, d)$ is \emph{defined} to be the one obtained from pushforward from $\mc K_{g, \mathbf{1}}(X, d)$, where $\mathbf{1} = (1, \ldots, 1)$. So Theorem \ref{thm:contractible-intro} is new even when $\mc X$ is a projective variety, and in this case asserts that the canonical virtual fundamental class on $\mc K_{g, \ba}(X, d)$ is preserved by pushforward along weight reduction morphisms.

Let $i: \mc K^{\stab}_{g, \ba}(\mc X, d) \to \mc K_{g, \ba}(\mc X, d)$ be the inclusion. By Theorem \ref{thm:contractible-intro}.(iii), the difference
\[
[\mc K_{g, \ba}(\mc X, d)]^{\vir} - i_*[\mc K_{g, \ba}^{\stab}(\mc X, d)]^{\vir}
\]
has pure dimension (at least if we view dimension as a locally constant function on $\mc K_{g, \ba}(\mc X, d)$---see Section \ref{sec:vdim}). Conceptually there are two contributions to this difference. 
Even when $\mc K^{\stab}_{g, \ba}(\mc X, d) = \mc K_{g, \ba}(\mc X, d)$ these classes can differ (see Remark \ref{rmk:trivial} for some discussion).
On the other hand, the difference between $\mc K_{g, \ba}^{\stab}(\mc X, d)$ and $\mc K_{g, \ba}(\mc X, d)$ also contributes: in Proposition \ref{prop:example} we give an example to show that the virtual class on a component of $\mc K_{g, \ba}(\mc X, d)$ with fixed ages can be nonzero even when the intersection of that component with $\mc K_{g, \ba}^{\stab}(\mc X, d)$ is empty. 

Our proof of Theorem \ref{thm:contractible}.(i) uses a technique that we expect could be useful in other contexts: instead of using the virtual pushforward of \cite{virtual-pushforward}, we use compatibility of virtual pullback and the recently-defined proper pushforward \cite[Appendix B]{BS} for relatively Deligne-Mumford morphisms of Artin stacks.  Consequently our pushforward equality in Theorem \ref{thm:contractible}.(i) holds in Chow rather than in Borel-Moore homology.

\subsection{Conventions}

Beginning in Section \ref{sec:GW} we specialize to the case when the base $B$ is an arbitrary field. The reason is that in Sections \ref{sec:GW} and \ref{sec:contractible} we use Chow groups of Artin stacks, and we do not know of an alternative to \cite{kresch} which only develops this theory over a field. In Section \ref{sec:GW} and later, if $\mc X$ is an algebraic stack of finite type over $k$ with quasi-compact and separated diagonal, we use $A_*(\mc X)_{\QQ}$ to denote the cycle group of Kresch \cite{kresch}, tensored with $\QQ$.




\subsection{AI disclosure}
ChatGPT Astra was used to proofread the entire paper for mathematical, typographical, and citation errors. The model was especially helpful for catching and repairing errors in an early version of Section \ref{sec:contractible}, as well as removing extra hypotheses in that section. The example in Proposition \ref{prop:example} was directly found by the machine, and back-and-forth conversation was used to develop the proof of that proposition.
The author worked through all the mathematics and wrote the paper herself, and takes full responsibility for all its contents.

\subsection{Acknowledgements}

I am grateful to Martin Olsson for helpful discussions, especially about evaluation maps. 
This work was supported in part by a grant of access to OpenAI models through the ChatGPT for Academic Researchers program. It was also supported by NSF grant DMS 2501528.

\section{Generalized log twisted curves}
To establish notation and for the convenience of the reader we briefly summarize some key definitions and results from \cite{OW1}. The only content in this section not directly copied from loc. cit. is Section \ref{sec:monodromies}.

\subsection{Basics of glt curves}\label{sec:glt}
In this article, we define an \textit{$n$-marked  prestable curve} over a $B$-scheme $S$ to be a pair $(C/S, \{s_i\}_{i=1}^n)$ such that
\begin{itemize}
\item $C$ is a prestable
curve over $S$. This means that $C$ is an algebraic space over $S$ and that the structure morphism is flat, proper, locally of finite presentation, of relative
dimension 1, and whose geometric fibers are connected reduced nodal curves.
\item $s_i : S \to C^{sm}$ are possibly coincident sections of the smooth locus of $C$. Here, the smooth locus $C^{sm}$ is the open subset of $C$ equal to the complement of the points that are nodes in their fibers.
\end{itemize}

If $(C/S, \{s_i\}_{i=1}^n)$ is an $n$-marked prestable curve, we use $\beta$ to denote the projection 
\begin{equation}\label{eq:beta}
\beta: \QQ^n_{\geq 0} \to \oplus_{i=1}^n s_{i*} \QQ_{\geq 0}
\end{equation}
where the left hand side is the constant presheaf. We now recall the key definitions from \cite{OW1}.

\begin{defn}
A submonoid $N \subseteq \QQ^n_{\geq 0}$ is \emph{admissible} if it is finitely generated, saturated, and contains $\NN^n$. A subsheaf $\mls N \subseteq \oplus_{i=1}^n s_{i*}\QQ_{\geq 0}$ is \emph{admissible} if Zariski locally on $C$ it is equal to $\beta(N)$ for some admissible submonoid $N \subseteq \QQ^n_{\geq 0}.$
\end{defn}

\begin{defn}
Let $S$ be a $B$-scheme. A \emph{generalized log twisted curve} (glt curve) of genus $g$ with $n$ marked points over $S$ is a tuple
\[
\bC = (\;C/S, \;\{s_i\}_{i=1}^n, \;M_S \hookrightarrow M_S', \;\mls N \;)
\]
where
\begin{itemize}
\item $(C/S, \{s_i\}_{i=1}^n)$ is an $n$-marked prestable curve of genus $g$.
\item $M_S$ is the canonical log structure on $S$ arising from $C$ and $M_S \hookrightarrow M_S'$ is a simple inclusion of log structures in the sense of \cite[Def 1.5]{LogTwisted}.
\item $\mls N \subseteq \oplus_{i=1}^n s_{i*}\QQ_{\geq 0}$ is an admissible subsheaf.
\end{itemize}
If needed we will write $M_{C \to S}$ for $M_S$ and $M_{C \to S}'$ for $M_S'$ to emphasize the dependence on the curve $C$.
\end{defn}

Isomorphisms of glt curves are defined in \cite[Def 2.26]{OW1} and will not be explicitly used in this article.
Let $\fM^{glt}$ denote the category fibered in groupoids over the category of $B$-schemes whose fiber over a $B$-scheme $S$ is the groupoid of glt curves.

\begin{thm}\label{thm:mglt}
The groupoid $\fM^{glt}$ is a smooth algebraic stack, locally of finite type and with quasi-compact and separated diagonal over $B$, of relative dimension $3g-3+n$, where we view $g$ and $n$ as locally constant functions on $\fM^{glt}$.
\end{thm}
\begin{proof}
All properties are proved in \cite[Thm 2.31]{OW1} except the claim about dimension. However by \cite[Thm 2.31]{OW1} the stack $\fM^{glt}_{\mathbb{Z}}$ over $\mathbb{Z}$ has a Zariski cover by stacks isomorphic to the stack $\fM^{tw}$ of tuples $( C/S, \{s_i\}_{i=1}^n, M_S \hookrightarrow M_S')$ (one might call this the moduli of twisted curves with no smooth stacky points). The stack $\fM^{tw}$ has an open dense substack representing smooth prestable curves, hence has relative dimension $3g-3+n$ over $\mathbb{Z}$.
\end{proof}

A glt curve $\bC$ over $S$ defines an associated stack $\mls C \to S$ as follows. The simple inclusion $M_S \hookrightarrow M_S'$ defines a twisted curve $\mls C^{\mathrm{node}}$ with coarse space $C$ by \cite[Prop A.4]{AOV}. The admissible monoid $\mls N$ defines a stack of roots $\mls C^{\mls N}$ with coarse space $C$ as in \cite[\nopp {4.19}]{BV} (but see \cite[Section 3.4]{OW1} for an explanation in this context). We define
\[
\mls C := \mls C^{\mathrm{node}} \times_C \mls C^{\mls N}.
\]
The stack $\mls C$ is a tame \emph{Artin} stack with coarse space $C$. It is tame Deligne-Mumford if the orders of geometric stabilizer group schemes are prime to the characteristics of their respective fields of definition.

A glt curve $\bC$ over $S$ also has a canonical log structure. In fact, the $n$-marked prestable curve $(C, \{s_i\}_{i=1}^n)$ already has a canonical log structure and the coarse moduli morphism extends to a morphism of log stacks $(\mls C, M_{\mls C}) \to (C, M_C)$. The log structure $M_C$ has a decomposition
\begin{equation}\label{eq:log}
M_C = M_C^{\mathbf{s}} \oplus_{\mls O_C^*} M_C^{\mathrm{node}} \quad \quad \text{where} \quad \quad M_C^{\mathbf{s}} = \oplus_{\mls O_C^*}M_C^{s_i}
\end{equation}
and $M_C^{s_i}$ is the log structure associated to the inclusion of the ideal sheaf $\mls O_C(-s_i) \hookrightarrow \mls O_C$.

\subsection{Line bundles on glt curves}\label{sec:line-bundles}
We explain some line bundles that are defined near marked points of glt curves. These will be used to specify a choice of evaluation maps later.

If $N \subseteq \QQ^n_{\geq 0}$ is an admissible monoid, let $\mls S_N$ denote the stack
\[
\mls S_N := [\;\Spec(\ZZ[N])\; / \; D(N^{gp}) \;]
\]
where $D(-)$ is the Cartier dual of an abelian group, so $D(N^{gp}) = \Spec(\ZZ[N^{gp}])$, and the group action is given by the ring homomorphism $\ZZ[N] \to \ZZ[N^{gp}]\otimes\ZZ[N]  $ sending $x^\eta$ to $t^\eta \otimes x^\eta$ for $\eta \in N$.

\begin{rem}
Our choice of action of $D(N^{gp})$ on $\Spec(\ZZ[N])$ is consistent with \cite{OW1} and \cite{AOV} but dual to the one used in \cite{bayercadman}. This difference is responsible for multiple signs in our definitions later.
\end{rem}

Let $\bC$ be a glt curve over a base scheme $S$ and let $\bar s \to S$ be a geometric point. Let $N_{\bar s} \subseteq \QQ^n_{\geq 0}$ be the admissible monoid given by the direct sum of the stalks of $\mls N$ at the distinct marked points lifting $\bar s$. By \cite[Lem 2.22 and Sec 3.6]{OW1} there is an affine open neighborhood $U$ of the image of $\bar s \to S$ such that 
\[
\mls C_U^{\mls N} = C_U \times_{\mls S_{\NN^n}} \mls S_{N_{\bar s}}.
\]
In particular, we have a homomorphism $\rho: N_{\bar s} \to \overline{M}_{\mls C_U}.$ For any $\eta \in N_{\bar s}$, the torsor of lifts of $\rho(\eta)$ to $M_{\mls C_U}$ corresponds to a line bundle on $\mls C_U$; we define its \emph{dual} to be the line bundle $\mls L_\eta$ associated to $\eta$. 

\begin{example}
If $e_i \in N_{\bar s}$ is the $i$th standard basis element of the submonoid $\NN^n \subseteq N_{\bar s}$, then $\mls L_{e_i}$ is the pullback to $\mls C_U$ of the dual of the ideal sheaf of $s_i$ on $C_U$. If all the sections are disjoint, then $N_{\bar s} = \oplus (1/r_i)\NN$ and the $i$th standard primitive element of this monoid is associated to the dual of the ideal sheaf of the $i$th gerbe marking of $\mls C_U$.
\end{example}

\subsection{Contractions of glt curves}

Suppose we have two glt curves
\begin{equation}\label{eq:CD}
\begin{gathered}
\bC = (C/S, \{s_i^C\}_{i=1}^n, \ell_C: M_{C \to S} \hookrightarrow M_{C \to S}', \mls N^C)\\
\bD = (D/S, \{s_i^D\}_{i=1}^n, \ell_D: M_{D \to S} \hookrightarrow M_{D \to S}', \mls N^D).
\end{gathered}
\end{equation}
A morphism $q: C \to D$ of the associated coarse curves is a \emph{contraction} if the canonical morphism $\mls O_D \to Rq_*\mls O_C$ is an isomorphism.
By \cite[Cor 5.12]{OW1}, a contraction $q$ extends to a diagram of log schemes
$$
\xymatrix{
(C, M_C)\ar[r]^-{(q, q^\flat)}\ar[d]& (D, M_D)\ar[d]\\
(S, M_{C \to S})\ar[r]^-{(\text{id}, \phi )}& (S, M_{D \to S}).}
$$

\begin{defn}\label{D:6.2}
Let $\bC$ and $\bD$ be generalized log twisted curves as in \eqref{eq:CD}. A \emph{contraction} $\bC \to \bD$ is a pair $(q, \phi')$ where $q:C \to D$ is a contraction and $\phi ':M_{D \to S}'\rightarrow M_{C \to S}'$ is a morphism of log structures fitting into a commuting diagram
    \begin{equation}\label{E:3.20.1}
    \xymatrix{
    M_{D \to S}\ar[r]^-{\ell _D}\ar[d]^-\phi & M_{D \to S}'\ar[d]^-{\phi '}\\
    M_{C \to S}\ar[r]^-{\ell _C}& M_{C \to S}'},
    \end{equation}
     such that the dashed arrow in the following diagram exists: 
\begin{equation}\label{eq:contract2}
\begin{tikzcd}
\overline{M}^{\mathbf{s}}_{D}|_{\mls C} \arrow[r, hookrightarrow] \arrow[d, hookrightarrow, "q^\flat"'] & \mls N^{D}|_{\mls C} \arrow[r, hookrightarrow]  \arrow[d, dashrightarrow] & (\overline{M}^{\mathbf{s}}_{D}|_{\mls C})_{\QQ} \arrow[d, hookrightarrow ]\\
\overline{M}_{C}|_{\mls C} \arrow[r, hookrightarrow] & \overline{M}_{\mls C} \arrow[r, hookrightarrow] & (\overline{M}_{C}|_{\mls C})_{\QQ}.
\end{tikzcd}
\end{equation}
Here if $M_X \to \mls O_X$ is a log structure on a stack $X$ then $\overline{M}_X$ denotes the associated characteristic monoid, and the various log structures were defined in \eqref{eq:log}.
\end{defn}

A contraction $(q, \phi'): \bC \to \bD$ is \emph{initial} if for every contraction $(p, \psi'): \bC \to \bD'$ such that $p$ factors through $q$, there is a unique contraction $(r, \rho'): \bD \to \bD'$ such that $(p, \psi') = (r, \rho') \circ (q, \phi')$. By \cite[Thm 6.15]{OW1}, if $\bC$ is a glt curve and $q: C \to D$ is a contraction of coarse curves there is a unique glt curve $\bD$ with coarse curve $D$ such that $q$ extends to an initial contraction $(q, \phi'): \bC \to \bD$.

\subsection{Monodromy at the $i$th marking}\label{sec:monodromies}
Let $\bC \to \mc K$ be a family of glt curves over an algebraic stack $\mc K$. 
For $i=1, \ldots, n$ there is a locally constant function $r_i: \mc K \to \ZZ_{\geq 1}$, called the \textit{monodromy at the ith marking}, defined as follows. 
Let $C \to \mc K$ be the coarse curve associated to $\bC$ and let $\mls N\subseteq \oplus_{j=1}^n s_{j *} \mathbb{Q}_{\geq 0}$ be the admissible sheaf on $C$ associated to $\bC$. For any $i=1, \ldots, n$, the image of $\mls N$ under the projection 
\[\oplus_{j=1}^n s_{j*} \mathbb{Q}_{\geq 0} \to s_{i *} \mathbb{Q}_{\geq 0}\]
is an admissible subsheaf
\[
\mls N^{i} \subseteq s_{i *} \mathbb{Q}_{\geq 0}.
\]
The monodromy at the $i$th marking is the function $r_i$ in the following lemma.

\begin{lem}\label{lem:loc-const}
The admissible sheaf $\mls N^{i}$ is equal to $s_{i *} (\frac{1}{r_i}) \mathbb{N}$ for some locally constant function $r_i: \mc K \to \ZZ_{\geq 1}$.
\end{lem}
\begin{proof}
Let $\bar x \to C$ be a geometric point whose image is contained in the image of $s_i$. By \cite[Lem 2.17]{OW1} the stalk $\mls N^{i}_{\bar x}$ is an admissible submonoid of $\mathbb{Q}_{\geq 0}$. The only finitely generated saturated submonoids of $\mathbb{Q}_{\geq 0}$ containing $\mathbb{N}$ are those of the form $\frac{1}{r} \mathbb{N}$, so $\mls N^{i}_{\bar x} = 1/r_i \mathbb{N}$ for some integer $r_i$. Finally, by \cite[Lem 2.17]{OW1} we have that $\mls N^{i}$ is equal to $s_{i *} \frac{1}{r_i} \mathbb{N}$ in a Zariski neighborhood of $\bar x$.
\end{proof}

\begin{rem}\label{R:contained}
One can verify by checking stalks that 
\[\mls N \subseteq \oplus_{j=1}^n \mls N^{j} = \oplus_{j=1}^n s_{j *} (1/r_j)\mathbb{N}.\]
\end{rem}

\begin{defn}\label{D:freehull}
If $\bC = (C, \{s_i\}_{i=1}^n, M_{\mc K} \to M_{\mc K}', \mls N)$ is a family of glt curves over an algebraic stack $\mc K$ and $\{r_i\}_{i=1}^n$ are the associated monodromies, we define
\[
\bC^{1/\br} = (C, \;\{s_i\}_{i=1}^n, \;M_{\mc K} \to M_{\mc K}', \;\oplus_{j=1}^n s_{j *} (1/r_j)\mathbb{N}).
\]
\end{defn}

It follows from \cite[Rem 6.2]{OW1} and Remark \ref{R:contained} that there is a canonical contraction $\bC^{1/\br} \to \bC$.

\section{Virtual class}

In this section we construct the canonical virtual class on $\mc K_{g, \ba}(\mc X, d)$: it is the class arising from the construction of Behrend-Fantechi \cite{BF} applied to the perfect obstruction theory \eqref{eq:ot}. The construction is slightly nontrivial because the dualizing complex of a glt curve is not a line bundle in general. This has two consequences: (1) we cannot construct the dualizing complex by gluing, as is done in \cite[Prop 3.14]{webb}, and (2) it is not clear a priori that the canonical obstruction theory \eqref{eq:ot} is perfect.

\subsection{The moduli of weighted twisted stable maps is Deligne-Mumford}
In order to apply the construction of Behrend-Fantechi \cite{BF} on the stack $\mc K_{g, \ba}(\mc X, d)$, we must verify that this stack is Deligne-Mumford; later we will also need it to be tame. In \cite[Thm 1.7]{OW2} this stack was shown to have finite diagonal, so it is tame Deligne-Mumford if the characteristics of the base $B$ are sufficiently large, as explained in the following lemma.

\begin{lem}\label{lem:DM}
Let $\mc X$ be a proper tame Deligne-Mumford stack over a Noetherian, separated, and quasi-compact scheme $B$. Assume $\mc X$ has a projective coarse moduli space $X$ and fix an ample line bundle $\mls O_X(1)$ on $X$. For a given $g, d,$ and $\ba$ there is an integer $N$ so that if each residue characteristic of $B$ is at least $N$ or is zero, the stack $\mc K_{g, \ba}(\mc X, d)$ is a tame Deligne-Mumford stack.
\end{lem}
\begin{proof}
By  \cite[Thm 1.7]{OW2} we have that $\mc K_{g, \ba}(\mc X, d) \to B$ is proper and that $\mc K_{g, \ba}(\mc X, d)$ has finite inertia. Since $B$ is quasi-compact by assumption, it follows that $\mc K_{g, \ba}(\mc X, d)$ is quasi-compact, and hence there is an integer $N$ such that the order of any geometric stabilizer group scheme on $\mc K_{g, \ba}(\mc X, d)$ is strictly less than $N$. (The set of geometric points with stabilizer order at most $m$ is open by \cite[Tag 07ZC]{stacks-project}, and by quasicompactness we can cover $\mc K_{g, \ba}(\mc X, d)$ with finitely many of these.) Thus if each residue characteristic of $B$ is at least $N$ or is zero, the same is true of $\mc K_{g, \ba}(\mc X, d)$, and all geometric stabilizer group schemes of $\mc K_{g, \ba}(\mc X, d)$ are finite \'etale by \cite[Cor 11.31(b)]{milne}, as well as of order prime to the characteristic of field of definition. Hence these geometric stabilizers are linearly reductive, and by \cite[Tag 0DSN]{stacks-project} the stack $\mc K_{g, \ba}(\mc X, d)$ is tame Deligne-Mumford.

\end{proof}

\subsection{Duality for tame nodal  orbicurves}\label{sec:duality}
Fix a separated, Noetherian, tame Deligne-Mumford stack $\mc M$ over $B$, and let $\pi: \mls C \to \mc M$ be a tame nodal orbicurve over $\mc M$ in the sense of \cite[Def 7.2]{OW1}---in particular, $\mls C$ could be the stack associated to a glt curve over $\mc M$.
If $\mc X$ is an algebraic stack, then $\Dqc(\mc X)$ is the full subcategory of the unbounded derived category of $\mls O_{\mc X}$-modules in the lisse-\'etale topology of $\mc X$ of complexes with quasi-coherent cohomology.
We have imposed our assumptions on the base $\mc M$ so that $\pi$ has a relative dualizing sheaf compatible with base change, as we now explain.

By \cite[Theorem C]{HR15}, the stacks $\mls C$ and $\mc M$ are concentrated. It follows that in the categories $\Dqc(\mls C)$ and $\Dqc(\mc M)$, perfect, dualizable, and compact objects all coincide: perfect complexes coincide with compact objects by \cite[Lem 4.4]{HR17} and with dualizable objects by \cite[Lem 4.3]{HR17}.
These categories moreover admit arbitrary small coproducts
and by \cite[Theorem A]{HR17} are each generated by a single perfect complex. Therefore the categories $\Dqc(\mls C)$ and $\Dqc(\mc M)$ satisfy the hypothesis \cite[Hypothesis 1.2]{BDS}: they are tensor-triangulated categories that are \textit{rigidly compactly generated}. 
Note also that by \cite[Lemma 2.5(iv)]{HR17} the morphism $\pi$ is concentrated.



We now have the following functors and adjunctions.
\begin{itemize}
\item $\pi^*: \Dqc(\mc M) \to \Dqc(\mls C)$ is the usual flat pullback.
\item $\R \pi_*: \Dqc(\mls C) \to \Dqc(\mc M)$ is its right adjoint. (By \cite[Thm 2.6(2)]{HR17}, since $\pi$ is concentrated, this is the usual direct image functor.)
\begin{rem}\label{R:push-perfect}
$\R \pi_*$ preserves perfect complexes:  this follows by factoring $\pi$ into a relative coarse moduli map followed by a family of representable prestable curves.
\end{rem}
\item $\pi^!: \Dqc(\mc M) \to \Dqc(\mls C)$ is the right adjoint to $\R \pi_*$. This exists by \cite[Thm 1.3]{BDS}.
\item $\pi_!: \Dqc(\mls C) \to \Dqc(\mc M)$ is the left adjoint to $\pi^*$. This exists by \cite[Thm 1.7]{BDS}, using Remark \ref{R:push-perfect}.
\end{itemize}
We define the dualizing object $\omega_\pi^\bullet \in \Dqc(\mls C)$ by
\[
\omega_\pi^\bullet := \pi^! \mls O_{\mc M}.
\]
By \cite[(1.8)]{BDS} there is a ``ur-Wirthm\"uller'' isomorphism of functors
\begin{equation}\label{eq:ur-W}
\pi_!(-) \simeq \R \pi_*(- \otimes^\L \omega^{\bullet}_\pi).
\end{equation}

Suppose now that we have another separated Noetherian tame Deligne-Mumford stack $\cM'$ and a fiber square
\begin{equation}\label{eq:situation}
\begin{tikzcd}
\mls C' \arrow[d, "\pi'"'] \arrow[r, "m_{\mls C}"] & \mls C \arrow[d, "\pi"] \\
\cM' \arrow[r, "m"] & \cM.
\end{tikzcd}
\end{equation}
By \cite[Lem 3.7]{webb} and Remark \ref{R:push-perfect}, the canonical base change map
\begin{equation}\label{eq:bc}
\L m^*_{\mls C} \pi^! \rightarrow \pi'^! \L m^*
\end{equation}
is an isomorphism (see e.g. \cite[(3.6)]{webb} for the definition of \eqref{eq:bc}). Applying \eqref{eq:bc} to $\mls O_{\mc M}$ yields an isomorphism $\L m^*_{\mls C} \omega^\bullet_\pi \to \omega^\bullet_{\pi'}$ that by \cite[Remark 4.4.4(d)]{lipman} fits into a commuting diagram
\[
\begin{tikzcd}[column sep=55]
\L m^* \R \pi_* \omega_\pi^\bullet \arrow[d, "\sim"'] \arrow[r, "\L m^* tr"] & \mls O_{\mc M'} \\
\R \pi'_* \L m^*_{\mls C} \omega^\bullet_\pi \arrow[r, "\R \pi'_* \text{\eqref{eq:bc}}"] & \R \pi'_* \omega_{\pi'}^\bullet \arrow[u, "tr"]
\end{tikzcd}
\]
where $\L m^*\R \pi_* \to \R \pi'_* \L m^*_{\mls C}$ is the base change isomorphism of \cite[Cor 4.13]{HR17} and the trace maps
\[
\R \pi_*\omega_\pi^\bullet \to \mls O_{\mc M} \quad \quad \text{and}\quad \quad \R \pi'_*\omega_{\pi'}^\bullet \to \mls O_{\mc M'}
\]
are adjunction counits. 

\begin{rem}\label{R:2.4.1}
The preceding discussion asserts that, when both $\mc M'$ and $\mc M$ are separated Noetherian tame Deligne-Mumford stacks, the diagram in \cite[Lemma 2.14]{webb} still commutes. Note that this is true even though the square \eqref{eq:situation} does not satisfy all of the hypotheses of \cite[Situation 2.12]{webb}---in our case $\omega_\pi^\bullet$ is not invertible.
\end{rem}

\begin{rem}
In \cite[Prop 3.14]{webb} a gluing argument is used to construct a dualizing object and trace map $(\omega_\pi^\bullet, tr: \R\pi_*\omega_\pi^\bullet \to \mls O_{\mc M})$ compatible with base change for more general base stacks $\mc M$. We are not sure if this can be carried out in our context because $\omega_\pi^\bullet$ is a coherent sheaf (in degree -1) and not invertible in general.
\end{rem}

\subsection{Obstruction theory}\label{sec:OT}
Let $\mc X \to B$ be as in Section \ref{sec:intro} and let $\mc K = \mc K_{g, \ba}(\mc X, d)$ be a moduli stack of twisted weighted stable maps. Let $\fM = \fM^{glt}$ be the algebraic stack of glt curves over $B$ (any genus and number of markings) and let $\pi: \mls C_{\fM} \to \fM$ be the stack associated to its universal glt curve, so there is a morphism $\mc K \to \fM$ forgetting the map and the weights. Let $\mls C_{\mc K} \to \mc K$ be the  pullback of $\mls C_{\fM}$ and let $f: \mls C_{\mc K} \to \mc X$ be the universal map. There are canonical morphisms of cotangent complexes
\begin{equation}\label{eq:1}
f^*\Omega_{\mc X/B} \to \LL_{\mls C_{\mc K} / \mls C_{\fM
}} \xleftarrow{\sim} \pi^*\LL_{\mc K/\fM}.
\end{equation}
By Lemma \ref{lem:DM} the stack $\mc K$ satisfies the assumptions of Section \ref{sec:duality} 
so we may apply the $(\pi_!, \pi^*)$ adjunction to \eqref{eq:1}. Combined with the ur-Wirthm\"uller isomorphism \eqref{eq:ur-W} this yields a morphism
\begin{equation}\label{eq:ot}
\phi: \pi_!(f^*\Omega_{\mc X/B}) = \R \pi_*(f^*\Omega_{\mc X/B} \otimes^\L \omega_\pi^\bullet) \to \LL_{\mc K/\fM}.
\end{equation}

\begin{lem}\label{lem:ot}
The morphism $\phi: \R \pi_*(f^*\Omega_{\mc X/B} \otimes^\L \omega_\pi^\bullet) \to \LL_{\mc K/\fM}$ is an obstruction theory.
\end{lem}
We will see that this obstruction theory is perfect in Corollary \ref{cor:ots-agree}.

\begin{proof}[Proof of Lemma \ref{lem:ot}]
This follows from the same argument as was used to prove \cite[Thm 4.13]{webb}.
Since the definition of the obstruction theory \eqref{eq:ot} differs formally from that used in \cite{webb}, some discussion is warranted.
Indeed, in \cite[Prop 3.14]{webb} the dualizing object and trace map $(\omega^\bullet_\pi, tr: \R\pi_*\omega_\pi^\bullet \to \mls O_{\mc K})$ are defined by gluing, not adjunction as we have done here, and the obstruction theory $\phi$ is defined using an ``adjunction-like'' morphism of Hom sets
\[
a: \mathrm{Hom}_{\Dqc(\mls C)}(E, \pi^*F) \to \mathrm{Hom}_{\Dqc(\mc M)}(\R \pi_*(E \otimes^{\L} \omega_\pi^\bullet), F),
\]
rather than adjunction. The role of $(\omega^\bullet_\pi, tr: \R\pi_*\omega_\pi^\bullet \to \mls O_{\mc K})$ and $a$ in the  proof of \cite[Thm 4.13]{webb} is twofold. 

First, the pair $(\omega^\bullet_\pi, tr: \R\pi_*\omega_\pi^\bullet \to \mls O_{\mc K})$ is compatible with basechange for a square \eqref{eq:situation} where $\mc M = \mc K$ and $\mc M'$ is an affine scheme, and this enables the commuting diagram \cite[Lem 2.14]{webb} used in \cite[Step 2 of the proof of Thm 4.13]{webb}. Our dualizing object $\omega_\pi^\bullet$ and its adjunction counit have the same compatibility with basechange by Remark \ref{R:2.4.1}. 

Second, formal properties of $a$ are used to demonstrate compatibility of the obstruction theory $\phi$ with the deformation theory of stable maps. But the honest adjunction bijection arising from $(\pi_!, \pi^*)$ agrees with the adjunction-like map $a$ under the ur-Wirthm\"uller isomorphism by \cite[Example 2.11]{webb}. 

In addition to the definition of the obstruction theory, there is another reason why the proof of \cite[Thm 4.13]{webb} might not apply in our context: it is shown in \cite[Thm 4.13]{webb} that the analog of \eqref{eq:ot} is an obstruction theory on the entire moduli of sections---in our case, this would be the entire moduli stack of prestable maps $\mathrm{Map}(\mls C_{\fM}, \mc X_{\fM})$---whereas we only assert an obstruction theory over the substack $\mc K_{g, \ba}(\mc X, d)$. (We are forced to avoid the stack $\mathrm{Map}(\mls C_{\fM}, \mc X_{\fM})$ because it does not satisfy the hypotheses required for basechange of $\omega^\bullet_\pi$.) This difference is relevant in \cite[Step 1 of the proof of Thm 4.13]{webb}; in our case, this step requires us to prove an equivalence between the category of deformations of a map $T \to \mc K_{g, \ba}(\mc X, d)$ and the corresponding category of deformations of $\mls C_T \to \mc X$. These categories are equivalent because the substack 
\[
\mc K_{g, \ba}(\mc X, d) \subseteq \mathrm{Map}_{\fM}(\mls C_{\fM}, \mc X_{\fM})
\]
is open by \cite[Prop 4.4]{OW2}, so deformations of a stable map are still stable.

This shows that the proof of \cite[Thm 4.13]{webb} is compatible with the definitions in the current paper.
\end{proof}

\subsection{Another obstruction theory}
We continue with the notation of Section \ref{sec:OT}.
In this section we define a perfect obstruction theory on $\mc K$ relative to a different base stack $\fN \neq \fM$ and show that it is isomorphic to the $\fM$-relative theory \eqref{eq:ot}.

The base for our second relative obstruction theory will be the stack $\fN$ whose fiber over a scheme $S$ is the groupoid of glt curves of the form
\[
\bC^{1/\br} = (C,\;\{s_i\}_{i=1}^n,\; M_S \to M_S',\; \oplus_{i=1}^n s_{i *} (1/r_i)\mathbb{N})
\]
for some locally constant functions $r_i: S \to \ZZ_{\geq 1}$. It follows from the proof of \cite[Thm 2.31]{OW1} that $\fN \subseteq \fM$ is an open substack and in particular smooth and algebraic. On the other hand, the association $\bC \mapsto \bC^{1/\br}$ defined in \ref{D:freehull} defines a morphism $\fM \to \fN$ and over this a morphism 
\begin{equation}\label{eq:include}
\mc K \to \mathrm{Map}_{\fN}(\mls C^{1/\br}_{\fN}, \;\mc X_{\fN})\end{equation}
where $\mls C^{1/\br}_{\fN}$ is the stack associated to the universal glt curve on $\fN$. Letting $f: \mls C_{\mc K} \to \mc X$ denote the universal map, the morphism \eqref{eq:include} is induced by the composition  $\mls C^{1/\br}_{\mc K} \to \mls C_{\mc K} \xrightarrow{f} \mc X$.
\begin{lem}\label{lem:ot2}
The morphism \eqref{eq:include} is an open embedding.
\end{lem}
\begin{proof}
For $\br^0 \in \ZZ^n_{\geq 1}$ a tuple of integers $(r^0_1, \ldots, r^0_n)$, let $\fN_{\br^0} \subset \fN$ denote the open (by \cite[Thm 2.31]{OW1}) substack of $\fN$ corresponding to glt curves with monoid $\sN = \oplus_{i=1}^n s_{i*} (1/r^0_i)\NN$. (Equivalently, this is the substack of $\fN$ corresponding to curves with monodromies $\br^0$.) The assertion of the lemma is local on $\Map_{\fN}(\mls C^{1/\br}_\fN, \; \mc X_{\fN})$, so if we let $\mc K_{\br^0} \subset \mc K$ denote the preimage of the open substack 
\[\Map_{\fN_{\br^0}}(\mls C^{1/\br}_{\fN_{\br^0}},\; \mc X_{\fN_{\br^0}}) \subseteq \Map_{\fN}(\mls C^{1/\br}_\fN, \; \mc X_{\fN}),\]
it is enough to show that the morphism $\mc K_{\br^0} \to \Map_{\fN_{\br^0}}(\mls C^{1/\br}_{\fN_{\br^0}},\; \mc X_{\fN_{\br^0}})$ is an open embedding.

Since stability is an open condition (\cite[Prop 4.4]{OW2}) and  monodromies are locally constant (Lemma \ref{lem:loc-const}), there is an open substack $\mc U \subseteq \Map_{\fN_{\br^0}}(\mls C^{1/\br}_{\fN_{\br^0}},\; \mc X_{\fN_{\br^0}})$ whose fiber over a scheme $T \to \fN_{\br^0}$ consists of morphisms $f: \mls C^{1/\br^0}_T \to \mc X$ such that (1) the coarse space of $\mls C$ has genus $g$ and $n$ marked points and the coarse map $f:C_T \to X$ has degree $d$, (2)
$f$ is representable away from the marked points, and (3) if
\[
\mls C^{1/\br^0}_T \to \mls C^\dagger_T \xrightarrow{f^\dagger} \mc X
\]
is the relative coarse moduli factorization of $f$, then $f^{\dagger}$ is stable and $\mls C^\dagger_T$ has monodromies $\br^0$ (note that $\mls C^\dagger$ is canonically the stack associated to a glt curve by \cite[Prop 6.11]{OW1}). Note that since $f$ is representable away from the marked points the morphism $\mls C^{1/\br^0}_T \to \mls C^\dagger_T$ is an isomorphism away from the marked points. There is a morphism 
\begin{equation}\label{eq:project}
\mc U \to \mc K_{\br^0}
\end{equation}
sending a map $f: \mls C^{1/\br^0}_T \to \mc X$ to the induced stable map $(\bC^\dagger, f^\dagger)$. The morphism \eqref{eq:include} factors through $\mc U$ and in fact \eqref{eq:include} followed by \eqref{eq:project} is the identity on $\mc K_{\br^0}$ by \cite[Prop 6.11]{OW1}. Conversely, \eqref{eq:project} followed by \eqref{eq:include} is the identity since for an object of $\mc U$ the monodromies of $\mls C^\dagger$ are required to be $\br^0$. So $\mc K_{\br^0}$ is isomorphic to $\mc U$.

\end{proof}

We now denote universal curves and maps as in the diagram 
\[
\begin{tikzcd}
&\arrow[dl, "f^{1/\br}"'] \mls C^{1/\br}_{\mc K} \arrow[r] \arrow[d, "q"] & \mls C^{1/\br}_{\fM} \arrow[r] \arrow[d] & \mls C^{1/\br}_{\fN} \arrow[dd]\\
\mc X& \arrow[l, "f"] \mls C_{\mc K} \arrow[r] \arrow[d, "\pi"] & \mls C_{\fM} \arrow[d] & \\
&\mc K \arrow[r] & \fM \arrow[r] & \fN.
\end{tikzcd}
\]
where the squares are fibered and we define $\pi^{1/\br} := \pi \circ q$. As in Section \ref{sec:OT}, the adjoint of the composition of canonical morphisms
\[
f^{1/\br*}\Omega_{\mc X/B} \to \LL_{\mls C^{1/\br}_{\mc K} / \mls C^{1/\br}_{\fN
}} \xleftarrow{\sim} \pi^{1/\br*}\LL_{\mc K/\fN}
\]
is a morphism 
\begin{equation}\label{eq:ot2}
\phi^{1/\br}: \quad \pi^{1/\br}_!(f^{1/r*}\Omega_{\mc X/B}) = \R \pi^{1/\br}_*(f^{1/\br*}\Omega_{\mc X/B} \otimes^\L \omega_{\pi^{1/\br}}^\bullet) \to \LL_{\mc K/\fN}.
\end{equation}

\begin{thm}\label{thm:pot}
The morphism \eqref{eq:ot2} is a perfect obstruction theory with a global resolution.
\end{thm}

\begin{lem}\label{lem:line-bundle}
The dualizing complex $\omega^\bullet_{\pi^{1/\br}}$ on $\mls C^{1/\br}_{\mc K}$ is a line bundle in degree -1.
\end{lem}
\begin{proof}
Because of the base change isomorphism \eqref{eq:bc}, we can replace $\mc K$ with an affine scheme. From here we imitate the proof of \cite[Lem 3.12]{webb}. Let $\mls C^{1/\br} \to C$ be the coarse moduli map. From the local description of $\mls C^{1/\br}$ in \cite[(3.6.4)]{OW1}, for any geometric point of $C$ whose image is marked, there is an open immersion $U = \Spec(R) \to C$ such that $\mls C^{1/\br} \times_C U$ is equal to $[V/\prod_{i=1}^n \mu_{r_i}]$, where
\[
V = \Spec(A), \quad \quad \quad \quad A = R[x_1, \ldots, x_n]/(x_1^{r_1}-t_1, \ldots, x_n^{r_n}-t_n),
\]
for some positive integers $r_i$ and elements $t_i \in R$. Here $n$ is the number of sections of $C \to \mc K$ that meet $U$, not the total number of sections. The  group $\mu_{r_i}$ acts on the variable $x_i \in A$ with weight 1.

Following the proof of \cite[Lem 3.12]{webb}, we see that it is enough to show that the dualizing complex for the finite morphism $\Spec(A) \to \Spec(R)$ is represented by a line bundle in degree zero, or equivalently that the complex of $A$-modules $\R \mc Hom_R(A, R)$ is represented by $A$ in degree zero. Indeed, $A$ is a free $R$-module with basis
\begin{equation}\label{eq:basis}
\left\{\;\prod_{i=1}^n x_i^{a_i} \mid a_i < r_i \;\right\},
\end{equation}
so $\R \mc Hom_R(A, R)$ is represented by the $A$-module $Hom_R(A, R)$ in degree zero. Define an $A$-module homomorphism\footnote{
We note that when $n=1$, the second paragraph of the proof of \cite[Lem 3.13]{webb} erroneously identifies the homomorphism $1 \mapsto [-]_1$ as an isomorphism.
}
\begin{equation}\label{eq:iso}
A \to Hom_R(A, R) \quad \quad \quad \quad 1 \mapsto [-]_{\prod_{i=1}^n x_i^{r_i-1}},
\end{equation}
where $[-]_{\prod_{i=1}^n x_i^{r_i-1}} \in Hom_R(A, R)$ is the homomorphism that takes the coefficient of ${\prod_{i=1}^n x_i^{r_i-1}}.$ We claim that \eqref{eq:iso} is an isomorphism. Note that \eqref{eq:iso} sends $p(\bx) \in A$ to the homomorphism $f(\bx) \mapsto [f(\bx) p(\bx)]_{\prod_{i=1}^n x_i^{r_i-1}}.$ Hence if $p(\bx)$ maps to zero under \eqref{eq:iso}, we have $[b(\bx) p(\bx)]_{\prod_{i=1}^n x_i^{r_i-1}}=0$ for every monomial $b(\bx)$ in the basis \eqref{eq:basis}. It follows that $p(\bx)=0$, so \eqref{eq:iso} is injective. To show it is surjective it is enough to show that $[-]_{b(\bx)}$ is in the image for every monomial $b(\bx)$ in the basis \eqref{eq:basis},  but $[-]_{\prod_{i=1}^n x_i^{a_i}}$ is the image of $\prod_{i=1}^nx_i^{r_i-a_i-1}.$

\end{proof}

\begin{proof}[Proof of Theorem \ref{thm:pot}]
The argument that \eqref{eq:ot2} is an obstruction theory proceeds as in Lemma \ref{lem:ot}, using Lemma \ref{lem:ot2} in the last step. To see that \eqref{eq:ot2} is perfect, we use Lemma \ref{lem:line-bundle}, so $f^{1/\br*}\Omega_{\mc X/B} \otimes^\L \omega^\bullet_{\pi^{1/\br}}$ is known to be a vector bundle in degree -1. Then the argument in \cite[Lem 5.0.3]{CJW} shows that $\R\pi^{1/\br}_*$ applied to this bundle is perfect of tor amplitude $[-1, 0]$, and in fact has a global resolution. 
\end{proof}

The next result says that 
the obstruction theories $\phi$ and $\phi^{1/\br}$ (defined in \eqref{eq:ot} and \eqref{eq:ot2}) are isomorphic.
\begin{thm}\label{T:iso-of-phis}
There is an isomorphism $\pi^{1/r}_!(f^{1/r*}\Omega_{\mc X/B}) \to \pi_!(f^{*}\Omega_{\mc X/B})$ fitting into a commuting diagram
\[
\begin{tikzcd}
\pi^{1/r}_!(f^{1/r*}\Omega_{\mc X/B}) \arrow[r, "\sim"] \arrow[d, "\phi^{1/r}"'] & \pi^{}_!(f^{*}\Omega_{\mc X/B}) \arrow[d, "\phi"] \\
\LL_{\mc K/\fN} \arrow[r, "\sim"] & \LL_{\mc K/\fM}
\end{tikzcd}
\]
where the bottom arrow is the canonical map and is also an isomorphism.
\end{thm}

\begin{proof} 
The existence of the commuting diagram and the fact that the top arrow is an isomorphism follow from \cite[Lem 3.3.1]{LW2}, using the fact that $\mls C^{1/\br}_{\mc K} \to \mls C_{\mc K}$ is a relative coarse moduli morphism and so the canonical map 
\[
\mls O_{\mls C_\mc K} \to \R q_* \mls O_{\mls C^{1/\br}_{\mc K}}
\]
is an isomorphism.

To show that
the canonical map $\LL_{\mc K/\fN} \to \LL_{\mc K/\fM}$ is an isomorphism, it suffices to prove that the relative cotangent complex $\LL_{\fM/\fN}$ is zero. By \cite[Thm 2.31]{OW1} the stacks $\fM$ and $\fN$ have Zariski open covers by stacks where the monoid of the glt curve has a global chart given by an admissible monoid. If $\fM_N \subseteq \fM$ (resp. $\fN_N \subseteq \fN$) is the open substack of curves with chart $N$, and if $N$ has monodromies $\br^N$, then the morphism $\fM \to \fN$ restricts to an isomorphism $\fM_N \to \fN_{\oplus (1/r^N_i) \NN}$. Thus $\LL_{\fM/\fN}|_{\fM_N}$ is zero.

\end{proof}
\begin{cor}\label{cor:ots-agree}
The $\fM$-relative obstruction theory $\phi$ on $\mc K$ is perfect. Moreover the relative perfect obstruction theories $\phi$ and $\phi^{1/r}$ induce the same virtual class.
\end{cor}
\begin{proof}This is immediate from Theorems \ref{thm:pot} and \ref{T:iso-of-phis}.
\end{proof}

\section{Evaluation maps}
\label{sec:eval}
Recall from \cite[Def 2.1]{AOV} (cf. \cite[Def 4.1.2]{AV02}) the definition of a \emph{twisted curve}. In our language, a twisted curve is a glt curve with distinct markings; formally, if $\bC$ is such a glt curve, the associated twisted curve is a tuple $(\mls C, \{\Sigma_i\}_{i=1}^n)$ where $\mls C$ is the stack associated to $\bC$ and $\Sigma_i \subset \mls C$ is a certain closed substack with coarse space the image of $s_i$. Moreover, $\Sigma_i$ is a gerbe over $S$, called the \emph{gerbe at the $i$th marking}.
Also, recall from \cite[Sec 6.1.3]{AGV08} that in the Abramovich-Vistoli theory of twisted stable maps there is a morphism of algebraic stacks
\[
\Phi: \overline{\mc M}_{g, n}(\mc X, d) \to \cK_{g, n}(\mc X, d)
\]
where \begin{itemize}
\item the groupoid fiber of the right side, over a scheme $S$, is tuples $(\mls C, \{\Sigma_i\}_{i=1}^n, f: \mls C \to \mc X)$ where $(\mls C, \{\Sigma_i\}_{i=1}^n)$ is a twisted curve and $f: \mls C \to \mc X$ is a representable morphism such that geometric fibers of the induced map $C \to X$ have degree $d$ and are stable; 
\item the groupoid fiber of the left side, over a scheme $S$, is tuples $(\mls C, \{\Sigma_i\}_{i=1}^n, f: \mls C \to \mc X, \{\sigma_i\}_{i=1}^n)$ where $\mls C, \Sigma_i$, and $f$ are as before and $\sigma_i: S \to \mls C$ is a morphism factoring through $\Sigma_i$;
\item the morphism $\Phi$ is the forgetful map.
\end{itemize}
In fact, $\overline{\mc M}_{g, n}(\mc X, d)$ is by definition the fiber product
\[
\overline{\mc M}_{g, n}(\mc X, d) := \Sigma_1 \times_{\mc K_{g, n}(\mc X, d)} \Sigma_2 \times_{\mc K_{g, n}(\mc X, d)} \ldots \times_{\mc K_{g, n}(\mc X, d)} \Sigma_n
\]
where the $\Sigma_i$ are substacks of the universal twisted curve on $\mc K_{g, n}(\mc X, d).$
Moreover the stack $\mc K_{g, n}(\mc X, d)$ is equipped with evaluation maps $\{ev_i^{\mc K}\}_{i=1}^n$ to the rigidified cyclotomic inertia stack of $\mc X$ (given by restricting $f: \mls C \to \mc X$ to the gerbe at the $i$th marking), while $\overline{\mc M}_{g, n}(\mc X, d)$ is equipped with evaluation maps $\{ev_i\}_{i=1}^n$ to the nonrigidified cyclotomic inertia stack of $\mc X$ (given as before, except now the presence of the section $\sigma_i$ ensures that the gerbes are trivial). 


We modify the above story about twisted stable maps to include weighted twisted stable maps as follows. The key construction is summarized in Proposition \ref{prop:summary}.
\begin{prop}[Lemmas \ref{lem:eval2} and \ref{lem:eval3} below]\label{prop:summary}
Let $\bC$ be a glt curve over an algebraic stack $S$, and  let $(r_1, \ldots, r_n)$ be its monodromies. For $i=1, \ldots, n$ there is
\begin{itemize}
\item a closed substack $\Sigma_i \subseteq \mls C$ whose induced map of coarse moduli is $s_i: S \to C$, and
\item an injective homomorphism $(\mu_{r_i})_{\Sigma_i} \to \In(\Sigma_i/S)$ of group schemes over $\Sigma_i$, where $\In(\Sigma_i/S)$ is the relative inertia stack of $\Sigma_i$ over $S$, with the property that if $\bar s \to S$ is a geometric point and $\eta$ is an element of the associated monoid $N_{\bar s}$ defined in Section \ref{sec:line-bundles}, then $\mu_{r_i}$ acts on $\mls L_\eta|_{s_i(\bar s)}$ via the $r_i\eta_i$th power homomorphism. 
\end{itemize}
Formation of $\Sigma_i$ and $(\mu_{r_i})_{\Sigma_i} \to \In(\Sigma_i/S)$ commute with basechange on $S$.
\end{prop}
Using the $\Sigma_i$ associated to the universal glt curve on $\mc K_{g, \ba}(\mc X, d)$ we define
\[
\widetilde{\mc K}_{g, \ba}(\mc X, d) = \Sigma_1 \times_{\mc K_{g,  \ba}(\mc X, d)} \Sigma_2 \times_{\mc K_{g, \ba}(\mc X, d)} \ldots \times_{\mc K_{g, \ba}(\mc X, d)} \Sigma_n.
\]
We have a morphism of stacks
\[
\widetilde{\mc K}_{g, \ba}(\mc X, d) \xrightarrow{pr_i} \Sigma_i \to \mls C \xrightarrow{f} \mc X
\]
and the basechange  of the injective homomorphism $(\mu_{r_i})_{\Sigma_i} \to \In(\Sigma_i/K_{g, \ba}(\mc X, d))$ to $\widetilde{\mc K}_{g, \ba}(\mc X, d)$ induces an injective homomorphism 
\[(\mu_{r_i})_{\widetilde{\mc K}_{g, \ba}(\mc X, d)} \to \In(\mc X)_{\widetilde{\mc K}_{g, \ba}(\mc X, d)}.\]
This defines the $i$th evaluation map $ev_i: \widetilde{\mc K}_{g, \ba}(\mc X, d) \to \In_{\mu_{r_i}}(\mc X)$, where $\In_{\mu_{r_i}}(\mc X)$ is the $r_i$th cyclotomic inertia stack. For more details, see Section \ref{sec:eval-specifics}.

\begin{rem}
We were not able to construct canonical evaluation morphisms from $\mc K_{g,  \ba}(\mc X, d)$ to the rigidified inertia stack of $\mc X$. 
\end{rem}

\subsection{Construction of $\Sigma_i$}\label{sec:sigma}

Recall from Section \ref{sec:line-bundles} the definition of the stack $\mls S_N$ associated to an admissible monoid $N$.
Let $\bC$ be a generalized log twisted curve over an algebraic stack $S$ with monodromies $\br = (r_1, \ldots, r_n)$. 
Let $D_i \subseteq C$ be the scheme-theoretic image of $s_i$, and define
\[
\Sigma_i^{1/\br} := D_i \times_{[\AA_\ZZ^{n-1}/\Gm^n]} [\AA_\ZZ^{n-1}/\Gm^n]
\]
where ${[\AA_\ZZ^{n-1}/\Gm^n]}$ is the closed substack of $ \mls S_{\NN^n}$
where the $i$th coordinate is zero and the morphism 
$D_i \to {[\AA_\ZZ^{n-1}/\Gm^n]}$, followed by the inclusion of this substack, is the restriction of
$C \to \mls S_{\NN^n}$. The map $[\AA_\ZZ^{n-1}/\Gm^n] \to [\AA_\ZZ^{n-1}/\Gm^n]$ is the restriction of the morphism $\mls S_{\NN^n} \to \mls S_{\NN^n}$ induced by $\cdot \br: \NN^n \to \NN^n$.
There is a commuting square (not fibered!)
\[
\begin{tikzcd}
{[\AA^{n-1}/\Gm^n]} \arrow[r] \arrow[d, "\cdot \br"'] & \mls S_{\NN^n} \arrow[d, "\cdot \br"] \\
{[\AA^{n-1}/\Gm^n]} \arrow[r] & \mls S_{\NN^n}
\end{tikzcd}
\]
that induces a morphism $\Sigma_i^{1/\br} \to \mls C^{1/\br}$. (Here, $\mls C^{1/\br}$ is the stack associated to the glt curve $\bC^{1/\br}$ from Definition \ref{D:freehull}.)
Finally, define $\Sigma_i \to \mls C$ to be the relative coarse moduli space of the composition
\[
\Sigma_i^{1/\br} \to \mls C^{1/\br} \to \mls C.
\]
Note that formation  of  $\Sigma_i$ commutes with base  change on $S$. We will show in Lemma \ref{lem:eval2} that the morphism $\Sigma_i \to \mls C$ is a closed embedding. This result is a corollary of the following description of $\Sigma_i$.

\begin{lem}\label{lem:chart-for-sigma}
If the sheaf of monoids $\mls N$ on $C$ has a global chart given by $N \subseteq \Q^n_{\geq 0}$, then $\Sigma_i$ is the fiber product
\begin{equation}\label{eq:defsigma}
\begin{tikzcd}
\Sigma_i  \arrow[d] \arrow[r] & {[\Spec(\ZZ[N \cap \NN^{n-1}])/D(N^{gp})]}  \arrow[d] \\
D_i \arrow[r] & {[\AA_\ZZ^{n-1}/\Gm^n]}.
\end{tikzcd}
\end{equation}
Here, $N \cap \NN^{n-1}$ is the submonoid of $\oplus_{i=1}^n (1/r_i)\NN$ consisting of elements of $N$ whose $i$th coordinate is zero.
The morphism $\Sigma_i \to \mls C$ is induced by a commuting (not fibered) square
\begin{equation}\label{eq:next}
\begin{tikzcd}
{[\Spec(\ZZ[N \cap \NN^{n-1}])/D(N^{gp})]} \arrow[r] \arrow[d] & \mls S_N \arrow[d] \\
{[\AA^{n-1}_{\ZZ}/\Gm^n]} \arrow[r] & \mls S_{\NN^n}.
\end{tikzcd}
\end{equation}
where the left vertical arrow  is induced by the inclusion $\NN^{n-1} \to \oplus_{i=1}^n (1/r_i) \NN$ of integral vectors whose $i$th coordinate is zero, and the top horizontal arrow is  induced by the ring surjection $\ZZ[N] \to \ZZ[N \cap \NN^{n-1}]$ with kernel generated by $x^{\eta} \in \ZZ[N]$ for $\eta \in N$ with $\eta_i >0$.
\end{lem}

\begin{proof}
To prove the lemma, it is enough to show that there is a tower of commuting cubes
\begin{equation}\label{eq:chart-for-sigma}\begin{tikzcd}[row sep={23,between origins}, column sep={100,between origins}]
      & {[\AA^{n-1}_\ZZ/\Gm^n]} \ar{rr}\ar{dd} & & \mls S_{\NN^n} \ar{dd} \\
    \Sigma_i^{1/\br} \ar[crossing over]{rr} \arrow{ur}\ar{dd} & & \mls C^{1/\br, sm} \arrow{ur}\\
      & {[\Spec(\ZZ[N \cap \NN^{n-1}])/D(N^{gp})]} \ar{rr}\ar{dd} & & \mls S_N \ar{dd} \\
    \Sigma_i \ar[crossing over]{rr} \arrow[ur, dashrightarrow] \ar{dd} & & \mls C^{sm} \arrow{ur}\ar[from=uu,crossing over]\\
      & {[\AA^{n-1}_\ZZ/\Gm^n]} \ar{rr} & &  \mls S_{\NN^n} \\
    D_i \ar{rr} \arrow{ur} && C^{sm}\arrow{ur} \ar[from=uu,crossing over]
\end{tikzcd}
\end{equation}
where the squares on the bottom, top, left, and right sides are all fibered (but squares on the front and back are not fibered in general). Here $C^{sm}$ is the open subspace of $C$ equal to the complement of points that are nodes in their fibers, and $\mls C^{sm}$ and $\mls C^{1/\br, sm}$ are defined so that the squares on the right are fibered.

A priori, we have a commuting diagram as above, excepting the dashed arrow, and all claimed fibered squares and rectangles that do not include this arrow are known to be fibered. In particular the (diagonal) ``square'' with vertices $\Sigma_i^{1/\br}, [\AA^{n-1}/\Gm^n], \mls S_{N}$, and $\mls C$ is fibered. A dashed arrow making the diagram fibered will exist if $[\Spec(\ZZ[N \cap \NN^{n-1}])/D(N^{gp})]$ is the relative coarse moduli space for the composition
\begin{equation}\label{eq:compute-relcrs}
[\AA^{n-1}_{\ZZ}/\Gm^n] \to \mls S_{\NN^n} \to \mls S_N.
\end{equation}
This is because relative coarse moduli commutes with base change for tame morphisms. 

To compute the relative coarse space of \eqref{eq:compute-relcrs}, define
\[
G^T := \ker(\; \Gm^n \to D(N^{gp})\;) = D(\mathrm{coker}(\; N^{gp} \to \ZZ^n\;))
\]
where the homomorphism $N^{gp} \to \ZZ^n$ is the one induced by the inclusion $N \subseteq \oplus_{i=1}^n 1/r_i \NN$. By the proof of \cite[Prop 3.6]{AOV} the relative coarse space of \eqref{eq:compute-relcrs} is the stack quotient of the geometric quotient $\AA^{n-1}_{\ZZ}/G^T$ by $\Gm^n/G^T$. By construction the group quotient $\Gm^n/G^T$ is $D(N^{gp})$. 

Moreover, the action of $G^T $ on $\AA^{n-1}_\ZZ$ is given by the composition of ring homomorphisms
\[
\begin{gathered}
\ZZ[\NN^{n-1}] \to \ZZ[\ZZ^n] \otimes \ZZ[\NN^{n-1}] \to \ZZ[\ZZ^n/N^{gp}] \otimes \ZZ[\NN^{n-1}]\\
x^\eta \quad \mapsto \quad t^{\widetilde \eta} \otimes x^\eta \quad \mapsto \quad t^{[\widetilde{\eta}]} \otimes x^\eta
\end{gathered}
\]
where for $\eta \in \NN^{n-1}$ we have used $x^\eta \in \ZZ[\NN^{n-1}]$ to denote the corresponding monomial, $t^{\widetilde \eta} \in \ZZ[\NN^n]$ is the monomial corresponding to the lift $\widetilde \eta$ of $\eta$ with 0 in the $i$th coordinate, and $[\widetilde \eta] \in \ZZ^n/N^{gp}$ is the corresponding equivalence class. We have $t^{[\widetilde \eta]} \otimes x^\eta = 1 \otimes x^\eta$ if and only if $[\widetilde \eta] = [0]$, if and only if  $\widetilde \eta \in N^{gp}$, if and only if $\widetilde \eta \in N^{gp} \cap \NN^{n-1}$.

\end{proof}

\begin{rem}\label{rmk:reduced-substack}
The square \eqref{eq:next} is not fibered, but ${[\Spec(\ZZ[N \cap \NN^{n-1}])/D(N^{gp})]}$ is the reduction of the fiber product $[\AA^{n-1}_\ZZ/\Gm^n] \times_{\mls S_{\NN^n}} \mls S_N$. 
\end{rem}

\begin{lem}\label{lem:eval2}
The morphism $\Sigma_i \to \mls C$ is a closed embedding with induced coarse moduli morphism the inclusion $D_i \to C$. 
\end{lem}
\begin{proof}
The statement can be checked Zariski locally on $S$, so we can assume $\mls N$ has a global  chart and use Lemma \ref{lem:chart-for-sigma}. In this setting $\Sigma_i \to \mls  C$ is a closed embedding since the top arrow in \eqref{eq:next} is a closed embedding and the middle horizontal square in \eqref{eq:chart-for-sigma} is fibered. 

The morphism $\Sigma_i \to  D_i$ is a coarse moduli space because $[\Spec(\ZZ[N \cap  \NN^{n-1}])/D(N^{gp})] \to [\AA^{n-1}_\ZZ/\Gm^n]$ is a relative coarse moduli map, as can be  checked with an argument analogous to what was used in Lemma \ref{lem:chart-for-sigma}: the key computation is that $\ker( D(N^{gp}) \to \Gm^n) = D(\mathrm{coker}(\ZZ^n \to  N^{gp}))$ acts on $\ZZ[N \cap \NN^{n-1}]$ by 
\begin{equation}\label{eq:Ngp-action}
\begin{gathered}
\ZZ[N\cap \NN^{n-1}] \to \ZZ[N^{gp}] \otimes \ZZ[N \cap\NN^{n-1}] \to \ZZ[N^{gp}/\ZZ^n] \otimes \ZZ[N \cap \NN^{n-1}]\\
x^\eta \quad \mapsto \quad t^{ \eta} \otimes x^\eta \quad \mapsto \quad t^{[{\eta}]} \otimes x^\eta
\end{gathered}
\end{equation}
so $x^\eta$ is fixed if and only if $[\eta] = [0]$ in $N^{gp}/\ZZ^n$, if and only if $\eta \in \NN^{n-1} \subseteq  \oplus_{i=1}^n (1/r_i)\NN \simeq \NN^n$.
\end{proof}

\subsection{Construction of $(\mu_{r_i})_{\Sigma_i} \to \In(\Sigma_i/S)$}
Let $\bC$ be a generalized log twisted curve over an algebraic stack $S$ with monodromies $\br = (r_1, \ldots, r_n)$. The monoid $N_{\bar s}$ and line bundles $\mls L_\eta$ appearing in the lemma below were defined in Section \ref{sec:line-bundles}.

\begin{lem}\label{lem:eval3}
There is an injective homomorphism $(\mu_{r_i})_{\Sigma_i} \to \In(\Sigma_i/S)$  
 with the property that if $\bar s \to S$ is a geometric point and $\eta$ is an element of the associated monoid $N_{\bar s}$, then $\mu_{r_i}$ acts on $\mls L_\eta|_{s_i(\bar s)}$ via the $r_i\eta_i$th power homomorphism. 
\end{lem}
\begin{proof}
We will construct the desired homomorphism Zariski locally on $\Sigma_i$ (in neighborhoods where $\mls N$ has a global chart) and show that these homomorphisms glue. In fact, the most natural homomorphism given our conventions is the ``wrong'' one, and at the end of the proof we will correct it by precomposing with the involution of $(\mu_{r_i})_{\Sigma_i}$.

If the sheaf of monoids $\mls N$ on $C$ has a global chart $N \subseteq \Q^n_{\geq 0}$, then by Lemma \ref{lem:chart-for-sigma} $\Sigma_i \to D_i$ is the pullback of $\mathcal{A}_N \to [\AA^{n-1}_{\ZZ}/\Gm^n]$, where
\[
\mc A_N := {[\Spec(\ZZ[N \cap \NN^{n-1}])/D(N^{gp})]}.
\]
So it is enough to find an injective homomorphism
\begin{equation}\label{eq:inj-hom}
(\mu_{r_i})_{\mc A_N} \to \ker(\;\In(\mc A_N) \to \In([\AA^{n-1}_\ZZ/\Gm^n])_{\mc A_N}\;).
\end{equation}
(Note that the right hand side is the relative inertia stack of the rightmost vertical arrow in \eqref{eq:defsigma}, and relative inertia is preserved by arbitrary pullback).

Let $N^i$ be the projection of $N$ to the $i$th coordinate. Then $D((N^i)^{gp})$ acts trivially on $\Spec(\ZZ[N  \cap \NN^{n-1}])$: this follows from the definition of the action (given by the first arrow in \eqref{eq:Ngp-action}), using that $N \cap \NN^{n-1}$ is the submonoid of $N$ of elements whose $i$th coordinate is equal to zero.
Now let $D(\ZZ) \subset \Gm^n$ denote the $i$th factor of this torus. It is clear that we have an inclusion $D(\ZZ)_{[\AA^{n-1}_\ZZ/\Gm^n]} \to \In([\AA^{n-1}_\ZZ/\Gm^n])$, and the group homomorphism $D(N^{gp}) \to \Gm^n$ sends $D((N^i)^{gp})$ to $D(\ZZ)$. From the commuting diagram
\[
\begin{tikzcd}
D((N^i)^{gp})_{\mc A_N} \arrow[r] \arrow[d] & D(\ZZ)_{\mc  A_N} \arrow[d] \\
\In(\mc A_N) \arrow[r] & \In([\AA^{n-1}_\ZZ/\Gm^n])_{\mc A_N}
\end{tikzcd}
\]
we get an inclusion
\begin{equation}\label{eq:inj-hom2}
\ker(\; D((N^i)^{gp}) \to D(\ZZ)\;)_{\mc A_N} \to \ker(\;\In(\mc A_N) \to \In([\AA^{n-1}_\ZZ/\Gm^n])_{\mc A_N}\;).
\end{equation}
But
\[
\ker(\; D((N^i)^{gp}) \to D(\ZZ)\;) = D(\mathrm{coker}(\;\ZZ \to (N^i)^{gp} \;)) = \mu_{r_i}
\]
since, from the definition of monodromy at the $i$th marking, we have $(N^i)^{gp} = (1/r_i) \ZZ$. So \eqref{eq:inj-hom2} is the desired homomorphism \eqref{eq:inj-hom}. Observe that the 1-dimensional torus $D((N^i)^{gp})$ has a canonical coordinate induced by $N^i \subseteq (N^i)^{gp}$ and that $\mu_{r_i}$ is the group of $r_i$th roots of unity in this torus; we call this Statement (*).


To show that these inclusions $(\mu_{r_i})_{\Sigma_i} \to \In(\Sigma_i/S)$ glue, suppose the sheaf of monoids $\mls N$ on $C$ has charts given by two different monoids $M$ and $N$ (necessarily with the same monodromies). It is enough to consider the case $M \subseteq N \subseteq \Q^n_{\geq 0}$. Our assumptions imply the existence  of a fiber diagram
\[
\begin{tikzcd}[row sep = 12pt]
\Sigma_i \arrow[r] \arrow[d, equals] & {[\Spec(\ZZ[N \cap \NN^{n-1}])/D(N^{gp})]} \arrow[d] \\
\Sigma_i \arrow[r] \arrow[d]  & {[\Spec(\ZZ[M  \cap \NN^{n-1}])/D(M^{gp})]} \arrow[d] \\
D_i \arrow[r] & {[\AA^{n-1}_\ZZ/\Gm^n].}
\end{tikzcd}
\]
To show that the inclusions $(\mu_{r_i})_{\Sigma_i} \to \In(\Sigma_i/S)$ agree (i.e., are compatible with the identity automorphism of $\mu_{r_i}$), it is enough (because of Statement (*) ) to show that the surjection $D(N^{gp}) \to D(M^{gp})$ identifies $D((N^i)^{gp}) \subseteq D(N^{gp})$  with $D((M^i)^{gp}) \subseteq D(M^{gp})$ in a way that preserves the canonical coordinate. But this is true since $M$ and $N$ are global charts for the same $\mls N$: their projections $M^i$ and $N^i$ are both equal to $(1/r_i)\NN$. 

Finally, we need to check that the constructed homomorphism $(\mu_{r_i})_{\Sigma_i} \to \In(\Sigma_i/S)$ induces the correct action of $(\mu_{r_i})_{\Sigma_i}$ on $\mls L_\eta$. In an affine neighborhood $\Spec(A)$ of $C$ meeting the image of $s_i$ where the ideal sheaves of the markings are trivial, $\mls L_\eta^\vee$ is the free $A$-module with basis element $x^\eta$. An element $\zeta \in \mu_{r_i}$ acts on $x^\eta$ by $\zeta^{r_i\eta_i}x^\eta$, but this is our desired action on $\mls L_\eta$, not on $\mls L_\eta^\vee$. So we precompose our constructed homomorphism $(\mu_{r_i})_{\Sigma_i} \to \In(\Sigma_i/S)$ with the involution $\zeta \mapsto \zeta^{-1}$ to get the correct homomorphism. 
\end{proof}

\subsection{Evaluation maps}\label{sec:eval-specifics}

We can now define evaluation maps. In fact, we will define a generalization of the evaluation maps for non-representable morphisms $\mls C \to \cX$. This generalization will make apparent the functorial nature of the evaluation maps.

\begin{defn}\label{def:eval}
Let $\bC$ be a glt curve over an algebraic stack $S$ and let $f: \sC \to \mc X$ be a morphism from the associated stack. Let $\Sigma_i \subseteq \mls C$ be the closed substacks of Lemma \ref{lem:eval2}. 
\begin{itemize}
\item The \emph{evaluation modification} $\widetilde{S}$ of $S$ is the fiber product
\[
\widetilde{S} := \Sigma_1 \times_S \Sigma_2 \times_S \ldots \times_S \Sigma_n.
\]
\item The $i$th \emph{gerbe mapping to $\cX$} is the morphism $(B\mu_{r_i})_{\widetilde S} \to \mc X$ induced by the compositions $\widetilde{S} \xrightarrow{pr_i} \Sigma_i \to \mls C \to \mc X$ and 
\begin{equation}\label{eq:gerbe-in-X}
 (\mu_{r_i})_{\widetilde{S}} \to \In(\Sigma_i/S)_{\widetilde{S}} \to  \In(\Sigma_i)_{\widetilde{S}} \to \In(\mls C)_{\widetilde{S}} \xrightarrow{f} \In(\mc X)_{\widetilde{S}},
\end{equation}
where  $(\mu_{r_i})_{\widetilde{S}} \to \In(\Sigma_i/S)_{\widetilde{S}}$ is the basechange of the morphism $(\mu_{r_i})_{\Sigma_i} \to \In(\Sigma_i/S)$ in Lemma \ref{lem:eval3} along the $i$th projection $pr_i$. We use $f_i$ to denote the composition \eqref{eq:gerbe-in-X}.
\item 
If the composition \eqref{eq:gerbe-in-X} is  injective, then we say the $i$th \emph{evaluation map is defined} and write $ev_i: \widetilde{S} \to \In_{\mu_{r_i}}(\mc X)$ for the morphism corresponding to  \eqref{eq:gerbe-in-X}.
\end{itemize}
\end{defn}

\begin{lem}\label{lem:eval4}
Let $\bC$ be a glt curve over an algebraic stack $S$ and let $f: \sC \to \mc X$ be a representable morphism from the associated stack. Then for all $i = 1, \ldots, n,$ the $i$th evaluation map is defined.
\end{lem}
\begin{proof}
The first arrow in \eqref{eq:gerbe-in-X} is  injective by Lemma \ref{lem:eval3}, the second is the inclusion of relative inertia into inertia, and the third and fourth arrows are injective because $\Sigma_i \to \mls C$ and $\mls C \to \mc X$ are representable, respectively.
\end{proof}

Applying Lemma \ref{lem:eval4} to the universal glt curve on ${\mc K}_{g, \ba}(\mc X, d)$ yields the evaluation maps $ev_i: \widetilde{\mc K}_{g, \ba}(\mc X, d) \to \In_{\mu_{r_i}}(\mc X)$ discussed in Section \ref{sec:eval}.

\subsection{Functoriality of evaluation maps}
The next result should be read as a functoriality property of the $i$th gerbe mapping to $\mc X$. 

\begin{lem}\label{lem:eval-functoriality}
Let $\bC$ and $\bD$ be glt curves over an algebraic stack $S$ with monodromies $\{r_i\}$ and $\{\rho_i\}$, respectively, let $f: \mls C \to \mc X$ and $g:\mls D \to \mc X$ be morphisms, and let $\bC \to \mathbf{D}$ be a contraction with induced morphism $Q: \mls C \to \mls D$ such that $g \circ Q = f$. Let $\widetilde{S}^{\mls C}$ (resp. $\widetilde{S}^{\mls D}$) be the evaluation modification corresponding to $\mls C$ (resp. to $\mls D$). There is a morphism  $\widetilde{S}^{\mls C} \to \widetilde{S}^{\mls D}$ and for each $i$  a surjective group homomorphism $(\mu_{r_i})_{\widetilde S^{\mls C}} \to (\mu_{\rho_i})_{\widetilde S^{\mls C}}$ commuting with the homomorphisms \eqref{eq:gerbe-in-X} to $\In(\mc X)_{\widetilde{S}^{\mls C}}$.
\end{lem}
\begin{proof}
We first construct the dashed arrow in the commuting diagram
\[
\begin{tikzcd}
 \Sigma_i^{\mls C} \arrow[d, dashrightarrow] \arrow[r] & \mls C \arrow[d, "Q"] \\
 \Sigma_i^{\mls D} \arrow[r] & \mls D.
\end{tikzcd}
\]
Since $\Sigma_i^{\mls D} \to \mls D$ is a closed embedding, hence a monomorphism, the dashed arrow is unique if it exists, and its existence can be checked 
on stalks: we must check that $Q$ carries the stalk of the ideal sheaf of $\Sigma_i^{\mls D}$ into the stalk of the ideal sheaf of $\Sigma^{\mls C}_i$. Let $\bar p \to \mls C$ be a geometric point. Near $\bar p$ (resp. near $Q(\bar p)$), 
the sheaf of monoids $\mls N$ on $C$ (resp. $\mls M$ on D) has a global chart $N \subseteq \Q^n_{\geq 0}$ (resp. $M$). 
In fact, by \cite[Lem 2.22]{OW1} we may assume there is a geometric point $\bar s \to S$ such that $N$ (resp. $M$) is the direct sum of the stalks of $\mls N$ (resp. $\mls M$) at the marked points in $C_{\bar s}$ (resp. $D_{\bar s}$). The diagram \eqref{eq:contract2} in the definition of a contraction then implies $M \subseteq N.$

The ideal sheaf of $\Sigma_i^{\mls D}$ in $\mls O_{\mls D, Q(\bar p)}$ can be described using the log structure on $\mls D$: there is a ring homomorphism $\ZZ[M] \to \mls O_{\mls D, Q(\bar p)}$, and it follows from the proof of Lemma \ref{lem:chart-for-sigma} that the ideal of $\Sigma^{\mls D_i}$ is generated by the image of $x^\mu \in \ZZ[M]$ for $\mu_i > 0$. To compute the images of these generators in $\mls O_{\mls C, \bar p}$ we use the log data of the morphism $\mls C \to \mls D$: the image of $x^\mu$ in $\mls O_{\mls D, Q(\bar p)}$ lifts to an element $\alpha x^\mu$ of $M_{\mls D, Q(\bar p)}$ (for $\alpha$ a unit), and by \eqref{eq:contract2} the image of this element in $M_{\mls C, \bar p}$ is $\alpha x^{\iota(\mu)}$ times a contribution from the nodes, where $\iota: M \to N$ is the inclusion. So the generators $x^\mu$ with $\mu_i>0$ do indeed map into the ideal of $\Sigma^\mls C_i$.





From this we get the desired morphism $\widetilde{S}^{\mls C} \to \widetilde{S}^{\mls D}$, and it fits into a commuting diagram
\[
\begin{tikzcd}
\widetilde{S}^{\mls C} \arrow[r, "pr_i"] \arrow[d] & \Sigma_i^{\mls C} \arrow[r] \arrow[d] & \mls C \arrow[r, "f"] \arrow[d, "Q"]& \mc X \arrow[d, equal] \\
\widetilde{S}^{\mls D} \arrow[r, "pr_i"] & \Sigma_i^{\mls D} \arrow[r] & \mls D \arrow[r, "g"] & \mc X.
\end{tikzcd}
\]
To finish the proof it suffices to show that we have a surjective dashed homomorphism making the square
\begin{equation}\label{eq:eval-functoriality}
\begin{tikzcd}
(\mu_{r_i})_{\Sigma_i^{\mls C}} \arrow[d, dashrightarrow] \arrow[r] & \In(\Sigma^{\mls C}_i/S) \arrow[d] \\
(\mu_{\rho_i})_{\Sigma_i^{\mls C}} \arrow[r] & \In(\Sigma_i^{\mls D}/S)_{\Sigma_i^{\mls C}}
\end{tikzcd}
\end{equation}
commute, where the horizontal arrows are as in Lemma \ref{lem:eval3}. Since $(\mu_{\rho_i})_{\Sigma_i^{\mls D}}\to \In(\Sigma_i^{\mls D}/S)$ is an injective group homomorphism by that Lemma, the bottom horizontal arrow is a monomorphism in the category of group schemes over $\Sigma_i^{\mls C}$, and the dashed arrow is unique if it exists. As before existence can be checked Zariski locally on $S$ where $\mls N$ and $\mls M$ have global charts $M \subseteq N$.

The lattice-preserving inclusion $M \subseteq N$ induces a factorization of $D((N^i)^{gp}) \to D(\ZZ)$ through a surjection
\[
D((N^i)^{gp}) \twoheadrightarrow D((M^i)^{gp}) \to D(\ZZ)
\]
where $D((M^i)^{gp}) \to D(\ZZ)$ is the canonical map. If $\mathcal{A}_N = [\Spec(\ZZ[N]/\sqrt{(x^{e_i})})/ D(N^{gp})]$, where $e_i \in \NN^n \subseteq N$ is the $i$th standard basis vector, it follows that we have a surjection
\[
\ker( \; D((N^i)^{gp})  \to D(\ZZ) \; )_{\mathcal{A_N}} \quad \twoheadrightarrow \quad \ker( \;D((M^i)^{gp}) \to D(\ZZ) \; )_{\mathcal{A_N}}.
\]
This induces the required surjection $(\mu_{r_i})_{\Sigma_i^{\mls C}} \to (\mu_{\rho_i})_{\Sigma_i^{\mls C}}$.


\end{proof}


If $\bC$ is a glt curve over a stack $S$ with monodromies $\{r_i\}$ and $f: \mls C \to \mc X$ is a morphism, recall that we defined homomorphisms $f_i: (\mu_{r_i})_{\widetilde S} \to \In(\mc X)_{\widetilde S}$ in \eqref{eq:gerbe-in-X}.
\begin{cor}\label{cor:eval}
In the setting of Lemma \ref{lem:eval-functoriality}, the evaluation maps are defined for $(\bC, f)$ if and only if the evaluation maps are defined for $(\mathbf{D}, g)$ and the monodromies of the two maps are equal; that is, $r_i = \rho_i$ for each $i=1, \ldots, n$. In this case, the restriction $(g_i)_{\widetilde{S}^{\mls C}}: (\mu_{\rho_i})_{\widetilde{S}^{\mls C}} \to \In( \mc X)_{\widetilde{S}^{\mls C}}$ is canonically identified with $f_i$.
\end{cor}
\begin{proof}
By Lemma \ref{lem:eval-functoriality} we have a canonical surjection $(\mu_{r_i})_{\widetilde S^{\mls C}} \to (\mu_{\rho_i})_{\widetilde S^{\mls C}}$ fitting in a commuting diagram
\begin{equation}\label{eq:eval-functoriality2}
\begin{tikzcd}
(\mu_{r_i})_{\widetilde S^{\mls C}} \arrow[r] \arrow[rr, bend left, "f_i"] & (\mu_{\rho_i})_{\widetilde S^{\mls C}} \arrow[r, "(g_i)_{\widetilde S^{\mls C}}"'] & \In(\mc X)_{\widetilde S^{\mls C}}.
\end{tikzcd}
\end{equation}
If $r_i=\rho_i$ then since  $(\mu_{r_i})_{\widetilde{S}^{\mls C}} \to (\mu_{\rho_i})_{\widetilde S^{\mls C}}$  is surjective it is an isomorphism, and \eqref{eq:eval-functoriality2} identifies  $(g_i)_{\widetilde S^{\mls C}}$ with $f_i$. It follows that if the $i$th evaluation map is defined for $g$ it is also defined for $f$. Conversely, if the $i$th evaluation map is defined for $f$, the diagram \eqref{eq:eval-functoriality2} implies that $(\mu_{r_i})_{\widetilde{S}^{\mls C}} \to (\mu_{\rho_i})_{\widetilde S^{\mls C}}$ is injective, hence an isomorphism since it is known to be surjective. Hence $r_i = \rho_i$ and $(g_i)_{\widetilde S^{\mls C}} = f_i$. It remains to show that $g_i:(\mu_{\rho_i})_{\widetilde S^{\mls D}} \to \In(\mc X)_{\widetilde S^{\mls D}}$ is injective. This holds because its restriction along the surjective map $\widetilde{S}^{\mls C} \to \widetilde{S}^{\mls D}$ is injective, and injectivity can be checked on stalks, which are preserved by the inverse image functor.

\end{proof}


\section{Gromov-Witten invariants with light markings}
\label{sec:GW}

\subsection{The natural definition}

Let $\mc X \to B$ be as in Section \ref{sec:intro}. In this section, we begin to use Chow groups in earnest. Since standard references for this theory work over a field (and we do not know of an alternative to \cite{kresch} for the theory over algebraic stacks), for the rest of the paper we assume $B = \Spec(k)$ for a field $k$. Since the base is now a field we will generally omit it from the notation.

Let $\mc K_{g, \ba}(\mc X, d)$ be a moduli stack of twisted weighted stable maps with $\ba = (a_1, \ldots, a_{n+1}) \in (0, 1]^{n+1}$. Let $\widetilde{\mc K}_{g, \ba}(\mc X, d)$ be its evaluation modification with evaluation maps $\ev_i: \widetilde{\mc K}_{g, \ba}(\mc X, d) \to \In_{\mu_{r_i}}(\mc X)$ (Definition \ref{def:eval}). Let $\iota: \In_{\mu}(\mc X) \to \In_\mu(\mc X)$ be the involution arising from inverting the band, defined as in \cite[Sec 3.5]{AGV08}.

Pushforward along $\widetilde{\mc K}_{g, \ba}(\mc X, d) \to {\mc K}_{g, \ba}(\mc X, d)$ induces an isomorphism 
\[A_*(\widetilde{K}_{g, \ba}(\mc X, d))_{\Q} \to A_*({\mc K}_{g, \ba}(\mc X, d))_{\Q}\]
(see \cite{vistoli}).
Let $[\widetilde{\mc K}_{g, \ba}(\mc X, d)]^{vir}$ be the class that pushes forward to ${[\mc K_{g, \ba}(\mc X, d)]^{vir}}.$  
Given Chow classes $\gamma_i \in A_*(\In_\mu(\mc X))_{\Q}$, we define a class in $A_*(\In_\mu(\mc X))_{\Q}$ by the formula
\[
\langle \gamma_1, \ldots, \gamma_n, * \rangle^{\mc X}_{g, \ba, d} := \iota_* {ev}_{n+1*}\left( \left( \prod_{i=1}^n ev_i^*\gamma_i\right) \cap {[\widetilde{\mc K}_{g, \ba}(\mc X, d)]^{vir}} \right).
\]

\begin{rem}
When $\ba = (1, \ldots, 1)$, the invariant $\langle \gamma_1, \ldots, \gamma_n, * \rangle^{\mc X}_{g, \ba, d}$ is the sum of all $\langle \gamma_1, \ldots, \gamma_n, * \rangle^{\mc X}_{g, \beta}$ in \cite[Sec 4.6-7]{AGV02} (cf. \cite[Sec 6.1.3]{AGV08}) for $\beta$'s of numerical degree $d$.
\end{rem}

\subsection{A simpler, equivalent definition}

For $\ba \in (0, 1]^{n}$, define a category fibered in groupoids $\mc J_{g, \ba}(\mc X, d)$ whose fiber over a connected scheme $S$ is the groupoid of pairs $(\bC, f)$ such that
\begin{itemize}
\item $\bC$ is a glt curve of genus $g$ whose sheaf of monoids $\mls N$ has a global chart $\oplus_{i=1}^{n} 1/r_i \NN$.
\item $f: \mls C \to \mc X$ is  a morphism such that
\begin{itemize}
\item[(i)] the relative coarse moduli space $f^\dagger: \mls C^\dagger \to \mc X$ defines an object of $\mc K_{g, \ba}(\mc X, d)$ over $S$,
\item[(ii)] $\mls C \to \mc X$ is representable on the open complement of the marked points, and
\item[(iii)] all evaluation maps are defined (Definition \ref{def:eval}).
\end{itemize}
\end{itemize}
If $(\bC, f)$ is an object of $J_{g,\ba}(\mc X, d)$ over a scheme $S$ then the relative coarse moduli space of $f$ is a factorization $\mls C \to \mls C^\dagger \xrightarrow{f^\dagger} \mc X$. By \cite[Prop 6.11]{OW1} this factorization arises up to unique isomorphism from a glt curve $\bC^\dagger$ and a contraction $\bC \to \bC^\dagger$.

\begin{lem}\label{lem:J-algebraic}
The functor $\mc J_{g, \ba}(\mc X, d) \to \mc K_{g, \ba}( \mc X, d)$ sending $(\bC, f)$ to $(\bC^\dagger, f^\dagger)$ is an equivalence of categories. In particular $\mc J_{g, \ba}(\mc X, d)$ is a proper tame Deligne-Mumford algebraic stack. 
\end{lem}
\begin{proof}
We show $\mc J_{g, \ba}(\mc X, d) \to \mc K_{g, \ba}( \mc X, d)$ is essentially surjective and fully faithful on groupoid fibers \cite[Tag 003Z]{stacks-project}. For essential surjectivity, let $S$ be a scheme, let $\bC = (C, \{s_i\}_{i=1}^n, M_S \to M_S', \mls N)$ be a glt curve with monodromies $\{r_i\}_{i=1}^n$ and let $(\bC, f)$ be an element of $\mc K_{g, \ba}( \mc X, d)$ over $S$. Let $\bC^{1/\br}$ be the glt curve 
\[(\; C, \; \{s_i\}_{i=1}^n, \; M_S \to M_S', \; \oplus_{i=1}^n s_{i*} (1/r_i)\NN\; ).\] There is a contraction $\bC^{1/\br} \to \bC$.
Let $f^{1/\br}$ be the composition $\mls C^{1/\br} \to \mls C \xrightarrow{f} \mc X$. Then the evaluation maps for $(\bC^{1/\br}, f^{1/\br})$ are defined by Corollary \ref{cor:eval} and hence $(\bC^{1/\br}, f^{1/\br})$ is an element of $\mc J_{g, \ba}(\mc X, d)$.

To see that the functor is fully faithful, let 
\[(\; \bC:= (C, \{s^C_i\}_{i=1}^n, M_S^C \to {M_S^C}', \mls N^C),\; f\;) \quad \text{and} \quad (\; \bD:= (D, \{s^D_i\}_{i=1}^n, M_S^D \to {M_S^D}', \mls N^D),\; g\;)\]
be two elements of $\mc J_{g, \ba}(\mc X, d)$ over $S$ and let 
\[(\; \bC^\dagger:= (C, \{s^C_i\}_{i=1}^n, M_S^C \to {M_S^C}', \mls N^{C\dagger}),\; f^\dagger\;) \quad \text{and} \quad (\; \bD^\dagger:= (D, \{s^D_i\}_{i=1}^n, M_S^D \to {M_S^D}', \mls N^{D\dagger}),\; g^\dagger\;)\]
be their respective images in $\mc K_{g, \ba}( \mc X, d)$. Observe that the definition of $\mc J_{g, \ba}(\mc X, d)$ implies the simple inclusion $M_S^C \to {M_S^C}'$ is the same for $\bC$ and $\bC^\dagger$ (and analogously for $\bD$ and $\bD^\dagger$). Arrows from $(\bC^\dagger, f^\dagger)$ to $(\bD^\dagger, g^\dagger)$ correspond to pairs $(F, \rho)$ such that $F: C \to D$ is an isomorphism commuting with the sections and $\rho: {M_S^C}' \to {M_S^D}'$ is an isomorphism commuting with the simple inclusions, such that
\[
F_* \mls N^{C\dagger} = \mls N^{D\dagger},
\]
and such that $g^\dagger \circ F^{st} = f^\dagger$ (here $F^{st}: \mls C^\dagger \to \mls D^\dagger$ denotes the isomorphism of stacks induced by $F$).
Such an arrow corresponds to a unique arrow from $(\bC, f)$ to $(\bD, g)$ if $F_*\mls N^C = \mls N^D.$ Since $F_* \mls N^{C\dagger} = \mls N^{D\dagger}$ we have that the monodromies of $\bC^\dagger$ and $\bD^\dagger$ are equal. Hence by Corollary \ref{cor:eval} the monodromies of $\bC$ and $\bD$ are equal. But the monoids $\mls N^C$ and $\mls N^D$ are determined by the monodromies, so $F_*\mls N^C = \mls N^D$ as required.

\end{proof}

We can now define Gromov-Witten classes using $\mc J_{g, \ba}(\mc X, d)$ in place of $\mc K_{g, \ba}(\mc X, d)$. Observe that $\mc J_{g, \ba}(\mc X, d)$ has a universal glt curve (with a monoid having a global chart of the form $\oplus_{i=1}^n (1/r_i) \NN$, where $r_i$ are integer-valued locally constant functions on $\mc J_{g, \ba}(\mc X, d)$) and a universal map from the associated stacky curve to $\mc X$.
\begin{itemize}
\item By the construction of $\mc J_{g, \ba}(\mc X, d)$, its evaluation maps are defined in the sense of Definition \ref{def:eval}; i.e., we have morphisms $\ev_i^{\mc J}:\widetilde{\mc J}_{g, \ba}(\mc X, d) \to \In_{\mu_{r_i}}(\mc X)$. 
\item The universal glt curve and universal map on $\mc J_{g, \ba}(\mc X, d)$ define a canonical virtual class on this stack. Pushforward induces an isomorphism $A_*(\widetilde{\mc J}_{g, \ba}(\mc X, d))_{\Q} \to A_*(\mc J_{g, \ba}(\mc X, d))_{\Q}$, and we define $[\widetilde{\mc J}_{g, \ba}(\mc X, d)]^{vir}$ to be the class that pushes forward to $[\mc J_{g, \ba}(\mc X, d)]^{vir}.$ 
\item With these data, for $\ba \in (0, 1]^{n+1}$, we define Gromov-Witten classes
\[
\mc J\langle \gamma_1, \ldots, \gamma_n, * \rangle^{\mc X}_{g, \ba, d} := \iota_* {ev}^{\mc J}_{n+1*}\left( \left( \prod_{i=1}^n ev^{\mc J*}_i\gamma_i\right) \cap {[\widetilde{J}_{g, \ba}(\mc X, d)]^{vir}} \right).
\]
\end{itemize}
\begin{thm}\label{thm:J=K}
Gromov-Witten classes can be computed using either $\mc J_{g, \ba}(\mc X, d)$ or $\mc K_{g, \ba}(\mc X, d)$; i.e., 
\[
\mc J\langle \gamma_1, \ldots, \gamma_n, * \rangle^{\mc X}_{g, \ba, d} = \langle \gamma_1, \ldots, \gamma_n, * \rangle^{\mc X}_{g, \ba, d}.
\]
\end{thm}
\begin{proof}
Let $\Phi: {\mc J}_{g, \ba}(\mc X, d) \to {\mc K}_{g, \ba}(\mc X, d)$ be the equivalence of Lemma \ref{lem:J-algebraic}.
From  Lemma \ref{lem:eval-functoriality} we have a morphism of evaluation modifications $\widetilde{\Phi}: \widetilde{\mc J}_{g, \ba}(\mc X, d) \to \widetilde{\mc K}_{g, \ba}(\mc X, d)$ and a commuting diagram
\[
\begin{tikzcd}
\widetilde{\mc J}_{g, \ba}(\mc X, d) \arrow[r, "\widetilde{\Phi}"] \arrow[rr, bend left, "ev^{\mc J}_i"] & \widetilde{\mc K}_{g, \ba}(\mc X, d) \arrow[r, "ev_i"] & \In_{\mu_{r_i}}(\mc X).
\end{tikzcd}
\]
Note that $\widetilde{\Phi}$ may not be an isomorphism.
On the other hand it follows from Corollary \ref{cor:ots-agree} that the isomorphism $\Phi$ also identifies the virtual classes; i.e., $\Phi_*[\mc J_{g, \ba}(\mc X, d)]^{vir} = [\mc K_{g, \ba}(\mc X, d)]^{vir},$ and then a straightforward computation shows
\[
\widetilde{\Phi}_*[\widetilde{\mc J}_{g, \ba}(\mc X, d)]^{vir} = [\widetilde{\mc K}_{g, \ba}(\mc X, d)]^{vir}
\]
Thus the desired equality follows immediately from the projection formula.
\end{proof}

\subsection{Virtual dimension}\label{sec:vdim}
In this section we compute the virtual dimension of the stacks $\mc K_{g, \ba}(\mc X, d)$  (hence also of $\mc J_{g, \ba}(\mc X, d)$). 

Let $\bC$ be a glt curve over a scheme $S$ and let $\mls C$ be the associated stack. Let $\mls E$ be a finite rank locally free sheaf on $\mls C$. Finally let $\Sigma_i \subseteq \mls C$ be the closed substacks of Section \ref{sec:sigma}. The injective homomorphisms 
\begin{equation}\label{eq:gerbe-here}
(\mu_{r_i})_{\Sigma_i} \to \In(\Sigma_i/S)
\end{equation}
of Lemma \ref{lem:eval3} allow us to define the \emph{age}  of $\mls E$ at the $i$th marking of $\bC$, denoted $\age_i(\mls E)$. Indeed, the pullback of $\mls E$ along the morphism $(B\mu_{r_i})_{\Sigma_i} \to \mls C$ induced by \eqref{eq:gerbe-here} defines a locally free sheaf on a banded $\mu_{r_i}$-gerbe, hence a locally constant rational number $k/r$ as explained in \cite[Section 7.1]{AGV08}. Note that if the markings of $\bC$ are distinct this recovers the notion of age in \cite{AGV08}.

\begin{rem}
For a geometric point $\bar s \to S$, a monoid $N_{\bar s}$ and line bundle $\mls L_\eta$ associated to $\eta \in N_{\bar s}$ were defined in Section \ref{sec:line-bundles}. The age of $\mls L_\eta$ at the $i$th marking is  $\eta_i - \lfloor \eta_i \rfloor$, where $\eta_i$ is the $i$th coordinate of $\eta.$
\end{rem}

We also need to define the degree of $\mls E$ on $\mls C$. Let $N$ be any integer divisible by the orders of all the stabilizer groups of $\mls C$, so that $\det(\mls E)^{\otimes N}$ is the pullback of a line bundle $\mls L$ on the coarse space $C$ of $\mls C$. For $\overline s \to S$ set
\[
\deg_{\mls C_{\overline s}}(\mls E) = (1/N)\deg_{C_{\overline s}}(\mls L).
\]
This is clearly independent of $N$ and defines a locally constant function on $S$. It is also compatible with the definition of degree in \cite[Sec 7.2]{AGV08}. 

Finally, for $\mc X \to \Spec(k)$ as in Section \ref{sec:intro} we define $\dim(\mc X)$ to be the rank of $\Omega_{X}$.   

To state our formula for the virtual dimension, we use the following notation. Let $\mc Y$ be a Noetherian Deligne-Mumford stack and let $\mc Y_1, \ldots, \mc Y_m$ be its connected components. Then 
\[
A_*(\mc Y) = A_*(\mc Y_1) \oplus \ldots \oplus A_*(\mc Y_m).
\]
If $d$ is a locally constant $\ZZ$-valued function on $\mc Y$ taking value $d_i$ on $\mc Y_i$, we set
\[
A_d(\mc Y) := A_{d_1}(\mc Y_1) \oplus \ldots \oplus A_{d_m}(\mc Y_m).
\]
With these definitions we can state the formula for virtual dimension.

\begin{lem}\label{lem:vdim}
The virtual class $[\mc K_{g, \ba}(\mc X, d)]^{\vir}$ is an element of $A_{\mathrm{vdim}}(\mc K_{g, \ba}(\mc X, d))_{\mathbb{Q}}$, where
\[
\mathrm{vdim} = 3g-3+n+\dim(\mc X)(1-g) + \deg_{\mls C} f^*\Omega_{\mc X}^\vee - \sum_{i=1}^n \age_{i}(f^*\Omega_{\mc X}^\vee).
\]
\end{lem}

The key ingredient in the proof is a Riemann-Roch theorem for glt curves (Lemma \ref{lem:RR}).
\begin{lem}\label{lem:RR}
Let $\mls C$ be the stack associated to a tame Deligne-Mumford glt curve over an algebraically closed field, and let $\mls E$ be a finite rank locally free sheaf on $\mls C$. Then the Euler characteristic of $\mls E$ is given by
\[
\chi(\mls E) = \mathrm{rk}(\mls E) \chi(\mls O_{\mls C}) + \deg(\mls E) - \sum_{i=1}^n \age_{i}(\mls E).
\]
\end{lem}
\begin{proof}
Let $K$ denote the algebraically closed field over which the glt curve $\bC$ associated to $\mls C$ is defined, and let $\fM^{glt}_K$ be the base change of the moduli of glt curves to $K$. Then $\bC$ defines a $K$-rational point $\bar x: \Spec(K) \to \fM^{glt}_K$. Let $U \to \fM^{glt}_K$ be a smooth schematic neighborhood of $\bar x$ from a locally Noetherian affine scheme with residue field $K$ at the image of $\bar x$, and let $\mls O_{U, \bar x}^\wedge$ be the complete local ring at $\bar x$. The universal glt curve on $\fM^{glt}_K$ restricts to a glt curve $\bC_{\Spec(\mls O_{U, \bar x}^\wedge)}$. We claim that $\mls E$ extends to a finite rank locally free sheaf on $\mls C_{\Spec(\mls O_{U, \bar x}^\wedge)}. $ Granting this claim, since $\Spec(\mls O_{U, \bar x}^\wedge)$ contains points where the markings of $\bC$ are distinct and $C$ is smooth (the locus of smooth curves with distinct markings being dense in $\fM^{glt}$), and since age (by above) and Euler characteristic (by \cite[Proof of Lem 4.3]{OS}) are locally constant, the result follows from the Riemann-Roch theorem in \cite{toen}.

To prove the claim, let $\mathfrak{m} \subseteq \mls O_{U, \bar x}^\wedge$ be the maximal ideal. An inductive argument shows that $\mls E$ extends to a finite rank locally free sheaf on $\mls C_{\Spec(\mls O_{U, \bar x}^\wedge/\fm^n)}$. Indeed, the base case $n=1$ is given as $\mls E$ is defined on $\mls C_{\bar x}$. By \cite[Tags 08VW and 08VU]{stacks-project}, the obstruction to extending a flat coherent sheaf of finite presentation on $\mls C_{\Spec(\mls O_{U, \bar x}^\wedge/\fm^n)}$ to $\mls C_{\Spec(\mls O_{U, \bar x}^\wedge/\fm^{n+1})}$ lives in 
\[
H^2(\;\mls C_{\bar x}, \;\mls End(\mls E) \otimes_K (\fm^n/\fm^{n+1})\;).
\]
But this cohomology group vanishes since $\mls C_{\bar x} \to C_{\bar x}$ is a relative coarse moduli morphism and $C_{\bar x}$ is a curve. Now the Grothendieck existence theorem of \cite[Prop 2.1]{OS} implies that these extensions algebrize to a coherent sheaf $\mls E^\wedge$ on $\mls C_{\Spec(\mls O_{U, \bar x}^\wedge)}.$ Since the restriction of $\mls E^{\wedge}$ to each $\mls C_{\Spec(\mls O^\wedge_{U, \bar x/\fm^n})}$ is flat of finite presentation, the coherent sheaf $\mls E^\wedge$ is also flat \cite[Tag 0523]{stacks-project}. Thus it is locally free by \cite[Tag 00NX]{stacks-project}.
\end{proof}

\begin{proof}[Proof of Lemma \ref{lem:vdim}]
The dimension of the virtual class is a priori $\dim(\fM^{glt}) + \chi(f^*\Omega_{\mc X}^\vee)$ (see e.g. \cite[Exercise 7.3(a)]{LW}). So the result follows from Theorem \ref{thm:mglt} and Lemma \ref{lem:RR}. 
\end{proof}

\section{Contractible Gromov-Witten invariants with light markings}\label{sec:contractible}

Let $\mc X \to \Spec(k)$ be as in Section \ref{sec:intro}.

We begin with some terminology. For all of this section fix $n \geq 1$.
If $d$ and $g$ are integers and $\ba$ is an element of $(0, 1]^n$, we say the triple $(d, g, \ba)$ is \textit{admissible} if  $d \neq 0$ or $2g-2+\sum_{i=1}^n a_i > 0.$ (If $(d, g, \ba)$ is admissible, then any prestable map $(\bC, f: \mls C \to \mc X)$ of genus $g$ and degree $d$, with $C$ fiberwise smooth and $f$ representable, is $\ba$-stable.) The following is an example of an admissible triple that we will use heavily.

\begin{example}
Define $\bepsilon_{g, d} \in (0, 1]^n$ as follows: if $g$ or $d$ is nonzero, then $\bepsilon_{g, d} = (1/n, \ldots, 1/n)$, and if $g=d=0$ and $n \geq 3$ then $\bepsilon_{g, d} = (1/(n-2), \ldots, 1/(n-2), 1)$. The weight vector $\bepsilon_{g, d}$ is admissible.
\end{example}

\begin{defn}\label{def:leq}
If $\ba$ and $\bb$ are two elements of $(0, 1]^n$, we write $\bb \leq \ba$ if for every subset $I \subseteq \{1, \ldots, n\}$ such that $\sum_{i\in I} a_i \leq 1$ we have that $\sum_{i\in I} b_i \leq 1$. (This implies that an $\ba$-prestable map is $\bb$-prestable. It holds for example if $b_i \leq a_i$ for all $i=1, \ldots, n$.)
\end{defn}

Given $\ba \in (0, 1]^n$ such that $(d, g, \ba)$ is admissible and $\bepsilon_{g, d} \leq \ba$,  by \cite[Cor 6.19]{OW2}  there is a closed substack $\mc K^{\stab}_{g, \ba}(\mc X, d)$ of $\mc K_{g, \ba}(\mc X, d)$ consisting of $\ba$-stable maps that have $\bepsilon$-stabilizations.

\begin{rem}
The stack $\mc K^{\stab}_{g, \ba}(\mc X, d)$ is equal to the stack of $\ba$-stable maps that have $\bb$-stabilizations for every $\bb$ such that $(d, g, \bb)$ is admissible and $\bepsilon \leq \bb \leq \ba$.
Note that if $g$ or $d$ is nonzero, then $\bepsilon \leq \bb$ always holds (cf. \cite[Cor 6.21]{OW2}).
\end{rem}

\begin{thm}\label{thm:contractible}
Let $(d, g, \ba)$ be admissible and satisfy $\bepsilon_{g, d} \leq \ba$. There is a natural virtual class on $\mc K^{\stab}_{g, \ba}(\mc X, d)$ with the following properties:
\begin{itemize}
\item[(i)]
For all $\bb \leq \ba$ such that $(d, g, \bb)$ is admissible and $\bepsilon_{g, d} \leq \bb$, the morphism \(
\mls Q: \mc K^{\stab}_{g, \ba}(\mc X, d) \to \mc K^{\stab}_{g, \bb}(\mc X, d)
\) sending an $\ba$-stable map to its $\bb$-stabilization is proper, and
\[
\mls Q_*[\mc K^{\stab}_{g, \ba}(\mc X, d)]^{\vir} = [\mc K^{\stab}_{g, \bb}(\mc X, d)]^{\vir}.
\]
\item[(ii)] If $\mc X = X$ is a projective variety, then $\mc K^{\stab}_{g, \ba}(X, d) = \mc K_{g, \ba}(X, d)$ and $[\mc K^{\stab}_{g, \ba}(X, d)]^{\vir} = [\mc K_{g, \ba}(X, d)]^{\vir},$ where the right hand side is defined in \cite[Def 6.1]{alexeevguy} and \cite[Sec 6.3.3]{bayermanin}.
\item[(iii)] For the weight vector $\bepsilon = \bepsilon_{g, d}$ we have $\mc K^{\stab}_{g, \bepsilon}(\mc X, d) = \mc K_{g, \bepsilon}(\mc X, d)$ and $[\mc K^{\stab}_{g, \bepsilon}(\mc X, d)]^{\vir} = [\mc K_{g, \bepsilon}(\mc X, d)]^{\vir}.$ 
\item[(iv)] 
The virtual dimensions of $\mc K^{\stab}_{g, \ba}(\mc X, d)$ and $\mc K_{g, \ba}(\mc X, d)$ are equal.
\end{itemize}

\end{thm}

Because of Property (iv), it is natural to study the difference
\[
[\mc K_{g, \ba}(\mc X, d)]^{\vir} - i_*[\mc K^{\stab}_{g, \ba}(\mc X, d)]^{\vir}
\]
where $i$ is the closed embedding of $\mc K^{\stab}_{g, \ba}(\mc X, d)$ in $\mc K_{g, \ba}(\mc X, d)$. We make some observations about this difference in Section \ref{sec:compare}.

\begin{rem}
The most substantial part of Theorem \ref{thm:contractible} is Property (i). This is analogous to the ``Reducing Weights'' axiom in \cite[Sec 4.1]{bayermanin}. In loc. cit. this axiom is used to \emph{define} the virtual class $[\mc K_{g, \ba}(X, d)]^{\vir}$ when $X$ is a projective variety.
\end{rem}

\subsection{Stacks of prestable curves and contractions}

The material in this section is preliminary to our study of the virtual class on $\mc K^{\stab}_{g, \ba}(\mc X, d)$. The following algebraic stacks have quasi-compact and separated diagonals and are locally of finite type over $k$: 
\begin{itemize}
\item The moduli stack $\fM$ of prestable curves (\cite[Tags 0DSQ and 0DSS]{stacks-project}). 
\item The moduli stack $\fM_\ba$ of $\ba$-prestable curves. (This is an open substack of $\fM$.)
\item The moduli stack $\fM^{tw}_{\ba}$ of log twisted curves with $n$ untwisted markings such that the coarse curve is $\ba$-weighted prestable (cf. \cite[Sect 2.29]{OW1}). This is a smooth algebraic stack by \cite[Thm A.6]{AOV}.
\end{itemize}

For $\bb \leq \ba$, define the moduli stack $\fM_{\ba \to \bb}$ of contractions $C \to D$ where $C$ is $\ba$-prestable and $D$ is $\bb$-prestable. If $C \to D$ and $C' \to D'$ are contractions over $S$, an isomorphism from $C \to D$ to $C' \to D'$ in this category is a pair of isomorphisms $C \to C'$ and $D \to D'$ commuting with the contractions.

\begin{lem}\label{lem:dense}
The category $\fM_{\ba \to \bb}$ is a smooth algebraic stack, with quasi-compact and separated diagonal and locally of finite type over $k$. The locus where $C \to D$ is an isomorphism is dense and open, as is the locus where markings of $D$ are distinct.
\end{lem}
\begin{proof}
We introduce some notation for this proof: if $\ba \in (0, 1]^n$, then write $\ba + \bone^k$ for the element $(a_1, \ldots, a_n, 1, \ldots, 1)$ with $k$ entries equal to 1.

For an integer $k \geq 3$, let $C_{\ba + \bone^k} \to \fM_{\ba + \bone^k}$ be the universal prestable curve and let $D_{\bb + \bone^k}$ be the contraction of $C_{\ba + \bone^k}$ to a $\bb+\bone^k$ stable curve. The contraction $C_{\ba + \bone^k} \to D_{\bb+\bone^k}$ over $\fM_{\ba + \bone^k}$ induces a morphism $\fM_{\ba + \bone^k} \to \fM_{\ba \to \bb}$ by remembering only the first $n$ markings on $C_{\ba + \bone^k}$ and $D_{\bb + \bone^k}$. 

We now apply \cite[Lem 7.13]{BOW} to the morphism
\begin{equation}\label{eq:cover}
\bigsqcup_{k=3}^\infty \fM_{\ba + \bone^k} \to \fM_{\ba \to \bb}
\end{equation}
to show that $\fM_{\ba \to \bb}$ is algebraic and \eqref{eq:cover} is a smooth cover. In fact, we will see that each morphism $\fM_{\ba + \bone^k} \to \fM_{\ba \to \bb}$ in this cover is representable, quasi-compact, and separated.
For this, we need to show that for a scheme $S \to \fM_{\ba \to \bb}$, the fiber product
\begin{equation}\label{eq:cover22}
S \times_{\fM_{\ba \to \bb}} \left( \bigsqcup_{k=3}^\infty \fM_{\ba + \bone^k}\right) \to S
\end{equation}
is smooth and surjective. Let  $q: C_S \to D_S$ be the base change of the universal contraction on $\fM_{\ba \to \bb}$ to $S$ and let $s_1, \ldots, s_n$ be the $n$ sections of $C_{S} \to S$. Note that $S \times_{\fM_{\ba \to \bb}} \fM_{\ba + \bone^k}$ is the groupoid of tuples $(t_1, \ldots, t_k)$ of (distinct) sections of $C_S$ whose images in $D_S$ make $(D_S, q(s_1), \ldots, q(s_n), q(t_1), \ldots, q(t_k))$ a $\bb + \bone^k$-marked stable curve. This is an open subset of the $k$-fold fiber product of the smooth locus of $C_S$ over $S$, and hence is smooth as well as representable, quasi-compact, and separated over $S$. We may check surjectivity of \eqref{eq:cover22} at geometric points of $S$, where it amounts to saying that given a contraction $q: C \to D$ from an $\ba$-prestable curve to a $\bb$-prestable curve over an algebraically closed field, we can add $k$ markings of weight 1 to $D$ to make it $\bb + \bone^k$ stable (for some integer $k$), and that we can lift these markings (non-uniquely) along $q$.

The stack $\fM_{\ba \to \bb}$ is now smooth and locally of finite type over $k$ because the same properties hold for $\fM$ (\cite[Tags 0DSS and 0E6W]{stacks-project}). For properties of the diagonal, by \cite[Tag 06TY]{stacks-project} it is enough to show that for each $k$ the top horizontal arrow in the fiber square
\[
\begin{tikzcd}
& \fM_{\ba + \bone^k} \arrow[d] \arrow[r] & \fM_{\ba + \bone^k} \times_{k} \fM_{\ba \to\bb} \arrow[d] \\
&\fM_{\ba \to \bb} \arrow[r] & \fM_{\ba \to \bb}\times_k \fM_{\ba \to \bb}.
\end{tikzcd}
\]
has these properties. This arrow is the graph of the covering map $\fM_{\ba + \bone^k} \to \fM_{\ba \to \bb},$ and the graph factors as
\[
\fM_{\ba + \bone^k} \to \fM_{\ba + \bone^k} \times_k \fM_{\ba + \bone^k} \to \fM_{\ba + \bone^k} \times_{k} \fM_{\ba \to\bb},
\]
where the first arrow is the diagonal and the second is the pullback of the covering map $\fM_{\ba + \bone^k} \to \fM_{\ba \to \bb}$. The first arrow is quasi-compact and separated by \cite[Tag 0DSQ]{stacks-project} and the second by the previous paragraph.

It remains to show that the described substacks are dense and open. Openness of the isomorphism locus follows from \cite[Tag 05XD]{stacks-project}, and openness of the locus of distinct markings on $D$ holds because $D \to \fM_{\ba \to \bb}$ is separated (so the locus where two sections agree is closed). We check density on the smooth cover $\bigsqcup \fM_{\ba + \bone^k} \to \fM_{\ba \to \bb}$: the locus in $\fM_{\ba + \bone^k}$ where $C$ is smooth and has distinct markings is dense, being the complement of several Cartier divisors.

\end{proof}

In addition, for $\bc \leq \bb \leq \ba$, we defined the moduli stack $\fM_{\ba \to \bb \to \bc}$ of sequences of contractions $C \to D \to E$, where $C$ is $\ba$-prestable, $D$ is $\bb$-prestable, and $E$ is $\bc$-prestable. This stack is the fiber product $\fM_{\ba \to \bb} \times_{\fM_{\bb}} \fM_{\bb \to \bc}$.

\begin{lem}\label{lem:etale1}
The following forgetful morphisms are \'etale:
\[
\fM_{\ba \to \bb \to \bc} \to \fM_{\ba \to \bc} \quad \quad \quad \text{and} \quad \quad \quad  \fM_{\ba \to \bb} \to \fM_{\ba}.
\]
Here, the first morphism sends a sequence $C \to D \to E$ to its composition.
\end{lem}
\begin{proof}
We prove that the first morphism is \'etale; the argument for the second morphism is analogous.

Let $C \to E$ denote the universal contraction on $\fM_{\ba \to \bc}.$ If $\bar u \to \mf M_{\ba \to \bc}$ is a geometric point, there is a (finite) set $J$ indexing the factorizations of the contraction $C_{\bar u} \to E_{\bar u}$ that are elements of $\fM_{\ba \to \bb \to \bc}$. By \cite[Lem 4.9, Cor 4.17]{OW1} there is a scheme $U$ and a smooth neighborhood $U \to \mathfrak{M}_{\ba \to \bc}$ of $\bar u$ such that each factorization indexed by $J$ is the fiber of a unique factorization $C_U \to D_U \to E_U$. By further localizing on $U$ we can assume each factorization indexed by $J$ is an element of $\fM_{\ba \to \bb \to \bc}$. Finally, $U$ has a stratification such that the topological type of $C_U$ over each stratum is constant. If we remove from $U$ the strata closures that do not contain the image of $\bar u$, then for every $\bar v \to U$ all contractions of $C_{\bar v}$ arise from contractions of $C_{\bar u}$, so every factorization of $C_{\bar v} \to E_{\bar v}$ arises as a fiber of one of the factorizations of $C_U \to E_U$ indexed by $J$.

It follows that the set $J$ indexes finitely many sections of the fiber product $U \times _{\fM_{\ba \to \bc}} \fM_{\ba \to \bb \to \bc}$ over $U$ and that the images of these sections set-theoretically cover the fiber product. In fact the sections are all open embeddings (hence describe an open cover of the fiber product where the map induced by $\fM_{\ba \to \bb \to \bc} \to \fM_{\ba \to \bc}$ is an isomorphism, and in particular \'etale): to see this, note that the image of the section indexed by $j \in J$ is the locus of points in $U \times _{\fM_{\ba \to \bc}} \fM_{\ba \to \bb \to \bc}$ where the universal contraction agrees with the one indexed by $j$. The locus where two contractions agree is open by \cite[Lem 4.9]{OW1}.

\end{proof}

\begin{lem}\label{lem:triple-smooth}
The stack $\fM_{\ba \to \bb \to \bc}$ is smooth, with quasi-compact and separated diagonal and locally of finite type over $k$. If $U \subseteq |\fM_{\ba \to \bb \to \bc}|$ is the locus where each morphism in the universal sequence $C \to D \to E$ is an isomorphism and the markings of $E$ are distinct, then $U$ is dense and open.
\end{lem}
\begin{proof}
Recall that $\fM_{\ba \to \bb\to \bc}$ is the fiber product $\fM_{\ba \to \bb} \times_{\fM_{\bb}} \fM_{\bb \to \bc}$. The stacks $\fM^{}_{\ba \to \bb}$, $\fM_\bb$, and $\fM_{\bb \to \bc}$ are all locally of finite type and have quasi-compact and separated diagonals. By \cite[Tag 0CL0]{stacks-project}, these properties of $\fM_{\bb}$ imply the second diagonal of $\fM_\bb \to \Spec(k)$ is quasi-compact and separated, and this by the ``Cancellation Theorem'' \cite[Thm 11.1.1]{vakil} implies the morphism $\fM_{\ba \to \bb} \to \fM_\bb$ has quasi-compact and separated diagonal. Since these properties are preserved by basechange this shows $\fM_{\ba \to \bb \to \bc}$ has quasi-compact and separated diagonal over $k$. Similarly $\fM_{\ba \to \bb \to \bc}$ is locally of finite type.

Return to the description of $\fM_{\ba \to \bb \to \bc}$ as a fiber product. By Lemma \ref{lem:etale1} the projection $\fM_{\ba \to \bb \to \bc}\to \fM_{\ba \to \bb}$ is \'etale; hence smoothness of $\fM_{\ba \to \bb \to \bc}$ follows from smoothness of $\fM_{\ba \to \bb}$. This projection is also locally of finite presentation (using \cite[0DQJ]{stacks-project}), hence open. The inverse image of a dense set under an open map is again dense, so the preimage of the dense open subset of $\fM_{\ba \to \bb}$ where the universal contraction is an isomorphism (Lemma \ref{lem:dense}) is a dense open subset of $\fM_{\ba \to \bb \to \bc}$ where the first contraction $C \to D$ is an isomorphism.

Using Lemma \ref{lem:etale1} again the morphism $\fM_{\ba \to \bb \to \bc} \to \fM_{\ba \to \bc}$ is open, and by intersecting with the preimage of the dense open subset of $\fM_{\ba \to \bc}$ where the universal contraction is an isomorphism and markings of $E$ are distinct (Lemma \ref{lem:dense}) we get a dense open subset of $\fM_{\ba \to \bb \to \bc}$ where the contractions $C \to D$ and $C \to E$ are isomorphisms (and markings of $E$ are distinct). It follows that $D \to E$ is also an isomorphism.

\end{proof}

We close with some properties of morphisms that are both contractions and weighted stable maps.

\begin{lem}\label{lem:proper1}
Let $C \to D$ be a contraction of marked prestable curves over a scheme $S$ that is also an $\ba$-weighted stable map. Then the following hold:
\begin{itemize}
\item[(i)] The points of $D$ that are nodes in their geometric fibers are in the isomorphism locus of the contraction $C \to D$.
\item[(ii)] The smooth locus $C^{sm}$ of $C$ maps into the smooth locus $D^{sm}$ of $D$.
\item[(iii)] The log structure $M_{C \to S}$ decomposes as $M_{D \to S} \oplus_{\mls O_S^*} M_{C \to S}^{contr}$ for some log structure $M_{C \to S}^{contr}.$ Hence, if $M_{C \to S} \to M'_{C \to S}$ is a simple inclusion, the saturation of $M_{D \to S}$ in $M'_{C \to S}$ is a simple inclusion $M_{D \to S} \to \M'_{D \to S}$ commuting with basechange and fitting into a commuting square
\begin{equation}\label{eq:canon-si-morph}
\begin{tikzcd}
M_{C \to S} \arrow[r] & M'_{C \to S} \\
M_{D \to S} \arrow[u] \arrow[r] & M'_{D \to S} \arrow[u].
\end{tikzcd}
\end{equation}
\end{itemize}
\end{lem}
\begin{proof}

For (i): It is enough to show that if $S$ is a geometric point, then any connected component of the contracted subcurve of $C$ maps to a smooth point of $D$. Since the contraction is $\ba$-stable, such a connected component must be $\ba$-stable, but it is impossible for the component to have three nodes, so it contains at least one marked point. Then its image in $D$ is marked hence not a node.

For (ii): This follows from (i).

For (iii): The morphism of characteristic monoids $\overline{M}_{D \to S} \to \overline{M}_{C \to S}$ is described explicitly in \cite[Sec 5.13]{OW1}: because of part (i) of this lemma, it does not have diagonal factors in any stalk. For the ``hence," the prescribed saturation was already shown to be a simple inclusion in \cite[Lem 6.18]{OW1}. What is new here is the assertion that formation of \eqref{eq:canon-si-morph} commutes with basechange, and this holds because $M'_{D \to S}$ is a summand of $M'_{C \to S}.$
\end{proof}

\begin{lem}\label{lem:proper2}
Let $\bC \to \bD$ be a contraction of glt curves over a scheme $S$ such that the induced object $(\bC, \mls C \to \mls D)$ is an $\ba$-weighted stable map. Then the monodromies of $\bC$ and $\bD$ are equal.
\end{lem}
\begin{proof}
By Lemma \ref{lem:eval4} the evaluation maps are defined for $(\bC, \mls C \to \mls D)$, and by Corollary \ref{cor:eval} it follows that the monodromies of $\bC$ and $\bD$ are equal.
\end{proof}

\begin{lem}\label{lem:composition-of-stable}
Fix $\bb \leq \ba$. Let $\mc Y$ be a proper tame Deligne-Mumford stack over a base scheme $S$, let $\bC$ be an $\ba$-prestable curve and let $\bD$ be a $\bb$-prestable curve over $S$. Let $\bC \to \bD$ be a contraction such that the induced morphism $\mls C \to \mls D$ is an $\ba$-weighted stable map (in particular representable) and let $\mls D \to \mc Y$ be a $\bb$-weighted stable map. If the coarse map of the composition $\mls C \to \mls D \to \mc Y$ is nonconstant, or if both 
\begin{equation}\label{eq:adm}2g-2+\sum_{i=1}^na_i>0 \quad \quad \text{ and } \quad \quad 2g-2+\sum_{i=1}^nb_i>0\quad \quad ,\end{equation} then this composition is an $\ba$-weighted stable map.
\end{lem}
\begin{proof}

Stability is defined on geometric fibers so assume $S$ is the spectrum of an algebraically closed field. If $C_0 \subset C$ is an irreducible component, write $\widetilde{C_0}$ for its normalization and $\mls C_0$ for the maximal reduced substack of the restriction of $\mls C$ to $C_0$. If $\mls C \to \mc Z$ is a morphism, we say the restriction $\mls C_0 \to \mc Z$ is $\ba$-stable if one of the following holds: (i) the coarse map  $C_0 \to Z$ is nonconstant, (ii) the genus of $\widetilde{C_0}$ is positive, (iii) we have an inequality
\[
\# \{e \in \widetilde{C_0} \mid \text{ maps to a node of } C\} + \sum_{i,\; s_i \in \widetilde{C_0}} a_i > 2,
\]
or (iv) $\mls C_0 \to \mc Z$ does not have an abelian contraction and $\widetilde{C_0}$ has at least three distinct points that map to nodes or markings of $C_0$. The map $\mls C \to \mc Z$ is $\ba$-stable if and only if each component map $\mls C_0 \to \mc Z$ is $\ba$-stable.
So let $C_0 \subseteq C$ be an irreducible component; we will show $\mls C_0 \to \mc Y$ is $\ba$-stable. We may assume $C_0 \to Y$ is constant.

If $C_0 \to D$ is constant, then since $\mls C_0 \to \mls D$ is $\ba$-stable, we see that one of (ii)-(iv) holds with $\mc Z = \mls D$. Since $\mls D$ has abelian stabilizers it must be that (ii) or (iii) holds, but these are independent of target, so $\mls C_0 \to \mc Y$ is also $\ba$-stable. Similarly if $\widetilde{C_0}$ has positive genus or at least three points mapping to nodes then $\mls C_0 \to \mc Y$ is $\ba$-stable.

So assume $\widetilde{C_0}$ has genus zero and $m$ points mapping to nodes with $m \leq 2$, and that $C_0 \to D$ is nonconstant. Then $C_0$ dominates a component $D_0$ of $D$ that is contracted in $Y$, and we have $\widetilde{C_0} = \widetilde{D_0}$, all points of $\widetilde{D_0}$ mapping to nodes of $D_0$ also map to nodes of $C_0$, and conversely all points of $\widetilde{C_0}$ mapping to nodes in $C_0$ either map to nodes in $D_0$ or to a set of coincident markings the sum of whose $\bb$-weights is at most 1. We now consider the cases $m=0, 1, 2$ in turn.

If $m=0$ then $\mls C_0 = \mls C$ and the inequality \eqref{eq:adm} for the $a_i$ implies (iii) holds for $\widetilde{C_0}$, and this component is $\ba$-stable. 

If $m=1$ there are two sub-cases. If $D_0=D$, the point on $\widetilde{C_0}$ corresponding to $m=1$ must map to a set of coincident markings in $D_0$, the sum of whose $\bb$-weights is at most 1. Then the inequality \eqref{eq:adm} for the $b_i$ implies the sum of the weights of markings not belonging to this set is strictly greater than 1. Since these are also markings of $C_0$, we see that (iii) holds for $\widetilde{C_0}$ and this component is $\ba$-stable. On the other hand, if $D_0 \neq D$, then the morphism $\mls C_0 \to \mls D_0$ is an isomorphism, and $\bb$-stability of the map $\mls C_0 = \mls D_0 \to \mc Y$ implies its $\ba$-stability since $\bb \leq \ba$.

Finally, if $m=2$ then since $\mls D_0 \to \mc Y$ is $\bb$-stable, either (iii) or (iv) holds relative to $\mc Y$. Either case ensures the existence of a special point of $\widetilde{D_0} = \widetilde{C_0}$ distinct from the two coming from $m=2$. This must be a marked point; since $a_i>0$ we see that (iii) holds and the component is $\ba$-stable.

\end{proof}

\subsection{Definition of the virtual class}
Fix an admissible triple $(d, g, \ba)$ and write $\bepsilon$ for $\bepsilon_{g, d}.$
The base for the obstruction theory on $\mc K^{\stab}_{g, \ba}(\mc X, d)$ will be the moduli stack of \emph{stable contractions}. 
\begin{defn}
Given $\ba, \bb \in (0, 1]^n$ with $\bb \leq \ba$,
the moduli stack $\fM^{\stab}_{\ba \to \bb}$ of \emph{$\ba \to \bb$-stable glt contractions} is defined as follows. Objects over a scheme $S$ are pairs $(\bC, C \to D)$ where $\bC$ is an $\ba$-prestable glt curve, $D$ is a $\bb$-prestable curve, and $C \to D$ is a contraction of coarse curves that is an $\ba$-weighted stable map over $S$.
A morphism from $(\bC_1, C_1 \to D_1)$ to $(\bC_2, C_2 \to D_2)$ over $S$ is a pair of isomorphisms $(\phi_C: \bC_1 \to \bC_2, \phi_D: D_1 \to D_2)$ compatible with the contractions. 
\end{defn}

\begin{lem} \label{lem:fM-smooth}
The stack $\fM^{\stab}_{ \ba \to \bb}$ is a smooth algebraic stack of dimension $3g-3+n$ (a locally constant function on $\fM^{\stab}_{\ba \to \bb}$), with quasi-compact and separated diagonal and locally of finite type over $k$. It has a dense open substack where the universal contraction $C \to D$ is an isomorphism and markings of $D$ are distinct.
\end{lem}
\begin{proof}


For an admissible monoid $N \subseteq \mathbb{Q}_{\geq 0}^n$, let $\fM^{\stab}_{ \ba \to \bb}(N) \subseteq \fM^{\stab}_{ \ba \to \bb}$ be the subcategory of objects $(\bC, C \to D)$ where the sheaf of monoids $\mls N^{\mls C}$ associated to $\bC$  is $\beta(N)$ (see \eqref{eq:beta} for the definition of $\beta$). By \cite[Lem 2.22]{OW1} this subcategory is an open substack and $\fM^{\stab}_{ \ba \to \bb}$ is covered by such substacks. So it is enough to prove the lemma for each $\fM^{\stab}_{ \ba \to \bb}(N).$ But for varying $N$ the stacks $\fM^{\stab}_{\ba \to \bb}(N)$ are isomorphic: the groupoid fiber over $S$ is tuples $(\mls C^{nd}, C \to D)$ where $\mls C^{nd}$ is an $\ba$-prestable log twisted curve with untwisted markings and $C \to D$ is an $\ba$-weighted stable contraction of its coarse space to a $\bb$-prestable curve. 
In fact for each $N$ we have a fiber square
\begin{equation}\label{eq:cover2}
\begin{tikzcd}
\fM^{\stab}_{\ba \to \bb}(N) \arrow[d] \arrow[r] & \fM_{\ba}^{tw} \arrow[d] \\
\fM^{\mathrm{crs-stab}}_{\ba \to \bb} \arrow[r] & \fM_{\ba}
\end{tikzcd}
\end{equation}
where $\fM^{\mathrm{crs-stab}}_{\ba \to \bb}$ is the open substack of $\fM_{\ba \to \bb}$ consisting of contractions $C \to D$ that are $\ba$-weighted stable maps.
This shows $\fM^{\stab}_{\ba \to \bb}(N)$ is algebraic, and since $\fM^{tw}_{\ba}$ is smooth and $\fM^{\mathrm{crs-stab}}_{\ba \to \bb} \to \fM_{\ba}$ is \'etale (a corollary of Lemma \ref{lem:etale1}) the stack $\fM^{\stab}_{\ba \to \bb}(N)$ is also smooth. Arguing as in the proof of Lemma \ref{lem:triple-smooth} shows that $\fM^{\stab}_{\ba \to \bb}(N)$ has quasi-compact and separated diagonal and is locally of finite type over $k$.

The morphism $\fM^{tw}_\ba \to \fM_\ba$ is flat by \cite[Rem A.7]{AOV}, hence $\fM^{\stab}_{\ba \to \bb}(N) \to \fM_{\ba \to \bb}$ is open by \cite[Tag 01UA]{stacks-project}, and the preimage of the dense open of $\fM_{\ba \to \bb}$ where the universal contraction is an isomorphism and markings of $D$ are distinct is the analogous dense open subset of $\fM^{\stab}_{\ba \to \bb}(N)$ (cf. the  proof of Lemma \ref{lem:triple-smooth}).


\end{proof}


\begin{lem} \label{lem:forget} If $\bepsilon \leq \ba$, there is a functor $\mc K^{\stab}_{g, \ba}(\cX, d) \to \fM^{\stab}_{ \ba \to \bepsilon}$ sending an $\ba$-weighted stable map $(\bC, f: \sC \to \cX)$ to the pair $(\bC, C \to E)$ where $C \to E$ is the contraction corresponding to its $\bepsilon$-stabilization.
\end{lem}
\begin{proof}If $(\bC, f: \sC \to \cX)$ is an $\ba$-weighted stable map over $S$, then $f$ factors as $\mls C \xrightarrow {Q} \mls E \xrightarrow{f^\dagger} \mc X$ where $Q$ arises from a contraction $\bC \to \bE$ and $(\bE, f^\dagger)$ is $\bepsilon$-weighted stable. The pair $(\bC, C \to E)$ is the image of the object $(\bC, f)$. We must check that $(\bC,  C \to  E)$ is an $\ba$-weighted stable map over $S$. Let $C_0 \subset C$ be an irreducible component of a geometric fiber of $C$ that is contracted in $E$. Then $C_0$ is also contracted in $X$, so since $f$ is $\ba$-weighted stable the component $C_0$ is $\ba$-stable. Similarly since $f$ is representable so is $\mls C \to \mls E$. This shows $(\bC, \mls C \to \mls E)$ is $\ba$-weighted stable. 

To see what the functor does on morphisms, let $\phi_C: (\bC_1, f_1) \to (\bC_2, f_2)$ be an isomorphism of stable maps, so $\phi_C: \bC_1 \to \bC_2$ is an isomorphism of glt curves commuting with the $f_i$. The universal property of $\bepsilon$-stabilizations defines a unique isomorphism $\phi_E: (\bE_1, f_1^\dagger) \to (\bE_2, f_2^\dagger)$ of $\bepsilon$-stabilizations such that the diagram
\begin{equation}\label{eq:stabs}
\begin{tikzcd}
\sC_1 \arrow[d, "\phi_C"'] \arrow[r] & \mls E_1 \arrow[d, dashrightarrow, "\phi_E"] \arrow[r, "f_1^\dagger"] & \cX\\
\sC_2 \arrow[r] & \mls E_2 \arrow[ur, "f_2^\dagger"'] 
\end{tikzcd}
\end{equation}
commutes. The morphism $\phi_C$, together with the morphism of coarse curves induced by $\phi_E$, define the image of $\phi_C.$
\end{proof}

The stack $\fM^{\stab}_{ \ba \to \bepsilon}$ has a universal glt curve
\[
\bC = (\;C,\; \{s_i\}_{i=1}^n, \;M_{C \to S} \to M'_{C \to S},\; \mls N^C\;)
\]
and a universal $\ba$-stable contraction $q: C \to E$. Let $\br = (r_1, \ldots, r_n)$ be the monodromies of $\bC$ (these are locally constant functions on $\fM^{\stab}_{\ba \to \bepsilon}$). By Lemma \ref{lem:proper1} the simple inclusion $M_{C \to S} \to M'_{C \to S}$ induces a simple inclusion $M_{E \to S} \to M'_{E \to S}$ compatible with basechange. It follows that the formation of the glt curve
\begin{equation}\label{eq:defE}
\bE^{1/\br} = (\;E, \;\{q \circ s_i\}_{i=1}^n,\; M_{E \to S} \to M'_{E\to S}, \;\oplus_{i=1}^n (q \circ s_i)_*(1/r_i)\mathbb{N}\;)
\end{equation}
on $\fM^{\stab}_{\ba \to \bepsilon}$ commutes with basechange. We write $\mls E^{1/\br}$ for its associated stack.

\begin{lem}\label{lem:def-ot}
If $(\bC, C \to E)$ is an object of $\fM^{\stab}_{\ba \to \bepsilon}$ and $\bC \to \bE$ is a contraction of glt curves over $C \to E$, then there is a unique contraction $\bE^{1/\br} \to \bE$ such that the associated morphism of simple inclusions is the same as the morphism associated to $\bC \to \bE$.
\end{lem}
\begin{proof}
It is enough to show the existence of a unique contraction $\bE^{1/\br} \to \bE^{\init}$ such that the associated morphism of simple inclusions is the same as the morphism associated to $\bC \to \bE^{\init}$. Here $\bE^{\init}$ is the initial contraction of $\bC$ along $C \to E$. This holds because the simple inclusions associated to $\bE^{1/\br}$ and $\bE^{\init}$ are identical (see the definition of $\bE^{1/\br}$ and \cite[Sec 6.17]{OW1}) and the sheaf of monoids associated to $\bE^{\init}$ is contained in the sheaf of monoids associated to $\bE^{1/\br}$ (cf. \cite[Rem 6.2]{OW1}).
\end{proof}

\begin{lem}\label{lem:stab-open}
The functor in Lemma \ref{lem:forget} factors through an open immersion \[\mc K^{\stab}_{g, \ba}(\cX, d) \to \Hom_{\fM^{\stab}_{ \ba \to \bepsilon}}(\mls E^{1/\br}, \cX).\]
\end{lem}
\begin{proof} 
The functor $\mc K^{\stab}_{g, \ba}(\cX, d) \to \Hom_{\fM^{\stab}_{ \ba \to \bepsilon}}(\mls E^{1/\br}, \cX)$ sends a stable map $(\bC, f:\mls C \to \mc X)$ to the composition $\mls E^{1/\br} \to \mls E \to \mc X$ where the first arrow exists by Lemma \ref{lem:def-ot} and the latter arrow is the $\bepsilon$-stabilization of $f$. 

To see that this is an open immersion, note that if $\bE^{\init}$ is the initial contraction of $\bC$ along $C \to E$, then by Lemma \ref{lem:def-ot}  we have a chosen contraction $\bE^{1/\br} \to \bE^{\init}$. On the other hand let $\bE^{\dagger}$ denote the relative coarse moduli space of the object $(\bE^{1/\br}, \mls E^{1/\br} \to \mc X)$  on the Hom-stack. Note that a-priori, $\bE^{\init}$ may not map to $\bE^{\dagger}$, as $\bE^\dagger$ was not constructed as a contraction of $\bC$. However, by the proof of \cite[\nopp 1.6]{homstack} there is an open substack $V_1 \subseteq \Hom_{\fM^{\stab}_{ \ba \to \bepsilon}}(\mls E^{1/\br}, \cX) $ where $\mls E^{1/\br} \to \mc X$ is representable away from the marked points of $E$. Indeed, the argument in \cite[Section 4]{homstack} shows the existence of a maximal open substack $\mls U \subseteq \mls E^{1/\br}$ where $\mls E^{1/\br} \to \mc X$ is representable. The set-theoretic complement of this open substack, intersected  with the locus of nodes in $E$, is a closed subset of $E$ and so its image under the proper morphism $E \to \Hom_{\fM^{\stab}_{\ba \to \bepsilon}}(\mls E^{1/\br}, \mc X)$ is closed. The complement of this closed set is the desired open substack $V_1$ of $\Hom_{\fM^{\stab}_{ \ba \to \bepsilon}}(\mls E^{1/\br}, \cX).$

On $V_1$, the contraction $\bE^{1/\br} \to \bE^\dagger$ is representable away from the marked points, hence the associated morphism of simple inclusions is an isomorphism, and in fact we can choose it to be the identity (see e.g. the proof of \cite[Prop 6.11]{OW1}). There is a further open substack $V_2 \subseteq V_1$ where the sheaf of monoids for $\bE^\dagger$ is contained in the sheaf for $\bE^{\init}$, and so on $V_2$ there is a (unique) contraction $\bE^{\init} \to \bE^{\dagger}$ that uses the identity morphism of simple inclusions. Finally, by \cite[Prop 4.4]{OW2} there is an open substack $V_3 \subseteq V_2$ where the composition $\mls C \to \mls E^{\init} \to \mls E^\dagger \to \mc X$ is an $\ba$-weighted stable map of genus $g$ and degree $d$ and the map $\mls E^\dagger \to \mc X$ is $\bepsilon$-weighted stable. The morphism from $K^{\stab}_{g, \ba}(\cX, d)$ factors through $V_3$ and it is an isomorphism, as follows from uniqueness of $\bepsilon$-stabilizations.

\end{proof}

Let $\pi: \mls E^{1/\br} \to \mc K^{\stab}_{g, \ba}(\mc X, d)$ be the pullback of the universal curve along the open embedding in Lemma \ref{lem:stab-open}, and let $g: \mls E^{1/\br} \to \mc X$ be the composition $\mls E^{1/\br} \to \mls E \to \mc X$ where the first morphism arises from Lemma \ref{lem:def-ot} and the latter morphism is the $\bepsilon$-stabilization of $f$. We have 
a canonical obstruction theory on $\mc K^{\stab}_{g, \ba}(\mc X, d)$ given by
\begin{equation}\label{eq:stab-ot}
\R\pi_{*}(g^* \Omega_{\mc X} \otimes \omega^{\bullet}_{\pi_{}}) \to \LL_{\mc K^{\stab}_{g, \ba}(\mc X, d) /\fM^{\stab}_{ \ba \to \bepsilon }}
\end{equation}
defined analogously to \eqref{eq:ot} . The key thing to notice is that we've used the curve $\mls E^{1/\br}$ to define \eqref{eq:stab-ot}. The morphism \eqref{eq:stab-ot} is an obstruction theory by the same proof as Lemma \ref{lem:ot}---note that the argument uses the open immersion in Lemma \ref{lem:stab-open}---and it is perfect by the same proof as Corollary \ref{cor:ots-agree}.

\subsection{Reducing weights}
In this section we prove  Theorem \ref{thm:contractible}. To compare the virtual classes on $\mc K^{\stab}_{g, \ba}(\mc X, d)$ and $\mc K^{\stab}_{g, \bb}(\mc X, d)$, we will use an intermediate base. Fix admissible triples $(d, g, \ba)$ and $(d, g, \bb)$ with $\bepsilon_{g, d} \leq \bb \leq \ba$ and write $\bepsilon$ for $\bepsilon_{g, d}.$ For weight vectors $\bepsilon \leq \bb \leq \ba$
let $\fM^{\stab}_{ \ba \to \bb \to \bepsilon}$ be the stack whose groupoid fiber over $S$ is pairs $(\bC \to \bD, D \to E)$ where 
\begin{itemize}
\item $\bC$ is an $\ba$-prestable glt curve, $\bD$ is a $\bb$-prestable glt curve with coarse space $D$, and $E$ is an $\bepsilon$-prestable curve, all over $S$.
\item $\bC \to \bD$ is a contraction of glt curves such that $\mls C \to \mls D$ is an $\ba$-weighted stable map (meaning that $\mls C \to \mls D$ is representable and $C \to D$ is $\ba$-weighted stable) and such that the associated morphism of simple inclusions is  the canonical one in \eqref{eq:canon-si-morph}.
\item $D \to E$ is a contraction of coarse curves that is also a $\bb$-weighted stable map.
\end{itemize}

The following remark summarizes this section, which culminates in the proof of Theorem \ref{thm:contractible}.

\begin{rem}\label{rem:outline}
Briefly, in this section we construct an obstruction theory on $\mc K^{\stab}_{g, \ba}(\mc X, d)$ relative to $\fM^{\stab}_{\ba \to \bb \to \bepsilon}$ and show that the associated virtual class is the same as the one constructed earlier, relative to $\fM^{\stab}_{\ba \to \bepsilon}$ (Corollary \ref{cor:ots-agree2}). These virtual classes agree because the canonical map $\fM^{\stab}_{\ba \to \bb \to \bepsilon} \to \fM^{\stab}_{\ba \to \bepsilon}$ forgetting the middle curve is \'etale (Lemma \ref{lem:etale2}). On the other hand, the morphism $\fM^{\stab}_{\ba \to \bb \to \bepsilon} \to \fM^{\stab}_{\bb \to \bepsilon}$ forgetting the first curve is proper (Lemma \ref{lem:proper}), just like the morphism $\mls Q: \mc K^{\stab}_{g, \ba}(\mc X, d) \to \mc K^{\stab}_{g, \bb}(\mc X, d)$, and using this morphism we prove that the new virtual class on $\mc K^{\stab}_{g, \ba}(\mc X, d)$ pushes forward to the virtual class on $\mc K^{\stab}_{g, \bb}(\mc X, d)$ (proof of Theorem \ref{thm:contractible}).
\end{rem}

We now proceed with constructing the obstruction theory on $\mc K^{\stab}_{g, \ba}(\mc X, d)$ relative to $\fM^{\stab}_{\ba \to \bb \to \bepsilon}$, beginning with the proof that $\fM^{\stab}_{\ba \to \bb \to \bepsilon}$ is a smooth algebraic stack.

\begin{lem}\label{lem:fMM-smooth}
The stack $\fM^{\stab}_{ \ba \to \bb \to \bepsilon}$ is a smooth algebraic stack, with quasi-compact and separated diagonal and locally of finite type over $k$.  It has a dense open substack where the universal contractions $\bC \to \bD$ and $D \to E$ are isomorphisms.
\end{lem}
\begin{proof}
The proof is analogous to that of Lemma \ref{lem:fM-smooth}.
The category $\fM^{\stab}_{\ba \to \bb \to \bepsilon}$ has an open cover by categories of the form $\fM^{\stab}_{\ba \to \bb \to \bepsilon}(N^{ C}, N^{ D})$ where $N^{ C}, N^{ D} \subseteq \mathbb{Q}^n_{\geq 0}$ are admissible monoids: the category $\fM^{\stab}_{\ba \to \bb \to \bepsilon}(N^{ C}, N^{ D})$ consists of pairs $(\bC \to \bD, D \to E)$ where the sheaf of monoids on $C$ (resp. on $D$) is given by $\beta(N^{ C})$ (resp. $\beta(N^{ D})$). 
The categories $\fM^{\stab}_{\ba \to \bb \to \bepsilon}(N^{ C}, N^{ D})$ admit open immersions into the same fiber diagram
\begin{equation}\label{eq:cover1}
\begin{tikzcd}
\fM^{\stab}_{\ba \to \bb \to \bepsilon}(N^{ C}, N^{ D}) \arrow[r, hookrightarrow, "\text{open}"] & \fM^{\mathrm{crs-stab}}_{\ba \to \bb \to \bepsilon} \times_{\fM_\ba} \fM^{tw}_\ba \arrow[d] \arrow[r] & \fM^{tw}_\ba \arrow[d] \\
 &\fM^{\mathrm{crs-stab}}_{\ba \to \bb \to \bepsilon} \arrow[r] & \fM_\ba
\end{tikzcd}
\end{equation}
where $\fM^{\mathrm{crs-stab}}_{\ba \to \bb \to \bepsilon}$ is the open substack of $\fM_{\ba \to \bb \to \bepsilon}$ of sequences of contractions $C \to D \to E$ such that $C \to D$ is $\ba$-weighted stable and $D \to E$ is $\bb$-weighted stable.
Indeed, given an object $(\bC, C \to D \to E)$ of the fiber product, let $\bD$ be the glt curve defined using $D$ and its markings, the simple inclusion $M_{D \to S} \to M'_{D \to S}$ of Lemma \ref{lem:proper1}, and the sheaf $\mls N^D = \beta(N^D)$. Then the simple inclusion in \eqref{eq:canon-si-morph} defines a contraction $\bC \to \bD$ if and only if the inclusion
\[
\mls N^D |_{\mls C} \hookrightarrow (\overline{M}^{\mathbf{s}}_D|_{\mls C})_{\mathbb{Q}} \hookrightarrow (\overline{M}_C|_{\mls C})_{\mathbb{Q}}
\]
factors through $\overline{M}_{\mls C} \subseteq (\overline{M}_C|_{\mls C})_{\mathbb{Q}}$ (see \eqref{eq:contract2}). Since existence of the factorization can be checked on stalks and these stalks are charts in Zariski neighborhoods, existence of this contraction is represented by an open substack $V_1$ of the fiber product. By \cite[\nopp 1.6]{homstack} there is a further open substack $V_2 \subseteq V_1$ where the morphism $\mls C \to \mls D$ is representable, hence defines an $\ba$-weighted stable map.

The morphism from $\fM^{\stab}_{\ba \to \bb\to \bepsilon}(N^C, N^D)$ factors through $V_2$ and we claim it is an isomorphism. We have shown essential surjectivity. For full faithfulness, the key point is that if $\bC_1 \xrightarrow{\sim} \bC_2$ is an isomorphism of glt curves, and $\bC_1 \to \bD_1$ and $\bC_2 \to \bD_2$ are contractions whose associated morphisms of simple inclusions are saturations as in \eqref{eq:canon-si-morph}, and if the sheaves of monoids $\mls N^{D_1}$ and $\mls N^{D_2}$ are both $\beta(N^D)$, and if
\[
\begin{tikzcd}
C_1 \arrow[d, "\sim"] \arrow[r] & D_1 \arrow[d, "\sim"]\\
C_2 \arrow[r] & D_2
\end{tikzcd}
\]
is a commuting diagram of coarse curves, then there is a unique isomorphism $\bD_1 \to \bD_2$ making the analogous square of glt curves commute. Indeed, the saturations $M_{D_1 \to S} \to M_{D_1 \to S}'$ and $M_{D_2 \to S} \to M_{D_2 \to S}'$ are uniquely isomorphic, given the identifications $M_{D_1 \to S} \simeq M_{D_2 \to S}$ and $M'_{C_1 \to S}\simeq M'_{C_2 \to S}$, and this isomorphism is the morphism of simple inclusions that defines the isomorphism $\bD_1 \to \bD_2$. This data does indeed define a contraction because the sheaves of monoids associated to $\bD_1$ and $\bD_2$ are both $\beta(N^D)$ (see \cite[Remark 6.2]{OW1}). This completes the proof that there is an open immersion $\fM^{\stab}_{\ba \to \bb \to \bepsilon}(N^C, N^D) \to \fM^{\mathrm{crs-stab}}_{\ba \to \bb \to \bepsilon} \times_{\fM_\ba} \fM^{tw}_\ba$.


From here, using Lemma \ref{lem:triple-smooth}, the argument of Lemma \ref{lem:fM-smooth} shows that $\fM^{\stab}_{\ba \to \bb \to \bepsilon}(N^{ C}, N^{ D})$ is smooth, has quasi-compact and separated diagonal and is locally of finite type over $k$, and has a dense open substack where $C \to D$ and $D \to E$ are isomorphisms and the markings on $E$ are distinct. Since $\mls C \to \mls D$ is also representable, the morphism $\bC \to \bD$ is an isomorphism on this substack by \cite[Cor 6.12]{OW1}.
\end{proof}

\begin{lem}\label{lem:etale2}
There is an \'etale forgetful morphism $\fM^{\stab}_{\ba \to \bb \to \bepsilon} \to \fM^{\stab}_{\ba \to \bepsilon}.$
\end{lem}
\begin{proof}
The morphism in question sends $(\bC \to \bD, D \to E)$ to  $(\bC, C \to E)$ where $C \to E$ is the composition $C \to D \to E$. The composition $C \to E$ is $\ba$-stable by Lemma \ref{lem:composition-of-stable}.  

Now we prove the morphism is \'etale. 
For this we use the open covers $\fM^{\stab}_{\ba \to \bb \to \bepsilon}(N^{ C}, N^{ D})$ of $\fM^{\stab}_{\ba \to \bb \to \bepsilon}$ and $\fM^{\stab}_{\ba \to \bepsilon}(N^{ C})$ of $\fM^{\stab}_{\ba  \to \bepsilon}$ of Lemmas \ref{lem:fMM-smooth} and \ref{lem:fM-smooth}, respectively. The preimage of $\fM^{\stab}_{\ba \to \bepsilon}(N^{ C})$ is covered by the open sets $\fM^{\stab}_{\ba \to \bb \to \bepsilon}(N^{ C}, N^{ D})$ for varying $N^D$ so it suffices to show that the morphisms
\[
\fM^{\stab}_{\ba \to\bb \to \bepsilon}(N^{ C}, N^{ D}) \to \fM^{\stab}_{\ba \to \bepsilon}(N^C)
\]
are \'etale. For this, we use the commuting diagram
\[
\begin{tikzcd}
\fM^{\stab}_{\ba \to \bb \to \bepsilon}(N^{ C}, N^{ D}) \arrow[r, hookrightarrow, "\text{open}"] & \fM^{\mathrm{crs-stab}}_{\ba \to \bb \to \bepsilon} \times_{\fM_\ba} \fM^{tw}_\ba \arrow[r] \arrow[d] & \fM^{\stab}_{\ba \to \bepsilon}(N^C) \arrow[r] \arrow[d] & \fM^{tw}_\ba \arrow[d] \\
& \fM^{\mathrm{crs-stab}}_{\ba \to \bb \to \bepsilon} \arrow[r] & \fM^{\mathrm{crs-stab}}_{\ba \to \bepsilon} \arrow[r] & \fM_\ba.
\end{tikzcd}
\]that combines \eqref{eq:cover1} and \eqref{eq:cover2}. In particular the right cell is fibered, hence the left cell is too, and it suffices to show that $\fM^{\mathrm{crs-stab}}_{\ba \to \bb \to \bepsilon} \to \fM^{\mathrm{crs-stab}}_{\ba \to \bepsilon}$ is \'etale. This is a corollary of Lemma \ref{lem:etale1}.
\end{proof}



\begin{lem}
There is a morphism $\mc K^{\stab}_{g, \ba}(\mc X, d) \to \fM^{\stab}_{\ba \to \bb \to \bepsilon}$ sending $(\bC, f:\mls C \to \mc X)$ to $(\bC \to \bD, D \to E)$ where $\bD$ (resp. $E$) is the glt curve underlying the $\bb$-stabilization (resp. the coarse curve underlying the $\bepsilon$-stabilization) of $f$. 
\end{lem}
\begin{proof}
If $(\bC, \mls C \to \mc X)$ is an object of $\mc K^{\stab}_{g, \ba}(\mc X, d)$, to define its image object in $\fM^{\stab}_{\ba \to \bb \to \bepsilon}$ we must define a glt contraction $\bC \to \bD$ whose associated morphism of simple inclusions is \eqref{eq:canon-si-morph}. We do this as follows. Let $(\bD^\dagger, \mls D^{\dagger} \to \mc X)$ be a $\bb$-stabilization of $(\bC, \mls C \to \mc X)$ (this is unique up to unique isomorphism). The stabilizing contraction $\bC \to \bD^\dagger$ factors as 
\[
\bC \to \bD^{\init} \to \bD^\dagger
\]
and we have seen that the morphism of simple inclusions associated to $\bC \to \bD^{\init}$ is \eqref{eq:canon-si-morph}. In particular the morphism $\mls C \to \mls D^{\init}$ is an isomorphism in a neighborhood of the nodes of $D$, so $\mls D^{\init}\to \mc X$ is representable away from the marked points of $D$. Since $\bD^{\dagger}$ is the relative coarse moduli space of $(\bD^{\init}, \mls D^{\init} \to \mc X)$, it follows from the construction of relative coarse moduli in \cite[Prop 6.11]{OW1} that the contraction $\bD^{\init} \to \bD^\dagger$ can be chosen to use the identity morphism of simple inclusions. In other words, $\bC \to \bD^\dagger$ can be chosen to use the morphism \eqref{eq:canon-si-morph} of simple inclusions, and this is the contraction we use for the image $(\bC \to \bD)$ of $(\bC, \mls C\to \mc X)$.

Finally, we note that the morphism of stacks $\mls C \to \mls D$ associated to our chosen $\bC \to \bD$ is $\ba$-weighted stable, and $D \to E$ is $\bb$-weighted stable: these assertions are proven as in the proof of Lemma \ref{lem:forget}.


\end{proof}

The stack $\fM^{\stab}_{\ba \to \bb \to \bepsilon}$ is the base of a glt curve $\bE^{1/\br}$ whose formation commutes with base change, defined analogously to \eqref{eq:defE}. The morphism  $\mc K^{\stab}_{g, \ba}(\mc X, d) \to \fM^{\stab}_{\ba \to \bb \to \bepsilon}$ factors through an open immersion 
\[
\mc K^{\stab}_{g, \ba}(\mc X, d) \to \Hom_{\fM^{\stab}_{\ba \to \bb \to \bepsilon}}(\mls E^{1/\br}, \mc X).
\]
This open immersion sends $\mls C \to \mc X$ to the composition $\mls E^{1/\br} \to \mls E \to \mc X$ where $\mls E \to \mc X$ is the $\bepsilon$-stabilization of $\mls C \to \mc X$ (see the proof of Lemma \ref{lem:stab-open}). Using the universal $\mls E^{1/\br}$ on $\mc K^{\stab}_{g, \ba}(\mc X, d)$ we get a perfect obstruction theory on $\mc K^{\stab}_{g, \ba}(\mc X, d)$ relative to $\fM^{\stab}_{\ba \to \bb \to \bepsilon}$ defined analogously to \eqref{eq:stab-ot}.

\begin{cor}\label{cor:ots-agree2}
The virtual cycles on $\mc K^{\stab}_{g, \ba}(\mc X, d)$ relative to $\fM^{\stab}_{\ba \to \bb \to \bepsilon}$ and to $\fM^{\stab}_{\ba \to \bepsilon}$ define the same virtual class in $A_*(\mc K^{\stab}_{g, \ba}(\mc X, d))_\QQ$.
\end{cor}
\begin{proof}
Let $\mathbb{E}_{\mc K^{\stab}_{g, \ba}(\mc X, d) /\fM^{\stab}_{ \ba \to \bepsilon }} \to \LL_{\mc K^{\stab}_{g, \ba}(\mc X, d) /\fM^{\stab}_{ \ba \to \bepsilon }}$ denote the obstruction theory relative to $\fM^{\stab}_{\ba \to \bepsilon}$; likewise, $\mathbb{E}_{\mc K^{\stab}_{g, \ba}(\mc X, d) /\fM^{\stab}_{ \ba \to \bb \to \bepsilon }} \to \LL_{\mc K^{\stab}_{g, \ba}(\mc X, d) /\fM^{\stab}_{ \ba \to \bb \to \bepsilon }}$ is the obstruction theory relative to $\fM^{\stab}_{\ba \to \bb \to \bepsilon}$. There is an isomorphism of obstruction theories 
\[
\begin{tikzcd}
\mathbb{E}_{\mc K^{\stab}_{g, \ba}(\mc X, d) /\fM^{\stab}_{ \ba \to \bepsilon }} \arrow[r, "\sim"] \arrow[d] & \mathbb{E}_{\mc K^{\stab}_{g, \ba}(\mc X, d) /\fM^{\stab}_{ \ba \to \bb \to \bepsilon }} \arrow[d] \\
\LL_{\mc K^{\stab}_{g, \ba}(\mc X, d) /\fM^{\stab}_{ \ba \to \bepsilon }} \arrow[r, "\sim"] &\LL_{\mc K^{\stab}_{g, \ba}(\mc X, d) /\fM^{\stab}_{ \ba \to \bb \to \bepsilon }}.
\end{tikzcd}
\]
Indeed, the top isomorphism is the identity (these complexes are literally the same, by construction), and the bottom isomorphism is Lemma \ref{lem:etale2}.
\end{proof}

Continuing with the outline in Remark \ref{rem:outline}, we now turn to the problem of comparing this new description of the obstruction theory on $\mc K^{\stab}_{g, \ba}(\mc X, d)$ with the obstruction theory on $\mc K^{\stab}_{g, \bb}(\mc X, d)$. Recall that a morphism $\mc Y \to \mc Z$ of algebraic stacks is \emph{of DM-type} if for every morphism $S \to \mc Z$ with $S$ a scheme, the fiber product $\mc Y \times_{\mc Z} S$ is a Deligne-Mumford stack (cf. \cite[Def 2.1]{manolache-pullback}). Equivalently, the diagonal of $\mc Y \to \mc Z$ is unramified (using \cite[Tags 050F and 06TZ]{stacks-project}).

The technical lemma that will allow us to compare the obstruction theories is Lemma \ref{lem:proper} below. In order to ensure that the morphism $\mls Q_{\fM}$ appearing in that lemma is of DM type, we will replace the stacks $\fM^{\stab}_{\ba \to \bb \to \bepsilon}$ and $\fM^{\stab}_{\bb \to \bepsilon}$ with open substacks as explained in the following Lemma \ref{lem:DM-replacement}.

\begin{lem}\label{lem:DM-replacement}
There are open substacks $\fM^{\stab, \,DM}_{\ba \to \bb \to \bepsilon} \subseteq \fM^{\stab}_{\ba \to \bb \to \bepsilon}$ (resp. $\fM^{\stab, \,DM}_{\bb \to \bepsilon} \subseteq \fM^{\stab}_{\bb \to \bepsilon}$) representing the locus where the geometric fiber of the curve $\mls D$ corresponding to the universal object $(\bC \to \bD, D \to E)$ (resp. to $(\bD, D \to E)$) has \'etale stabilizers. The forgetful maps
\[
\mc K^{\stab}_{g, \ba}(\mc X, d) \to \fM^{\stab}_{\ba \to \bb \to \bepsilon} \quad \quad \text{and} \quad \quad \mc K^{\stab}_{g, \bb}(\mc X, d) \to \fM^{\stab}_{\bb \to \bepsilon}
\]
factor through these open substacks.
\end{lem}
\begin{proof}
We show that $\fM^{\stab,\,DM}_{\ba \to \bb \to \bepsilon}$ is open; the proof of $\fM^{\stab,\,DM}_{\bb \to \bepsilon}$ is similar.
We can show that $\fM^{\stab,\,DM}_{\ba \to \bb \to \bepsilon}$ is open locally, so replace $\fM^{\stab}_{\ba \to \bb \to \bepsilon}$ by a scheme $S$ (with a smooth surjection to $\fM^{\stab}_{\ba \to \bb \to \bepsilon}$).
By \cite[Tag 0DSM]{stacks-project} the Deligne-Mumford locus of $\mls D$ is open, hence has closed complement $V$, and since $\mls D$ is proper over $S$  the complement of the image of $V$ is open. But this locus is the preimage of $\fM^{\stab,\,DM}_{\ba \to \bb \to \bepsilon}$ in $S$.

The claimed factorization holds because if $\mls D$ is defined over an algebraically closed field and $\mls D \to \mc X$ is representable, then $\mls D$ is Deligne-Mumford because $\mc X$ is.
\end{proof}

\begin{lem}\label{lem:proper} Fix weight vectors $\bepsilon \leq \bb \leq \ba$.
There is a fiber square with proper and relatively DM-type horizontal arrows
\begin{equation}\label{eq:proper1}
\begin{tikzcd}
\mc K^{\stab}_{g, \ba}(\mc X, d) \arrow[r, "\mls Q"] \arrow[d, "p_\ba"] & \mc K^{\stab}_{g, \bb}(\mc X, d) \arrow[d, "p_\bb"] \\
\fM^{\stab, \,DM}_{ \ba \to \bb \to \bepsilon} \arrow[r, "\mls Q_{\fM}"] & \fM^{\stab, \,DM}_{\bb \to \bepsilon}.
\end{tikzcd}
\end{equation}
Moreover, there are dense open substacks of $\fM^{\stab,\,DM}_{\ba \to \bb \to \bepsilon}$ and $\fM^{\stab,\,DM}_{\bb \to \bepsilon}$ that are isomorphic via $\mls Q_{\mf M}$.
\end{lem}

\begin{proof}
The morphism $\mls Q_{\mf M}$ sends an object $(\bC \to \bD, D \to E)$ to the object $(\bD, D \to E)$. The diagram \eqref{eq:proper1} clearly 2-commutes.
To see that it is fibered, we define a morphism from the fiber product to $\mc K^{\stab}_{g, \ba}(\mc X, d)$. An object of the fiber product is a triple 
\[( \bC \to \bD_1, D_1 \to E_1; \; \bD_2, \mls D_2 \to \mc X; \;\phi)\] where $\phi$ is an isomorphism of $(\bD_1, D_1 \to E_1)$ and $(\bD_2, D_2 \to E_2)$ where $D_2 \to E_2$ is the $\bepsilon$-stabilization of $\mls D_2 \to \mc X$. The morphism to $\mc K^{\stab}_{g, \ba}(\mc X, d)$ sends this triple to the composition
\[
\mls C \to \mls D_1 \simeq \mls D_2 \to \mc X.
\]
This composition is $\ba$-stable by Lemma \ref{lem:composition-of-stable}. A direct computation shows that this morphism from the fiber product to $\mc K^{\stab}_{g, \ba}(\mc X, d)$ is inverse to the morphism in the opposite direction induced by the commuting square \eqref{eq:proper1}. 



The ``moreover'' holds because $\mls Q_{\fM}$ is an isomorphism from the dense open substack of $\fM^{\stab,\,DM}_{\ba \to \bb \to \bepsilon}$ where both contractions are isomorphisms and the markings of $E$ are distinct (Lemma \ref{lem:fMM-smooth}) to the dense open substack of $\fM^{\stab, \,DM}_{\bb \to \bepsilon}$ where the contraction is an isomorphism and the markings of $E$ are distinct (Lemma \ref{lem:fM-smooth}).
We now investigate properties of $\mls Q_{\mf M}$. \\

\noindent
\emph{$\mls Q_\fM$ is quasicompact.} We prove this for the morphism $\fM^{\stab}_{\ba \to \bb \to \bepsilon} \to \fM^{\stab}_{\bb \to \bepsilon}$ analogous to $\mls Q_{\fM}.$ We note that all stacks are locally of finite type over the field $k$, hence locally Noetherian.
Quasicompactness can be checked on an open cover of $\fM^{\stab}_{\bb \to \bepsilon}.$  We use the open cover by stacks of the form $\fM^{\stab, \leq M}_{\bb \to \bepsilon}(N^{ D})$: the groupoid fiber of $\fM^{\stab, \leq M}_{\bb \to \bepsilon}(N^{ D})$ over a scheme $S$ has objects $(\bD, D \to E)$ of $\fM^{\stab}_{\bb \to \bepsilon}(N^D)$ such that the orders of isotropy groups at 
geometric points
of $\mls D$ are bounded by $M$. (This last condition is open by applying \cite[Tag 07ZC]{stacks-project} to the relative inertia stack of $\mls D$, which is finite over $\mls D$, and using properness of the map $\mls D \to \fM^{\stab}_{\bb \to \bepsilon}$.)
Likewise let $\fM^{\stab, \leq M}_{\ba \to \bb \to \bepsilon}(N^{ C}, N^{ D})$ be the open substack of $\fM^{\stab}_{\ba \to \bb \to \bepsilon}(N^C, N^D)$ such that orders of isotropy groups at 
geometric points
of $\mls C$ are bounded by $M$. If $M$ is at least as big as the product of the monodromies of $N^D$, then the substack $\mls Q^{-1}_{\fM} (\fM^{\stab, \leq M}_{\bb \to \bepsilon}(N^{ D}))$ is the union of open sets of the form $\fM^{\stab, \leq M}_{\ba \to \bb \to \bepsilon}(N^{ C}, N^{ D})$ where 
$N^{ C}$ has the same monodromies as $N^{ D}$ (by Lemma \ref{lem:proper2}). 
 Since only finitely many admissible monoids $N^{ C}$ have the same monodromies as $N^{ D}$, this cover is finite, and it is enough to show that each morphism 
\[
\fM^{\stab, \leq M}_{\ba \to \bb \to \bepsilon}(N^{ C}, N^{ D}) \to \fM^{\stab, \leq M}_{\bb \to \bepsilon}(N^{ D})
\]
is quasicompact. In fact, if we let $\fM_{\bb \to \bepsilon}^{\mathrm{crs-stab}}$ denote the open substack of $\fM_{\bb \to \bepsilon}$ consisting of contractions $D \to E$ that are $\bb$-stable maps, then it is enough to compose with the quasi-separated forgetful morphism $\fM^{\stab, \leq M}_{\bb \to \bepsilon}(N^{D}) \to \fM^{\mathrm{crs-stab}}_{\bb \to \bepsilon}$ and show that the composition
\begin{equation}\label{eq:qc1}
\fM^{\stab, \leq M}_{\ba \to \bb \to \bepsilon}(N^{ C}, N^{D}) \to \fM_{\bb \to \bepsilon}^{\mathrm{crs-stab}}
\end{equation}
is quasicompact.


The morphism \eqref{eq:qc1} decomposes as a composition of two morphisms
\begin{equation}\label{eq:qc2}
\fM^{\stab, \leq M}_{\ba \to \bb \to \bepsilon}(N^{ C}, N^{ D})
\longrightarrow
\fM^{\mathrm{crs-stab}}_{\ba \to \bb \to \bepsilon} \longrightarrow \fM_{\bb \to \bepsilon}^{\mathrm{crs-stab}}
\end{equation}
where $\fM^{\mathrm{crs-stab}}_{\ba \to \bb \to \bepsilon}$ is the open substack of $\fM_{\ba \to \bb \to \bepsilon}$ of sequences $C \to D \to E$ such that $C \to D$ is $\ba$-stable and $D \to E$ is $\bb$-stable.
The first arrow is an open immersion into a locally Noetherian stack
followed by the pullback along $\fM_{\ba \to \bb \to \bepsilon}^{\mathrm{crs-stab}} \to \fM_{\ba}$ of $\fM^{tw, \leq M}_{\ba} \to \fM_{\ba}$ (see \eqref{eq:cover1}), hence is quasicompact by \cite[Tag 0CPM]{stacks-project} and \cite[Cor A.8]{AOV}.

To see that the second arrow in \eqref{eq:qc2} is quasicompact, let $B \to \fM^{\mathrm{crs-stab}}_{\bb \to \bepsilon}$ be a smooth morphism from a Noetherian (e.g. affine) scheme. By \cite[Tag 0DTL]{stacks-project} it is enough to prove that the base change 
\begin{equation}\label{eq:local-third}
\fM^{\mathrm{crs-stab}}_{\ba \to \bb \to \bepsilon} \times_{\fM^{\mathrm{crs-stab}}_{\bb \to \bepsilon}} B \to B\end{equation} is quasicompact. For this, consider the $\bb$-prestable universal curve $D \to B$ (the pullback of the universal $\bb$-prestable curve on $\fM^{\mathrm{crs-stab}}_{\bb \to \bepsilon}$). Fix a relatively ample line bundle $\mls O_D(1)$ on $D$ and let $\delta$ be its degree. Here degree is a locally constant function on $B$, as is the genus $g$ of $D$. Then we may form the moduli stack $\mc K_{g, \ba}(D, \delta)$ of weighted stable maps, and by \cite{alexeevguy, bayermanin} this stack is proper over the base $B$. Since contractions preserve genus of curves and degrees of line bundles, the arrow \eqref{eq:local-third} factors as
\begin{equation}\label{eq:qc3}
\fM^{\mathrm{crs-stab}}_{\ba \to \bb \to \bepsilon} \times_{\fM^{\mathrm{crs-stab}}_{\bb \to \bepsilon}} B \longrightarrow \mc K_{g, \ba}(D, \delta) \longrightarrow B.
\end{equation}
There is a locally closed substack of $\mc K_{g, \ba}(D, \delta)$ consisting of stable maps that are also contractions. Indeed, since the universal curve $D \to \mc K_{g, \ba}(D, \delta)$ is separated, there is a closed substack of $\mc K_{g, \ba}(D, \delta)$ of stable maps $C \to D$ sending each marking of $C$ to the corresponding marking of $D$. On the other hand, by the derived Nakayama lemma (combine \cite[Tag 0A05]{stacks-project} and \cite[Tag 0G1U]{stacks-project}), there is an open substack of $\mc K_{g, \ba}(D, \delta)$ consisting of stable maps that are also contractions of unmarked curves. The first arrow in \eqref{eq:qc3} is easily seen to be an isomorphism onto the intersection of the closed and open substacks just described. Since $\mc K_{g, \ba}(D, \delta)$ is locally Noetherian,  by \cite[Tag 0CPM]{stacks-project} this first arrow is quasicompact. The second arrow in \eqref{eq:qc3} is quasicompact because it is proper. This completes the proof that each arrow in \eqref{eq:qc2} is quasicompact, and hence $\mls Q_{\fM}$ is quasicompact.\\


\noindent
\emph{$\mls Q_\fM$ is DM-type.} 
Let $(\bq: \bC \to \bD, D \to E)$ be an object of $\fM^{\stab, \,DM}_{\ba \to \bb \to \bepsilon}$ over an algebraically closed field $K$. It is enough to show that automorphisms of this object that fix $(\bD, D \to E)$ are an \'etale $K$-group scheme. These automorphisms are the middle term in an exact sequence
\begin{equation}\label{eq:ses}
1 \to \Aut^{\bq}_C (\bC) \to \Aut^{\bq}_K(\bC) \to \Aut^{q}_K(C)
\end{equation}
where $\Aut^{\bq}_C (\bC)$ is automorphisms of $\bC$ that preserve $C$ and the contraction $\bq$, and $\Aut^q_K(C)$ is automorphisms of $C$ that preserve the coarse contraction $q: C \to D$. 

The group $\Aut^q_K(C)$ is \'etale: to see this, we may add markings to $C$, to the isomorphism locus of the contraction $C \to D$, so that $C$ together with the points that are images of markings is a stable curve. (Indeed, contracted components of $C$ already have at least three distinct points that are images of nodes or markings, so we only need to add extra marks to noncontracted components.) Then automorphisms of C that fix $q$ will also fix these auxiliary markings, since $q$ is an isomorphism there, and $\Aut_q^K(C)$ is a subgroup of automorphisms of this stable curve. We can apply e.g. \cite[Thm 3.14]{BM96} to see that this group is \'etale.

On the other hand, $\Aut^{\bq}_C(\bC)$ is a subgroup of the group of ``ghost automorphisms'' $\prod \mu_{\ell_j}$ where the product is over nodes and $\ell_j$ is the order of the stabilizer group scheme at the $j$th node. Since there is a representable map $\mls C \to \mls D$ and $\mls D$ is Deligne-Mumford, the stack $\mls C$ is Deligne-Mumford, and this group is \'etale. It follows from \eqref{eq:ses} that $\Aut^{\bq}_K(\bC)$ is \'etale.


\noindent
\emph{$\mls Q_\fM$ is proper.}
Since $\fM^{\stab, \,DM}_{\ba \to \bb \to \bepsilon}$ and $\fM^{\stab, \,DM}_{\bb \to \bepsilon}$ are quasi-separated and locally of finite type over $k$, the morphism $\mls Q_{\mf M}$ is quasi-separated and locally of finite presentation by \cite[Tags 050M(4) and 06U9]{stacks-project}. Since $\mls Q_{\mf M}$ is also quasicompact, we may apply the valuative criterion (see e.g. \cite[Thm 4.8.7]{alper}) to show $\mls Q_{\mf M}$ is proper. 
Let $R$ be a DVR with fraction field $K$ and let $(\bD_R, D_R\to E_R)$ be an object of $\mf M^{\stab}_{\bb \to \bepsilon}$ over $R$. Let $(\bC_K \to \bD_K, D_K \to E_K)$ be an object of $\fM^{\stab}_{\ba \to \bb \to \bepsilon}$ over $K$ such that $(\bD_K, D_K \to E_K)$ is the restriction of $(\bD_R, D_R\to E_R)$. 

The uniqueness part of the valuative criterion can be checked locally on $\fM^{\stab, \,DM}_{\bb \to \bepsilon}$, so let $S \to \fM^{\stab, \,DM}_{\bb \to \bepsilon}$ be a smooth morphism from a Noetherian scheme.
 Consider the  $\bb$-prestable curve $\mls D \to S$ (the pullback of the universal $\bb$-prestable curve on $\fM_{\bb \to \bepsilon}^{\stab, \,DM}$). Fix a relatively ample line bundle $\mls O_D(1)$ on its coarse space $D$ and let $\delta$ be its degree---here degree is a locally constant function on $S$, as is the genus of $D$. Let $\mc K_{g, \ba}(\mls D, \delta)$ denote the stack of weighted twisted stable maps over $S$.  The pullback of $\mls Q_{\mf M}$ factors as
 \begin{equation}\label{eq:QM1}
 \fM^{\stab, \,DM}_{\ba \to \bb \to \bepsilon} \times_{\fM^{\stab, \,DM}_{\bb \to \bepsilon}} S \longrightarrow \mc K_{g, \ba}(\mls D, \delta) \to S.
 \end{equation}
 One checks that the first arrow is fully faithful, in particular a monomorphism, and by \cite[Thm 7.1]{OW2} the second arrow is proper and in particular separated.


For the existence part of the valuative criterion, it is enough to extend $\bC_K\to\bD_K$ to a contraction $\bC_R \to\bD_R$ whose underlying coarse contraction is $\ba$-weighted stable but whose induced morphism of stacks may not be representable. We do this in three steps: (1) extend the coarse contraction, (2) extend the sheaf of admissible monoids on $C$, (3) extend the contraction over the nodal locus.

For (1): By properness of stable maps, the coarse $\ba$-stable contraction $C_K \to D_K$ extends (possibly after an extension of the DVR) to an $\ba$-weighted stable map $C_R \to D_R.$ In fact, this $\ba$-stable map is a contraction: to see this, note that it factors as a contraction $C_R \to C'_R$ followed by a $\bb$-weighted stable map $C'_R \to D_R$. By uniqueness of this factorization we must have $C'_K = D_K$, and by properness of $\bb$-weighted stable maps we must have $C'_R = D_R$. Thus the contraction $C_R \to C'_R$ agrees with $C_R \to D_R$.

For (2): Let $N^ D$ (resp. $N^{C}$) denote the direct sum of the stalks of $\mls N^{ D}_K$ (resp. $\mls N^{C}_K$) at the points of $D_K$ (resp. $C_K$) contained in at least one section. Define $\mls N^{C} = \beta(N^{ C})$. Note that the morphism $\bC_K \to \bD_K$ induces an inclusion $N^{D} \subseteq N^{ C}$. This implies that, in the diagram \eqref{eq:contract2} arising in the definition of a log contraction, the image of $\mls N^D|_{\mls C} \hookrightarrow (\overline{M}^{\mathbf{s}}_D|_{\mls C})_{\mathbb{Q}} \to (\overline{M}^{\mathbf{s}}_C|_\mls C)_\mathbb{Q}$ is contained in $\mls N^C|_{\mls C} \subseteq (\overline{M}^{\mathbf{s}}_C|_\mls C)_\mathbb{Q}.$

For (3): Recall from Lemma \ref{lem:proper1}(iii) that $M_{C \to R}$ decomposes as $M_{D \to R} \oplus_{\mls O_R^*} M_{C \to R}^{contr},$ and the morphism $M_{D \to R }\to M_{C \to R}$ is inclusion. We may further decompose $M^{contr}_{C \to R}$ as $M^{gen}_{C \to R} \oplus_{\mls O_R^*} M^0_{C \to R}$ where $\overline{M}^0_{C \to R}$ is supported on the closed point of $R$ and $\overline{M}^{gen}_{C \to R}$ is free. Thus we have
\[
M_{C \to R} := M_{D \to R} \oplus_{\mls O_R^*} M^{gen}_{C \to R} \oplus_{\mls O_R^*} M^0_{C \to R}
\]
where $M_{D \to R}$ corresponds to nodes of $C$ in the isomorphism locus of $C \to D$, $M^{gen}_{C \to R}$ corresponds to nodes in the contraction locus of the general fiber, and $M^0_{C \to R}$ corresponds to nodes in the contraction locus of the special fiber. 
We define
\[
M'_{C \to R} := M'_{D \to R} \oplus_{\mls O_R^*} (M^{gen}_{C \to R})' \oplus_{\mls O_R^*} (M^0_{C \to R})',
\]
with the simple inclusion from $M_{C \to R}$ induced by simple inclusions
\[
M_{D \to R} \to M'_{D \to R} \quad \quad M^{gen}_{C \to R} \to (M^{gen}_{C \to R})' \quad \quad M^0_{C \to R} \to (M^0_{C \to R})'
\]
given as follows. The simple inclusion $M_{D \to R} \to M'_{D \to R}$ is the same as the one in the definition of $\bD_R$. The monoid $(\overline{M}^{gen}_{C \to R})'$ is isomorphic to $\overline{M}^{gen}_{C \to R},$ in particular it is free, and the simple inclusion is the one defined at the generic point $\Spec(K)$. Finally, the monoid $(\overline{M}^0_{C \to R})'$ is isomorphic to $\overline{M}^0_{C \to R}$, and in particular is the pushforward of a free monoid on the special point of $\Spec(R)$. We must choose the simple inclusion $M^{0}_{C \to R} \to (M^{0}_{C \to R})'$ to be a sufficiently fine refinement so that the diagram \eqref{eq:contract2} commutes---this is what is needed for a log contraction $\bC_R \to \bD_R$ to exist. 

This can be done possibly after extending the DVR. Indeed, by such an extension we may assume $R$ has a separably closed residue field, so all the nodes of the special fiber are split. Now if $\pi$ is a uniformizing parameter for $R$, the log structure $M^0_{C \to R}$ admits a chart $\mathbb{N}^r \to R$ sending the $i$th standard generator to $\pi^{\ell_i}$ for some $\ell_i \in \mathbb{N}$ (see \cite[Rem A.9]{AOV}). By replacing $R$ with the discrete valuation ring $R[t]/(t^m-\pi)$ we can ensure that each $\ell_i$ is arbitrarily divisible and then take $(M^0_{C \to R})'$ to be the log structure with chart $\mathbb{N}^r \to R$ sending each generator to $t$. Finally, we replace $\bC_R \to \bD_R$ with its relative coarse moduli morphism so that the associated morphism of stacks is representable.

The morphism $\phi'$ in \cite[(6.1.1)]{OW1} is the inclusion $M'_{D \to R} \to M'_{C \to R}$. Note that this realizes $M'_{D \to R}$ as the saturation of $M_{D \to R}$ in $M'_{C \to R}$, as required by the definition of $\fM^{\stab}_{\ba \to \bb \to \bepsilon}.$


\end{proof}

\begin{proof}[Proof of Theorem \ref{thm:contractible}]\color{white}line\color{black}\\

\noindent
\emph{Proof of (i):}
We begin by modifying the diagram \eqref{eq:proper1}: let $\mf V \subseteq \fM^{\stab, \,DM}_{\bb \to \bepsilon}$ be a quasicompact open substack containing the image of $\mc K^{\stab}_{g, \bb}(\mc X, d)$ under $p_{\bb}$. This exists because $\mc K^{\stab}_{g, \bb}(\mc X, d)$ is quasicompact and $\fM^{\stab}_{\bb \to \bepsilon}$ has a smooth cover by affine schemes, and we can cover the quasicompact set-theoretic image of $\mc K^{\stab}_{g, \bb}(\mc X, d)$ by finitely many images of these affines. Let $\mf U$ be the fiber product $\fM^{\stab,\,DM}_{\ba \to \bb \to \bepsilon} \times_{\fM^{\stab, \,DM}_{\bb \to \bepsilon}} \mf V$. Since $\mls Q_{\fM}$ is quasicompact by Lemma \ref{lem:proper}, this is a quasi-compact open substack of $\fM^{\stab, \,DM}_{\ba \to \bb \to \bepsilon}$ that contains the image of $\mc K^{\stab}_{g, \ba}(\mc X, d).$ Properties of fiber products
show that the square
\begin{equation}\label{eq:contractible1}
\begin{tikzcd}
\mc K^{\stab}_{g, \ba}(\mc X, d) \arrow[r, "\mls Q"] \arrow[d, "p_\ba"] & \mc K^{\stab}_{g, \bb}(\mc X, d) \arrow[d, "p_\bb"] \\
\mf U \arrow[r, "\mls Q_{\fM}"] & \mf V.
\end{tikzcd}
\end{equation}
is fibered, and by Lemma \ref{lem:proper} the horizontal arrows in this square are proper and DM type and there are dense substacks of $\mf U$ and $\mf V$ that are isomorphic via $\mls Q_{\fM}$. We have made this replacement so that all stacks in \eqref{eq:contractible1} are finite type over $k$ and have separated and quasi-compact diagonals, so the cycle groups of \cite{kresch} can be used directly. (Alternatively, we might have used the formalism in \cite[Appendix A]{BS}.)

We write $[\mc K^{stab}_{g, \ba}(\mc X, d)]^{\vir}$ for the virtual class on $\mc K^{\stab}_{g, \ba}(\mc X, d)$ that, by Corollary \ref{cor:ots-agree2}, can be computed from the obstruction theory relative to either $\fM^{\stab}_{\ba \to \bb \to \bepsilon}$ (or $\mf U$) or $\fM^{\stab}_{\ba \to \bepsilon}$. We now compute the pushforward of this virtual class directly. Using the notation in \eqref{eq:proper1}, we have that
\[
\mls Q_{ *}[\mc K^{\stab}_{g, \ba}(\cX, d)]^{\vir} = \mls Q_{ *}p_{\ba}^![\mf U]
\]
by \cite[Cor 3.12]{manolache-pullback}, where $p_{\ba}^!$ is virtual pullback with respect to the corresponding obstruction theory. Next,
\[
\mls Q_{ *}p_{\ba}^![\mf U] = p_{\bb}^!\mls Q_{\fM*}[\mf U] =  p_{\bb}^![\mf V] = [\mc K_{g, \bb}^{\stab}(\cX, d)]^{\vir}.
\]
The first equality is \cite[Thm 4.1(iii)]{manolache-pullback} and \cite[Prop 2.19]{CL} 
(in particular, the morphism $\mls Q_{\fM*}$ is the proper pushforward defined in \cite[Appendix B]{BS}). The 
second equality is the identification $\mls Q_{\fM*}[\mf U] = [\mf V]$ which holds because there are dense open substacks of $\mf U$ and $\mf V$ isomorphic via $\mls Q_{\mf M}$, and the third equality is \cite[Cor 3.12]{manolache-pullback} again. This completes the proof that $\mls Q_{ *}[\mc K^{\stab}_{g, \ba}(\cX, d)]^{\vir} = [\mc K_{g, \bb}^{\stab}(\cX, d)]^{\vir}.$\\

\noindent
\emph{Proof of (ii):} If $X$ is a projective variety then stable maps are always contractible, and $\mc K^{\stab}_{g, \ba}(X, d) = \mc K_{g, \ba}(X, d).$ If $\mathbf{1} = (1, \ldots, 1)$ then $[\mc K_{g, \mathbf{1}}(X, d)]^{\vir}$ agrees with the classical virtual cycle on the moduli of stable maps by definition, and the equality
\[
[\mc K^{\stab}_{g, \mathbf{1}}(X, d)]^{\vir} = [\mc K_{g, \mathbf{1}}(X, d)]^{\vir}
\]
follows from \cite[Lemma 3.3.1]{LW2}: we are using that if $q: C \to D$ is a contraction of coarse curves, the canonical morphism $\mls O_D \to Rq_*\mls O_C$ is an isomorphism. The equality $[\mc K^{\stab}_{g, \ba}(X, d)]^{\vir} = [\mc K_{g, \ba}(X, d)]^{\vir}$ for general $\ba$ now follows from Property (i) and the fact that $[\mc K_{g, \ba}(X, d)]^{\vir}$ was defined in \cite[Def 6.1]{alexeevguy} and \cite[Sec 6.3.3]{bayermanin} using this property.

\noindent
\emph{Proof of (iii):}
Next we compare the moduli spaces $\mc K_{g, \bepsilon}^{\stab}(\mc X, d)$ and $\mc K_{g, \bepsilon}(\mc X, d)$ and their corresponding virtual cycles. 
If $\bC \to \bD$ is an $\bepsilon$-stable contraction where both $\bC$ and $\bD$ are $\bepsilon$-prestable, then it is an isomorphism: this follows from uniqueness of $\bepsilon$-stabilizations since both $\bC \to \bD$ and the identity map $\bD \to \bD$ are $\bepsilon$-stable maps.  It follows that the canonical morphisms
\[
\mc K^{\stab}_{g, \bepsilon}(\mc X, d) \to \mc K_{g, \bepsilon}(\mc X, d) \quad \quad \text{and} \quad \quad \fM^{\stab}_{\bepsilon\to \bepsilon} \to \fM^{glt}_{\bepsilon}
\]
are isomorphisms. A check of the definitions reveals that the obstruction theories are also identical.\\

\noindent
\emph{Proof of (iv):}
Finally, the computation of the virtual dimension of $\mc K_{g, \ba}^{\stab}(\mc X, d)$ proceeds as in the proof of Lemma \ref{lem:vdim}. Note that by Lemma \ref{lem:fM-smooth} the dimension of $\fM^{\stab}_{\ba \to \bepsilon}$ is $3g-3+n$.

\end{proof}

\section{An example: contractible vs classical virtual class}\label{sec:compare}\label{sec:example}

In this section we make a couple observations about the difference
\begin{equation}\label{eq:diff}
[\mc K_{g, \ba}(\mc X, d)]^{\vir} - i_*[\mc K^{\stab}_{g, \ba}(\mc X, d)]^{\vir}.
\end{equation}

\begin{rem}\label{rmk:trivial}
If $\mc K^{\stab}_{g, \ba}(\mc X, d) = \mc K_{g, \ba}(\mc X, d)$, then the universal map $f: \mls C \to \mc X$ over $\mc K_{g, \ba}(\mc X, d)$ admits a factorization $\mls C \to \mls E \xrightarrow{g} \mc X$ where $g$ is $\bepsilon$-stable, and the difference \eqref{eq:diff} is just the difference between the obstruction theories 
\begin{equation}\label{eq:twoots}
\R\pi_{\mls C*}(f^*\Omega_{\mc X} \otimes \omega_{\pi_{\mls C}}^\bullet) \quad \quad \text{ and } \quad \quad \R\pi_{\mls E*}(g^*\Omega_{\mc X} \otimes \omega_{\pi_{\mls E}}^\bullet)
\end{equation}
on $\mc K_{g, \ba}(\mc X, d).$ By \cite[Lem 3.3.1]{LW2} the difference between these two complexes arises from the mapping cone of $\mls O_{\mls E} \to RQ_*\mls O_{\mls C}$. This mapping cone is zero when $\mls C$ and $\mls E$ are families of representable curves as in this case $Q$ is a contraction of coarse curves, but for general glt curves it is nonzero. 

A formula for the difference of the $K$-theory classes of the two complexes \eqref{eq:twoots} is given in \cite[Thm 4.3.1]{bayercadman} when $g=0$ and $\mc X = [\AA^n_{\mathbb{C}}/\mu_r]$, and it is possible (but lengthy) to generalize that computation to the case when $\mc X = [\AA^n_{\CC}/A]$ for a finite abelian group $A$.
\end{rem}

On the other hand, a nonzero difference \eqref{eq:diff} can also arise from the fact that $\mc K^{\stab}_{g, \ba}(\mc X, d)$ is a proper substack of $\mc K_{g, \ba}(\mc X, d)$ in general. In particular, $[\mc K_{g, \ba}(\mc X, d)]^{\vir}$ can be nonzero even when $\mc K^{\stab}_{g, \ba}(\mc X, d)$ is empty. The following example was found by ChatGPT Astra Pro.

\begin{prop}\label{prop:example}
Let $k$ be an algebraically closed field of characteristic 0. Let $\mc X$ be the root stack over $\PP^1_k$ formed by rooting a single point $0 \in \PP^1$ to order 3 and let $\mls O_X (1)$ be the usual tautological quotient bundle on the coarse space. Let $\ba = (1, 1)$ (so $n=2$) and let 
\[\mc K \subseteq \mc K_{0, \ba}(\mc X, 1)\]
be the component where the age of $f^*T_{\mc X}$ at each marking is 2/3. Then $\mc K \cap \mc K^{\stab}_{0, \ba}(\mc X, 1)  $ is empty, but $[\mc K]^{\vir}$ is nonzero.
\end{prop}

The bulk of the proof is to give an explicit description of the moduli space $\mc K$.
\begin{lem}\label{lem:bmu3}
There is an isomorphism
\begin{equation}\label{eq:example1}
\mc K \simeq B\mu_3.
\end{equation}
\end{lem}
\begin{proof}
We will show (1) $\mc K$ has a unique $k$-point, (2) the tangent space to $\mc K$ at this unique $k$-point vanishes, and (3) the automorphism group of this $k$-point is $\mu_3$. Items (1)-(2) imply that the unique $k$-point of $\mc K$ is an \'etale surjection, and from (3) it follows that $\mc K$ is isomorphic to $B\mu_3$.



For (1): if $(\bC, f: \mls C \to \mc X)$ is an object of $\mc K$ over $k$, the underlying coarse map $C \to X$ sends both marked points of $C$ to $0 \in \PP^1$. Since the total degree of the map is 1 these markings must be on a contracted component of $C$, and by stability we see that $C$ must have a single node. Let $C_1$ denote the component of $C$ where the coarse map has degree 1 and let $C_0$ be the component with both markings. Let $\mls C_i$ be the maximal reduced closed substack of $\mls C$ with coarse space $C_i$. A morphism $\mls C_0 \to B\mu_3$ exists, with age 2/3 at each of the two markings, if and only if the age at the third stacky point (the image of the node) is also 2/3, and this morphism is unique if it exists (see e.g. \cite[Prop 2.3.3]{KLWX} for a proof in a more general context). This implies that $\bC$ is the glt curve with simple inclusion $M_k \to M_k'$ given by $k^* \oplus \mathbb{N} \to k^* \oplus (1/3)\mathbb{N}$, and with monoid $((1/3)\mathbb{N})^{\oplus 2}$, and that in a neighborhood of the node of $\mls C$ the morphism $\mls C \to \mc X$ is induced by the equivariant ring map
\begin{equation}\label{eq:example4}
k[z^{1/3}] \to k[x^{1/3},y^{1/3}]/(x^{1/3}y^{1/3}), \quad \quad \quad z^{1/3} \mapsto x^{1/3}
\end{equation}
where $\mu_3$ acts on $z^{1/3}$ and $x^{1/3}$ with weight 1 and on $y^{1/3}$ with weight -1, and $x^{1/3}$ is the coordinate on $\mls C_1.$

For (2): Our goal is to show that the fiber of $\mc K(k[\epsilon]/(\epsilon^2)) \to \mc K (k)$ over the object constructed in (1) is equivalent to a set with one element.
Let $(\bC_{k[\epsilon]}, f_{k[\epsilon]}: \mls C_{k[\epsilon]} \to \mc X)$ be an object of $\mc K(\Spec(k[\epsilon]/(\epsilon^2)))$ whose restriction to $\Spec(k)$ is the family constructed in (1). The restriction of $\mls C_{k[\epsilon]}$ to the strict henselization of $C_{k[\epsilon]}$ at the node of $C_k$ is the quotient of the spectrum of 
\begin{equation}\label{eq:example100}
(k[\epsilon, x, y, x^{1/3}, y^{1/3}]/(x^{1/3}y^{1/3}-\alpha \epsilon, \epsilon^2) )^{sh}
\end{equation}
by $\mu_3$ acting with weight 1 on $x^{1/3}$ and weight -1 on $y^{1/3}$, for some $\alpha \in k$. Here  the superscript $sh$ denotes strict henselization. Our immediate goal is to show $\alpha=0$.

The map $f: \mls C_{k[\epsilon]} \to \mc X$ is given by a line bundle $\mls L$ on $\mls C_{k[\epsilon]}$ and two sections $\sigma \in H_0(\mls C_{k[\epsilon]}, \mls L)$ and $\tau \in H_0(\mls C_{k[\epsilon]}, \mls L^{\otimes 3})$ that do not simultaneously vanish. Let $\mls I \subseteq \mls O_{\mls C_{k[\epsilon]}}$ be the ideal sheaf of the closed substack $\mls C_0$ from step (1). Suppose for contradiction that $\alpha\neq 0$. We will show that in this case $\sigma$ must vanish on the substack of $\mls C_{k[\epsilon]}$ cut out by $\mls I^2$. On the other hand, in the local model \eqref{eq:example100}, we have that $\mls I$ is the ideal $(x^{1/3}, \epsilon) = (x^{1/3})$, and $\sigma$ is the function $x^{1/3}$ modulo $\epsilon$. Thus $\sigma$ does not vanish modulo $\mls I^2$ locally, a contradiction.

We now show the required vanishing of $\sigma$ modulo $\mls I^2$, assuming $\alpha \neq 0$. Let $\widetilde{\mls C_0}$ be the closed substack corresponding to $\mls I^2$ and let $i: \mls C_0 \to \widetilde{\mls C_0}$ be the inclusion. Whether or not $\alpha=0$, we have a short exact sequence
\[
0 \to i_*\mls N_{\mls C_0/\mls C_{k[\epsilon]}}^\vee \otimes \mls L|_{\widetilde{\mls C_0}} \to \mls L|_{\widetilde{\mls C_0}} \to i_*(\mls L|_{\mls C_0}) \to 0
\]
where $\mls N_{\mls C_0/\mls C_{k[\epsilon]}}^\vee$ is the conormal sheaf to $\mls C_0 \to \mls C_{k[\epsilon]}$. This gives an exact sequence
\begin{equation}\label{eq:example101}
0 \to H^0(\widetilde{\mls C_0}, i_*\mls N_{\mls C_0/\mls C_{k[\epsilon]}}^\vee \otimes \mls L|_{\widetilde{\mls C_0}}) \to H^0(\widetilde{\mls C_0}, \mls L|_{\widetilde{\mls C_0}}) \to H^0(\mls C_0, \mls L_{\mls C_0}).
\end{equation}
A degree computation shows that the pushforward of $\mls L_{\mls C_0}$ to the coarse space of $\mls C_0$ is $\mls O_{\PP^1}(-2)$ and hence the rightmost group vanishes. Likewise, if $\alpha\neq 0$, then $\mls N_{\mls C_0/\mls C_{k[\epsilon]}}^\vee = \mls O_{\mls C_0}(B\mu_3)$ where $B\mu_3 \subset \mls C_0$ is the residue gerbe at the image of the node. (The conormal bundle is preserved by pullback along the flat map that rigidifies the two stacky sections, so we may compute the conormal bundle after this rigidification. Indeed, the element $\epsilon$ defines a global section of the ideal sheaf that trivializes the conormal bundle away from the node, and in a neighborhood of the node equals $\alpha^{-1}y^{1/3}x^{1/3}$. Since the ideal of $\mls C_0$ is generated by $x^{1/3}$ in a neighborhood of the node we see that the section defined by $\epsilon$ vanishes along $y^{1/3}=0$; i.e., at the node of $\mls C_0$.)
Since $\mls L$ has age $2/3$ at the node, the pushforward of $\mls N_{\mls C_0/\mls C_{k[\epsilon]}}^\vee \otimes \mls L|_{{\mls C_0}}$ to the coarse space of $\mls C_0$ is $\mls O_{\PP^1}(-1)$, which still has no global sections. So the left most group in \eqref{eq:example101} is also zero, and hence the middle group is zero as desired. This completes the proof that $\alpha=0$ in \eqref{eq:example100}.

Since $\alpha=0$, the curve $\mls C_{k[\epsilon]}$ is formed by gluing two smooth twisted curves $\mls C_{0, k[\epsilon]}$ and $\mls C_{1, k[\epsilon]}$ along banded $\mu_3$ gerbes $\Sigma_{i, k[\epsilon]} \subset \mls C_{i, k[\epsilon]}$ via an isomorphism that inverts the band. If we consider these gerbes as marked points, then we have functors from $\mc K(k[\epsilon]/(\epsilon^2))$ to the groupoid of $k[\epsilon]/(\epsilon^2)$-valued points of $\mc K^{(2/3, 2/3, 2/3)}_{0, 3}(\mc X, 0)$ and $\mc K^{(1/3)}_{0, 1}(\mc X, 1)$, where $\mc K^{(b_1, \ldots, b_n)}_{0, n}(\mc X, d)$ is the component of $\mc K_{0, n}(\mc X, d)$ where the map has age $b_i$ at marking $s_i$. Indeed, the first functor comes from restricting the map to $\mls C_{0, k[\epsilon]}$ and the second from restricting to $\mls C_{1, k[\epsilon]}$. In fact, by \cite[Prop 5.2.2]{AGV08} it follows that 
\begin{equation}\label{eq:example200}
\mc K(A) \simeq \mc K^{(2/3, 2/3, 2/3)}_{0, 3}(\mc X, 0) (A) \times_{\overline{\In}_{\mu_3}(\mc X)(A)} \mc K^{(1/3)}_{0, 1}(\mc X, 1)(A)
\end{equation}
for both $A = k[\epsilon]/(\epsilon^2)$ and $A=k$,
where $\overline{\In}_{\mu_3}(\mc X)$ is the rigidified cyclotomic inertia stack of $\mc X$.
Note that we have restricted the isomorphism in \cite[Prop 5.2.2]{AGV08} to subcategories cut out by the discrete data. We can directly compute the right hand side.
\begin{itemize}
\item The stack $\mc K^{(2/3, 2/3, 2/3)}_{0, 3}(\mc X, 0)$ is isomorphic to $B\mu_3$.
\item The stack $\mc K^{(1/3)}_{0, 1}(\mc X, 1)$ is isomorphic to $\Spec(k)$, e.g. by computing its $k$-points and showing its obstruction bundle vanishes.
\item The stack $\overline{\In}_{\mu_3}(\mc X)$ is isomorphic to $\Spec(k) \sqcup \Spec(k)$ (one component for each of the automorphisms of $\mu_3$).
\item Therefore the right hand side is the groupoid $B\mu_3(A)$.
\end{itemize}
Using this we see that the fiber of the restriction $\mc K(k[\epsilon]/(\epsilon^2)) \to \mc K(k)$ over the object constructed in (1) is a set with one element: this is just the assertion that $B\mu_3(k[\epsilon]/(\epsilon^2)) \to B\mu_3(k)$ is an isomorphism.

For (3): This follows from \eqref{eq:example200}.

\end{proof}

We can now complete the proof of the example.

\begin{proof}[Proof of Proposition \ref{prop:example}]
We show that $\mc K \cap \mc K^{\stab}_{0, \ba}(\mc X, 1)$ is empty. Let $(\bC, f: \mls C \to \mc X)$ be the stable map over $k$ constructed in the proof of Lemma \ref{lem:bmu3}. The $\bepsilon$-stabilization of the coarse curve $C$ is a curve $E \simeq \PP^1$ with two coincident markings. It is enough to show that the stable map $f$ does not factor through the initial contraction of $\bC$ along $C \to E$. The morphism $\mls C \to \mls E$ of stacks associated to this initial contraction, near the node of $\mls C$ and the stacky point of $\mls E$, is induced by the equivariant ring map
\begin{equation}\label{eq:example3}
k\llbracket u, v\rrbracket /(u^3-v^3) \to k\llbracket x^{1/3},y^{1/3}\rrbracket /(x^{1/3}y^{1/3}), \quad \quad \quad u, v \mapsto x^{1/3}
\end{equation}
where $\mu_3$ acts on $x^{1/3}$ with weight 1 and on $y^{1/3}$ with weight -1, and $\mu_3 \times \mu_3$ acts on $u$ by projection to the first factor and on $v$ by projection to the second factor. The associated group homomorphism is the diagonal $\mu_3 \to \mu_3 \times \mu_3$.

Suppose a factorization of $f$ through $\mls C \to \mls E$ exists, and let $h: \mu_3 \times \mu_3 \to \mu_3$ be the induced homomorphism from the stabilizer group of $\mls E$ to the stabilizer group of $\mc X$ at their unique stacky points. Since age is preserved by contractions (this is a consequence of Corollary \ref{cor:eval}), we must have $h(r, s) = r^2s^2$. On the other hand, by e.g. \cite[Lem A.2]{BN22}, locally the map $\mls E \to \mc X$ corresponds to an $h$-equivariant ring homomorphism 
\begin{equation}\label{eq:example2}
k\llbracket z^{1/3}\rrbracket \to k\llbracket u, v\rrbracket/(u^3-v^3) \quad \quad \quad z^{1/3} \mapsto p(u, v)
\end{equation}
for some power series $p(u, v)$. The equivariance condition means monomials of $p$ must be of the form $u^{2+3k}v^{2+3\ell}$ for nonnegative integers $k, \ell$. By degree considerations, there does not exist $p$ such that the composition of \eqref{eq:example2} and \eqref{eq:example3} arises from the required map $z^{1/3} \mapsto x^{1/3}$ in \eqref{eq:example4}. Therefore the factorization does not exist and $\mc K \cap \mc K^{\stab}_{0, \ba}(\mc X, 1)$ is empty. 

Finally we show that the virtual class of $\mc K$ equals its usual fundamental class, and in particular is nonzero. Since by Lemma \ref{lem:bmu3} we have that $\mc K$ is smooth over $k$ of dimension zero, it is enough to show that the virtual dimension of its absolute obstruction theory is zero (this is using e.g. \cite[Lem 6.1.1]{LW}). The virtual dimension of the absolute obstruction theory equals the virtual dimension of the obstruction theory relative to $\fM^{glt}$, and by Lemma \ref{lem:vdim} this dimension is
\[
3 \cdot 0 - 3 + 2 + 1 \cdot (1-0) + \deg_{\mls C} f^*\Omega_{\mc X}^\vee - 2/3 - 2/3 = \deg_{\mls C} f^*\Omega_{\mc X}^\vee - 4/3.
\]
It remains to compute $\deg_{\mls C} f^*\Omega_{\mc X}^\vee$. Since $\mls C_0$ is contracted and $\mls C_1$ maps isomorphically to $\mc X$ this degree is equal to $\deg_{\mc X} \Omega_{\mc X}^\vee.$ We can compute this degree using the Euler sequence on $\mc X$:
\[
0 \to \mls O_{\mc X} \to \mls O_{\mc X}(3) \oplus \mls O_{\mc X}(1) \to \Omega^\vee_{\mc X} \to 0.
\]
Here $\mls O_{\mc X}(n)$ is the sheaf of sections of the vector bundle whose total space is the quotient of $(\AA^2 \setminus \{0\}) \times \AA^1$ by $\Gm$ acting with weights $(3, 1, n)$---in particular it has degree $n/3$. So the degree of $\Omega^\vee_{\mc X}$ is 4/3 as required.

\end{proof}

\printbibliography
\end{document}